\documentclass[11pt,reqno]{amsart}
\usepackage[letterpaper,margin=1.08in,headheight=14pt]{geometry}
\usepackage[T1]{fontenc}
\usepackage{lmodern,amssymb,microtype}
\usepackage[hidelinks,pdftitle={CSA one-relator groups and toral relative hyperbolicity}]{hyperref}
\newtheorem{thm}{Theorem}
\newtheorem{lemma}[thm]{Lemma}
\newtheorem{cor}[thm]{Corollary}
\newcommand{\Z}{\mathbb Z}
\newcommand{\N}{\mathbb N}
\newcommand{\D}{\mathcal D}
\newcommand{\G}{\Gamma_{\infty}}
\newcommand{\Hull}{\operatorname{Hull}}
\newcommand{\rk}{\operatorname{rk}}
\newcommand{\rr}{\overline{\operatorname{rk}}}
\newcommand{\ax}{\operatorname{Ax}}
\newcommand{\T}{\mathcal T}
\newcommand{\X}{\mathcal X}
\newcommand{\A}{\mathcal A}
\newcommand{\LL}{\mathcal L}
\newcommand{\len}{\mathcal N}
\newcommand{\el}{\mathrm{el}}
\newcommand{\bd}{\partial^2}
\newtheorem{prop}[thm]{Proposition}
\newcommand{\CC}{\mathcal C}
\newcommand{\B}{\mathcal B}
\newtheorem*{main}{Theorem B}
\newtheorem*{mainA}{Theorem A}
\title[CSA one-relator groups and toral relative hyperbolicity]
{CSA one-relator groups and toral relative hyperbolicity}
\author{Olga Kharlampovich \and Alexei Miasnikov}
\date{}
\begin{document}
\begin{abstract}
We give a  proof that every finitely generated torsion-free
CSA one-relator group is toral relatively hyperbolic. Moreover,
every Magnus subgroup is undistorted and relatively quasiconvex.
The main ingredient is a combination theorem for HNN extensions
with finitely generated free associated subgroups. We apply this
theorem to Magnus decompositions of one-relator groups. We also
show how undistortion of Magnus subgroups of the base group
can be used to establish undistortion of Magnus subgroups of
the HNN extension. As consequences we obtain uniform algorithms
for simultaneous conjugacy and for determining all pairs of
conjugate nonzero powers in this class.
\end{abstract}
\maketitle

\section{Introduction}
In \cite[Section 11.4]{KM} we  asked
whether every torsion-free CSA one-relator group containing a
subgroup isomorphic to $\Z^2$ is toral relatively hyperbolic.
In this paper we consider this question for arbitrary finitely
generated torsion-free CSA one-relator groups.

Our approach is based on the Magnus method of rewriting the
defining relation. At each step we have to determine whether
relative hyperbolicity of the base group implies relative
hyperbolicity of the corresponding HNN extension. The associated
subgroups are Magnus subgroups of the base group. This leads
naturally to the question of relative quasiconvexity of Magnus
subgroups, which we consider simultaneously with the original
question.

\subsection{The main result}
We recall the definitions needed to state our result.
A subgroup $A$ of a group $G$ is \emph{malnormal} if
$A\cap gAg^{-1}=1$ for every $g\in G\setminus A$. A family of
subgroups is \emph{malnormal} if its members are malnormal and
no conjugate of one member meets a different member nontrivially.
Recall that $G$ is a \emph{CSA group} if its maximal abelian
subgroups are malnormal.

We use the fine graph definition of relative hyperbolicity
\cite[Definition 1.1]{BW}. A graph is \emph{fine} if for each
edge and each positive integer $n$ there are only finitely many
simple circuits of $n$ edges containing that edge. A group $G$
is \emph{hyperbolic relative to} a finite family $\mathcal P$
of infinite subgroups if it acts without inversions on a connected
fine hyperbolic graph with finite edge stabilizers and finitely
many edge orbits, and $\mathcal P$ consists of representatives
of the conjugacy classes of infinite vertex stabilizers.
A finitely generated torsion-free group is \emph{toral
relatively hyperbolic} if it is hyperbolic relative to a finite
family of finitely generated abelian subgroups. We take one
representative of each conjugacy class of maximal noncyclic abelian
subgroups as peripherals. Thus a free abelian group of rank at least
two is peripheral to itself. The empty family gives ordinary
hyperbolicity.

Let $F(X)$ be the free group with finite basis $X$, let $r\in F(X)$
be a nontrivial cyclically reduced word, and let
\[
 G=\langle X\mid r=1\rangle,\qquad \pi_r\colon F(X)\longrightarrow G
\]
be the group given by this presentation and the natural
epimorphism, respectively. If $Y\subseteq X$ and some letter of
$X\setminus Y$ occurs in $r$ up to inversion, the subgroup
$\pi_r(F(Y))$ is called a \emph{Magnus subgroup} of $G$.
By the Freiheitssatz, the restriction
$\pi_r|_{F(Y)}\colon F(Y)\to \pi_r(F(Y))$ is an isomorphism.
We consider all one-relator presentations of $G$ with cyclically
reduced defining word.

Let $(X,d_X)$ and $(Y,d_Y)$ be metric spaces. A map $f\colon X\to Y$
is a \emph{quasi-isometric embedding} if there are constants
$\lambda\ge1$ and $c\ge0$ such that for all $x,x'\in X$
\[
 \lambda^{-1}d_X(x,x')-c\le d_Y(f(x),f(x'))\le\lambda d_X(x,x')+c.
\]
It is a \emph{quasi-isometry} if, in addition, every point of $Y$
is at uniformly bounded distance from $f(X)$. We call a path
a \emph{quasi-geodesic} if its parametrization by length is a
quasi-isometric embedding. A subset of a geodesic space is
\emph{quasiconvex} if all geodesics joining its points lie in
a fixed neighborhood of the subset.

For a finite symmetric generating set $X$ of $G$, write
$|\cdot|_X\colon G\to\mathbb Z_{\ge0}$ for word length and
$d_X\colon G\times G\to\mathbb Z_{\ge0}$ for the word metric,
$d_X(g,h)=|g^{-1}h|_X$. We put $\N=\{1,2,\ldots\}$ and
$\N_0=\N\cup\{0\}$.

Let $U$ be a finitely generated subgroup of a finitely generated
group $G$. We say that $U$ is \emph{undistorted} in $G$ if the
inclusion $U\hookrightarrow G$ is a quasi-isometric embedding for
the word metrics given by finite generating sets. If $G$ is
hyperbolic relative to a family $\mathcal P$, its relative Cayley
graph is obtained by adjoining the nonidentity elements of the
members of $\mathcal P$ to a finite generating set, keeping the
alphabets disjoint. We say that $U$ is \emph{relatively quasiconvex}
if the vertices of every relative geodesic joining two elements
of $U$ lie at uniformly bounded ordinary word distance from $U$.

The main result of the paper is the following theorem.

\begin{mainA}
Every finitely generated torsion-free CSA one-relator group is
toral relatively hyperbolic. Moreover, every Magnus subgroup is
undistorted and relatively quasiconvex.
\end{mainA}

In particular, every finitely generated nonhyperbolic CSA
one-relator group is toral relatively hyperbolic and contains
$\Z^2$. Indeed, a one-relator group with torsion is hyperbolic
by Newman's spelling theorem, as recalled in \cite[Introduction]{OL}.
A nonhyperbolic toral relatively hyperbolic group has a noncyclic
free abelian peripheral subgroup.

\subsection{Magnus subgroups and subgraphs}
Let $\Sigma$ be a finite connected graph. Let
$\lambda\colon S^1\to\Sigma$ be a nonconstant immersed circuit,
that is, a cyclically reduced closed edge path, allowed to pass
through a vertex more than once. We subdivide the circle into edges. The complex obtained
by attaching a disc along $\lambda$ is called a one-relator
complex. A connected subgraph $C$ of $\Sigma$ is a \emph{Magnus
subgraph} if it omits an edge traversed by $\lambda$.

For a graph $Y$ let $V(Y)$ and $E(Y)$ denote its vertex and
edge sets. An immersion of graphs is a graph map injective on
the oriented edges issuing from each vertex. In a graph with
specified edge lengths we use the induced path metric. Unless
otherwise indicated, each edge has length one.

Choose a vertex $v$ of $C$ and denote the one-relator complex by
$X_0$. By the group of $C$ in $X_0$ we mean the image of
$\pi_1(C,v)\to\pi_1(X_0,v)$ induced by inclusion. We suppress base
points when the subgroup is considered up to conjugacy.

The two formulations of the second assertion of Theorem A are
equivalent. To see this, extend a spanning tree of $C$ to one of
$\Sigma$. The basis of $\pi_1 C$ is then part of a basis of
$\pi_1\Sigma$, with base point in $C$. If the cyclically reduced
word representing $\lambda$ used only basis elements from $C$,
its conjugacy class would have a representative in $C$. Its unique
immersed representative would therefore lie in $C$, a contradiction.
This proves the assertion also when the omitted edge separates
$\Sigma$. Conversely, realize $F(X)$ by a graph with one vertex
and one oriented loop for each $x\in X$. We call such a graph a
\emph{rose}. The loops with labels
in $Y$ give the required subgraph. A change of base path only
conjugates the subgroup. See also \cite[Theorem 2.6 and the
discussion following it]{OL}.

\subsection{Outline of the argument}
Let $G$ be a one-relator group and let $H$ be the base group
of a Magnus decomposition of $G$. Suppose that we have already
proved Theorem A for $H$. Then $H$ is toral relatively hyperbolic
and the two associated subgroups are relatively quasiconvex in $H$.
To apply induction we have to prove both assertions of Theorem A
for $G$. The difficulty with the second assertion is that a given
Magnus subgroup of $G$ need not be contained in $H$.

We first give sufficient conditions for an HNN extension of a
toral relatively hyperbolic group to be toral relatively hyperbolic
(Theorem~\ref{comb}). One of these conditions concerns the number
of conjugacy classes of intersections of maximal abelian subgroups
of $G$ with an associated subgroup. In Sections~\ref{inputs}--\ref{hallways}
we prove the theorem. The results on stabilizers of segments in
the Bass--Serre tree used in the proof are given in Appendix~\ref{app:B}.

The application to one-relator groups depends on the rank of the
free group in which the defining relation is given. If the rank
is at least three, we choose an epimorphism onto $\Z$ such that
the stabilizer of every sufficiently long segment is cyclic or
trivial. The existence of such an epimorphism follows from
Theorem~\ref{height} and Corollary~\ref{forced}. In this case
Theorem~\ref{vertex} gives, in addition to relative hyperbolicity
of $G$, undistortion of $H$ in $G$. Proposition~\ref{pass}
allows us to pass from undistortion of the Magnus subgroups of
$H$ to undistortion of all Magnus subgroups of $G$.

In rank two we study conjugacy of powers of elements of the
associated subgroups. In Sections~\ref{sec:C}--\ref{application}
we apply the results of this study to primitive extension groups.
In Section~\ref{exc} we use them to verify the finiteness
condition in the case of an exceptional intersection of Magnus
subgroups. We complete the induction in Section~\ref{induction}.

\subsection{The combination theorem}
Let $H$ be a finitely generated torsion-free group, let $A,B\le H$
be finitely generated free groups, and let $\varphi\colon A\to B$
be an isomorphism. Put
\[
 G=\langle H,t\mid tat^{-1}=\varphi(a)\ (a\in A)\rangle,\qquad
 I=A\cap B,\qquad J=t^{-1}It.
\]
In this section and in the proof of Theorem~\ref{comb} we assume
that $G$ is CSA. For a finitely generated free group $S$ put
$\rr(S)=\max\{0,\rk(S)-1\}$, where $\rk(S)$ is its rank.
We impose the following two conditions, as in \cite[Theorem 3.1]{OAI}.
\begin{enumerate}
\item[(i)] For every ordered pair $(U,V)\in\{A,B\}^2$ and every
$h\in H\setminus UV$, the intersection $U\cap hVh^{-1}$ is
cyclic or trivial.
\item[(ii)] The subgroups $I$ and $J$ are finitely generated.
For every finitely generated subgroup $S\le A$ we have
\[
 \sum_{SxI\in S\backslash A/I}\rr(S\cap xIx^{-1})\le\rr(S),
 \qquad
 \sum_{SxJ\in S\backslash A/J}\rr(S\cap xJx^{-1})\le\rr(S).
\]
\end{enumerate}
Let $T$ be the Bass--Serre tree of this HNN extension.
Its vertices are the cosets $gH$ and its edges are the cosets
$gA$. The edge $e=A$ goes from $t^{-1}H$ to $H$. Orient the
other edges by translation. Write $G_x$ for the stabilizer of a
vertex or edge $x$ and $K_U$ for the pointwise stabilizer of a
path $U$ in $T$. The edge group is $A$.
The two embeddings $A\to H$ are $a\mapsto a$ and
$a\mapsto tat^{-1}=\varphi(a)$.

We say that this splitting is \emph{stable} if there exists
$N\ge1$ such that $K_U$ is cyclic or trivial for each segment
$U$ of $N$ edges. The length of a segment is its number of edges.

Denote by $\D$ the family of all maximal abelian subgroups of $G$
containing a copy of $\Z^2$. For $D\in\D$ let $T_D$ consist of the
vertices and edges $x$ of $T$ for which $D\cap G_x\ne1$.
Call $D$ \emph{elliptic} if it fixes a vertex. Otherwise call it
\emph{transverse} and denote its axis by $L_D$. We justify this
description in Section~\ref{inputs}. We shall use the following
condition.
\begin{equation*}\tag{F}\label{F}
  \{D\cap A:D\in\D,\ D\cap A\ne1\}
  \text{ comprises finitely many conjugacy classes in }A.
\end{equation*}

\begin{thm}\label{comb}
Let $G$ be a CSA group given by the HNN extension above.
Suppose that $H$ is toral relatively hyperbolic and that $A$ and
$B$ are relatively quasiconvex in $H$. If conditions (i), (ii)
and \eqref{F} hold, then $G$ is toral relatively hyperbolic.
\end{thm}

We first dispose of two elementary cases. For $A=1$ the assertion
follows from the free product decomposition. Suppose $A\ne1$ and
$H$ is abelian. If $D_0$ is the maximal abelian subgroup containing
$H$, then $1\ne B\le D_0\cap tD_0t^{-1}$. Hence $t\in D_0$ by
malnormality and $G$ is abelian. By Britton's lemma, the identities
$tht^{-1}=h$ and $t^{-1}ht=h$ for all $h\in H$ imply $A=B=H$
and $\varphi=\mathrm{id}_H$. Since $A$ is free, $H\cong\Z$ and
$G\cong\Z^2$.

\begin{cor}\label{mal}
Assume $G$ is CSA and (i), (ii) hold. If $H$ is hyperbolic and
$A,B$ are quasiconvex and malnormal in $H$, condition \eqref{F}
is automatic.
In particular the conclusion of
Theorem~\ref{comb} holds in this case.
\end{cor}

The main estimate also applies with a different choice of cyclic
subgroups when $H$ is hyperbolic. This version does not
require \eqref{F}. We use the algebraic results in
Appendix~\ref{app:B}, specifically Lemmas B.1--B.4 and Corollary~\ref{cor:count}. We recall
the inputs below. None presupposes relative hyperbolicity of $G$.

\section{Peripheral subgroups and segment stabilizers}\label{inputs}
In this section we describe the intersections of maximal abelian
subgroups of $G$ with the vertex and edge groups of $T$. We also
recall the results of Appendix~\ref{app:B} on stabilizers of
segments. Throughout the section we use the notation of Section~1.

\subsection{Maximal abelian subgroups}

For a group $G$, a subgroup $U\le G$ and $c\in G$ write
\[
 C_U(c)=\{u\in U:uc=cu\},\qquad N_G(U)=\{g\in G:gUg^{-1}=U\}.
\]
Two subgroups are \emph{commensurable} if their intersection has
finite index in both. An element $g$ commensurates $U$ if $U$
and $gUg^{-1}$ are commensurable.

For $1\ne c\in G$ the centralizer $C_G(c)$ is the
unique maximal abelian subgroup containing $c$. Indeed every
element of $C_G(c)$ conjugates
such a subgroup to one meeting it nontrivially. More generally,
if $gc^mg^{-1}=c^n$ with $mn\ne0$, then $g\in C_G(c)$ by the same
argument. Here $G$ is torsion-free since an element of finite order
would fix a vertex of $T$ and the vertex groups are torsion-free.
In particular $C_G(c^m)=C_G(c)$ for $m\ne0$.

For a group acting on a tree without inversions, an element
which fixes no vertex translates a unique bi-infinite geodesic,
called its \emph{axis}. We denote the axis of such an element
$g$ in a tree $T$ by $\ax_T(g)$. A nontrivial cyclic group acting
freely has the axis of any of its nonidentity elements.

Every maximal abelian $D$ containing $\Z^2$ either fixes a unique
vertex or acts by translations on a line with cyclic kernel. Start
with a copy of $\Z^2$ in $D$. If elliptic it fixes exactly one vertex
since edge groups are free, and $D$ preserves that vertex. Otherwise
$D$ centralizes a translation, and its kernel on the axis is a
nontrivial abelian subgroup of a free edge group. In detail, choose
an orientation of the axis $L_D$. Signed translation distance defines
a homomorphism $\tau_D\colon D\to\Z$ with nonzero image. Its kernel
meets the given copy of $\Z^2$ nontrivially and is infinite cyclic.
It follows that $D\cong\Z^2$. Moreover $T_D$ is connected.
In the elliptic case any nonidentity element of $D$ fixing a point
also fixes the segment to the fixed vertex. In the other case all
nontrivial point stabilizers in $D$ are commensurable subgroups of
the cyclic kernel and $L_D\subseteq T_D$.

In Sections~\ref{sec:defect}--\ref{return} and in the general
combination theorem we assume (i) and (ii). We use either of
the following conventions for the cyclic subgroups.
\begin{enumerate}
\item[(a)] $H$ is hyperbolic and $A,B$ are quasiconvex.
Take $Z_D=L_D$. All $D$ as above act nonelliptically.
\item[(b)] We assume the hypotheses of Theorem~\ref{comb}.
Take $Z_D=T_D$.
\end{enumerate}
In either case let $\A$ be the family of all $D\cap A$ with
$e\subset Z_D$. These groups are maximal cyclic in $A$ by CSA.
They form finitely many $A$-conjugacy classes. In (b) this is
\eqref{F}. In (a), Corollary~\ref{cor:count} gives finitely many
$G$-classes of $D$. For a fixed $D$, moving an edge of $L_D$ to $e$
gives at most one $A$-class per $D$-orbit of edges, and $D$ acts
cocompactly on $L_D$.

We can express \eqref{F} in terms of double cosets independently
of (i) and (ii). For
$D\in\D$ write $E(T_D)$ for the edge set of $T_D$, and
let $\mathcal M(A)$ be the set of conjugacy classes of maximal
cyclic subgroups of $A$. Write $[C]_A$ for the conjugacy class
of a subgroup $C\le A$. The map
\[
 D\backslash E(T_D)\longrightarrow\mathcal M(A),
 \qquad DgA\longmapsto [g^{-1}Dg\cap A]_A
\]
is well defined and injective. Indeed, changing $g$ to $dgp$ with
$d\in D$ and $p\in A$ conjugates the intersection by $p^{-1}$.
Conversely, equality of two images implies equality of the conjugate
maximal abelian overgroups after conjugation by an element of $A$.
Since $N_G(D)=D$, the double cosets agree. The same argument gives
disjoint images for nonconjugate $D$.

Thus \eqref{F} bounds the total number of edge orbits summed over
representatives of the conjugacy classes of $D$. If $D$ fixes a
vertex, distance to it is constant on each orbit. Hence the elliptic
subtrees $T_D$ have uniformly bounded diameter, including the
one-vertex case. For a transverse $D$ use distance to $L_D$ instead.
Then $T_D$ lies at bounded distance from $L_D$ and the only
bi-infinite geodesic in $T_D$ is $L_D$.

\begin{proof}[Proof of Corollary~\ref{mal}, assuming Theorem~\ref{comb}]
For $1\ne c$ fixing a vertex, its fixed subtree contains at most
one incoming and one outgoing edge there, by malnormality on each
side. For a transverse $D$, an edge of $T_D$ outside $L_D$ would,
together with $L_D$, give a tripod fixed by a nontrivial element of
the translation kernel. Hence $T_D=L_D$. The finiteness in (a) gives
\eqref{F}.
\end{proof}

\subsection{The inverse limit}
Fix a finite free basis of $A$ and let $\T$ be its Cayley tree.
Its boundary $\partial\T$ is the set of ends. For a subgroup
$K\le A$ let $\Lambda K\subseteq\partial\T$ be the set of
accumulation points of an orbit of $K$ in $\T$.
In particular $\Lambda\{1\}=\varnothing$. For finitely generated
$K\ne1$, let $Y(K)$ be the convex hull of $\Lambda K$ and
$C(K)=K\backslash Y(K)$ its finite Stallings core.
For $E\subseteq\partial\T$ write $\bd E$ for the set of unordered
pairs of distinct points of $E$, identified with the corresponding
unoriented lines of $\T$.

The basis labels give a graph immersion from $C(K)$ to the
rose of the chosen basis. For two such labelled graphs their
pullback over the rose has pairs of vertices as vertices and
pairs of oriented edges of equal label as oriented edges, with
incidence given coordinatewise.

Index the edges of a geodesic path $W$ by an interval of integers.
If this interval contains zero and $W_0=e$, call the path
\emph{centered}. Write $W[i,j]$ for the segment from edge $i$ to
edge $j$, inclusive. The sign of a traversal is positive when it
agrees with the prescribed edge orientation and negative otherwise.
A path is positive if all its signs are positive and bilateral if
it is indexed by $\Z$. The shape of a centered segment is specified
by its index interval. A vertex of degree at least three is called
a branch vertex. A component containing such a vertex is
called \emph{branching}. We recall the facts proved in
Lemmas~\ref{lem:rank}--\ref{lem:expand} of Appendix~\ref{app:B}.
They depend only on (i), (ii), freeness of $A$ and CSA.

\begin{enumerate}
\item Every segment with noncyclic stabilizer has constant traversal
sign. For a fixed shape about $e$, positive segments $U$ with
noncyclic stabilizer have finitely generated free stabilizers with
$\sum_{[U]}\rr(K_U)\le\rr(A)$ over $A$-orbits. Indeed the positive
successors of $e$ for which the two-edge segment has noncyclic
stabilizer are of the form $pte$ with $pI\in A/I$. The predecessor
formula uses $pt^{-1}e$ and $J$. At each extension (ii) gives the
rank inequality by summing over double cosets. For each
$E\in\{I,J\}$, condition (ii) with $S=E$ implies that
$E\cap xEx^{-1}$ is cyclic or trivial whenever $x\in A\setminus E$.
The finite core pullback gives only finitely many double cosets
$ExE$ for which this intersection is nontrivial.
\item For $n\ge1$ let $\Gamma_n$ be the disjoint union of the
graphs $C(K_U)$ for one representative of each $A$-orbit of
centered positive segments $U$ indexed by $[-n,n]$ with
noncyclic stabilizer. It has at most $2\rr(A)$ branch vertices.
Identify $K_Ux$ with the actual segment $x^{-1}U$.
Deletion of the two extreme edges gives the label-preserving
immersion $q_n\colon\Gamma_{n+1}\to\Gamma_n$ defined on these
vertices by $U\mapsto U[-n,n]$. The inverse
limit $\G$ of these graphs, taken on vertices and edges, has at
most $2\rr(A)$ branch vertices. Every finite subgraph embeds
at all sufficiently high levels. For a centered positive bilateral path
$W$ with noncyclic stabilizers on all finite intervals, the
corresponding component, when nonempty, is
\[
 Y_W=\bigcap_{n\ge1}Y(K_{W[-n,n]}),\qquad
 \Delta_W=K_W\backslash Y_W.
\]
Components correspond to $A$-orbits of such paths with $Y_W\ne
\varnothing$. A branching component consists of a finite connected
graph containing its circuits and branches with finitely many
infinite rays attached. Its fundamental group is $K_W$.
\item Let $\mathcal B_\infty$ be the finite set of components of
$\G$ containing a branch vertex. Moving the distinguished edge one
step forward and translating it back to $e$ induces a permutation
$\mathcal B_\infty\to\mathcal B_\infty$. It also permutes the
finite set of attached ends. The definition is independent of
the translating element since we take $A$-orbits. A positive power
returning to an attached end gives an element $v\in G$ translating
$W$. For $h\in G$ define
\[
 S_h=A\cap hAh^{-1},\qquad
 \theta_h\colon S_h\longrightarrow S_{h^{-1}},\qquad x\longmapsto h^{-1}xh .
\]
After multiplying $v$ on the left by a suitable element of $K_W$,
we obtain an isomorphism $\theta_v$ inducing a boundary map
$\partial\theta_v\colon\Lambda S_v\to\Lambda S_{v^{-1}}$
fixing a lift $\xi$ of that end. A point of $\partial\T$ is \emph{rational} if some
nonidentity element of $A$ fixes it, and \emph{irrational}
otherwise. Here $\xi$ is irrational. Along a lifted ray
$r_0,r_1,\ldots$
projecting to that end, after possibly inverting $v$ there are
an integer $j_0\ge1$, elements $s_j\in S_v$ for $j\ge j_0$,
and a map $f\colon\{j\in\Z:j\ge j_0\}\to\N$ such that, for
the distance $d$ on $\T$,
\begin{equation}\label{drift}
 d(s_j,r_j)+d(\theta_v(s_j),r_{f(j)})=O(1),\qquad
 f(j)-j\longrightarrow+\infty .
\end{equation}
In fact bounded displacement on a subsequence gives equal
$s_j^{-1}\theta_v(s_j)$ at arbitrarily distant indices, so that
$s_js_k^{-1}$ fixes $e$ and commutes with $v$. This element fixes
$W$, contrary to the separation of the projected ray vertices.
\end{enumerate}

\subsection{Local finiteness}\label{localfinite}

A nonidentity element of a torsion-free relatively hyperbolic group
is called \emph{parabolic} if it belongs to a conjugate of a
peripheral subgroup, and \emph{loxodromic} otherwise. We use
these terms relative to the specified peripheral structure.
In (a) there are finitely many orbits of segments of each fixed
positive length with nontrivial stabilizer, as in the proof of
Corollary~\ref{cor:count}. In (b) we need this assertion only when
the stabilizer contains an element outside every member of $\A$
in the coordinates of the distinguished edge.

For (b), or whenever \eqref{F} and the hypotheses on $H,A,B$
hold, enlarge the vertex peripheral family of $H$ by the maximal
cyclic subgroups $D\cap H$ that are loxodromic in $H$, one per
$H$-class. There are finitely many. Indeed if $D$ fixes this vertex
then the intersection is already a noncyclic peripheral. Otherwise
a nontrivial intersection fixes the first edge towards the fixed
vertex or towards the axis of $D$, or an axis edge when the vertex
lies on the axis. Now use \eqref{F} on the two incident edge types.
Each intersection is maximal abelian in $H$. The enlargement is
relatively hyperbolic and preserves relative quasiconvexity by
\cite[Theorems 1.1 and 1.3]{Yang}, since the added subgroups are
relatively quasiconvex and the whole family is malnormal. The
induced peripheral families on either copy of the edge group are
exactly $\A$, by uniqueness of maximal abelian overgroups.

For these structures the edge inclusions are quasi-isometric for
both the ordinary and the relative metrics by
\cite[Theorems 10.1 and 10.5]{Hruska}. The induced cyclic groups
are undistorted inside the abelian peripherals. For relatively
quasiconvex $U,V$ in the vertex group, only finitely many double
cosets $UhV$ have intersection $U\cap hVh^{-1}$ containing a
loxodromic element. For $U=V$ this is
\cite[Corollary 8.7]{HW}. We give the argument for arbitrary $U,V$.
Take such an element $u$ and compare
relative geodesics from $1$ to $u^k$ and from $h$ to $u^kh$.
The connecting sides have fixed relative length for this $h$.
An interior vertex far from both ends is within uniformly bounded
ordinary word distance of the opposite geodesic by relative
quadrilateral thinness \cite[Corollary 3.33]{Osin}.
Relative quasiconvexity therefore puts $U$ and $hV$ at uniformly
bounded ordinary distance, independently of $h$. This proves the
claim. To extend a segment, let $U$ be its stabilizer in the
last vertex group. Treat the two types of incident edges separately.
For each type let $V$ be the corresponding subgroup, $A$ or $B$.
The double cosets $UhV$ count the extensions of that type up to $U$,
after excluding a reversal.

For clarity, the stabilizers required in this argument are
relatively quasiconvex at the last vertex even without (i), (ii).
For one edge this is the hypothesis on the associated subgroups.
When a new edge is added, intersect the preceding stabilizer with
the stabilizer of the new edge in their common vertex group.
This intersection is relatively quasiconvex by
\cite[Corollary 9.5]{Hruska}. It is finitely generated by
\cite[Theorem 9.1]{Hruska}, since its induced peripheral subgroups
are subgroups of finitely generated free abelian groups. Indeed,
the intersection has a finite relative generating set and each
of its finitely many induced peripherals is finitely generated.
It is therefore undistorted in the new free edge group and hence in the
next vertex group. Now apply \cite[Theorem 1.5]{Hruska}.
This proves the assertion by induction. The same proof works with
the original vertex peripherals. In (b) an element of the segment
stabilizer outside every member of $\A$ is loxodromic at every
vertex of the segment, by the description of the induced
peripherals and uniqueness of the maximal abelian overgroup.
This proves the required finiteness.

\section{Counting subwords in cyclic annuli}\label{sec:defect}
The purpose of this section is to define a length function on
conjugacy classes of nontrivial elements of $A$ and to state the
estimate we need for this function. We use either of the two
choices of $\A$ described in Section~\ref{inputs}. The idea is
to count occurrences of short subwords of a cyclically reduced
word which do not occur on the axes of the groups in $\A$.

Let $\LL$ be the set of axes in the basis tree $\T$ of the groups
in $\A$. Only finitely many of these axes pass through a given
vertex. Indeed, $\A$ has finitely many $A$-conjugacy classes and
a generator of each representative acts cocompactly on its axis.
There is a uniform bound $J_0$ on the length of the intersection
of two distinct axes in $\LL$. To see this, translate a vertex
of the intersection to $1$ and observe that two periodic lines
with a common ray coincide. Take $J_0=0$ if $\LL$ is empty.

Fix an integer $R\ge1$ with $2R-1>J_0$. A vertex of a line is
\emph{marked} if the segment of length $2R$ centered there lies
on no axis in $\LL$. The segments centered at two consecutive
unmarked vertices overlap in $2R-1$ edges, so they lie on the same
axis in $\LL$. Thus a line without marks belongs to $\LL$, and
a ray with only finitely many marks eventually follows an axis
in $\LL$. In particular such a ray has a rational endpoint.

Let $\operatorname{Path}_{\rm red}(\T)$ be the set of finite
reduced edge paths in $\T$. Define
$b\colon\operatorname{Path}_{\rm red}(\T)\to\Z_{\ge0}$ by
counting the marked vertices of a path, testing only vertices
with at least $R$ edges on each side. Define
\[
 \len\colon A\setminus\{1\}\longrightarrow\Z_{\ge0}
\]
by taking $\len(c)$ to be the number of $\langle c\rangle$-orbits
of marked vertices on the axis of $c$. Since $\LL$ is $A$-invariant,
$\len$ is constant on conjugacy classes in $A$. A power is counted
with its full multiplicity, so $\len(c^k)=|k|\len(c)$ for $k\ne0$.

Choose one representative of each $A$-conjugacy class in $\A$ with
a cyclically reduced generator. Adjoin all nonidentity elements of
these representatives to the basis of $A$. We call the resulting
word metric the \emph{electric metric}. Denote its word length by
$|\cdot|_{\el}\colon A\to\Z_{\ge0}$ and its stable length by
\[
 \tau_{\el}\colon A\longrightarrow\mathbb R_{\ge0},\qquad
 \tau_{\el}(c)=\lim_{k\to\infty}\frac{|c^k|_{\el}}{k}.
\]
The limit exists by subadditivity. For $x,y\in A$ write $[x,y]$
for the geodesic in $\T$ between them. Uniformly in $x,y\in A$
and $c\ne1$ we have
\begin{equation}\label{compare}
 1+b([x,y])\asymp 1+|x^{-1}y|_{\el},\qquad
 \len(c)\asymp \tau_{\el}(c).
\end{equation}
Here $\asymp$ means that either side is bounded above by a fixed
positive constant times the other. Indeed, discard at most $R$ edges at either end of $[x,y]$,
discarding the entire segment if its length is less than $2R$.
In the remaining segment each maximal string of consecutive
unmarked vertices lies on a single axis in $\LL$, by the
overlap bound. The segment spanned by such a string
has bounded electric length, since a power of a chosen generator
accounts for all but two subwords of bounded length. This gives an
upper bound for $|x^{-1}y|_{\el}$ in terms of $1+b([x,y])$.
Conversely, free reduction of an electric word leaves at most
one subword of each original factor. Only basis letters and the
bounded neighborhoods of the joins can contribute marks.
For the second comparison take $x$ on the axis of $c$ and
$y=c^kx$. Then $b([x,y])=k\len(c)+O(R)$ and the lengths of
$x^{-1}c^kx$ and $c^k$ differ by at most $2|x|_{\el}$. Divide by
$k$ and let $k\to\infty$.

A \emph{cyclic annulus} is a pair $(V,c)$, where
$V=(E_0,\ldots,E_q)$ is a finite geodesic edge path in $T$ and
$1\ne c\in K_V$. We call the position indexed by $j$ a \emph{row}.
Choose $g_j\in G$ with $g_je=E_j$. The coordinate homomorphism
\[
 K_V\longrightarrow A,\qquad x\longmapsto g_j^{-1}xg_j
\]
is injective. Write $c_j=g_j^{-1}cg_j$. A different choice of $g_j$
conjugates $c_j$ in $A$ and hence leaves $\len(c_j)$ unchanged.

\begin{thm}[Relative length estimate]\label{area}
With either convention (a) or (b), there exists $C>1$ such that
all cyclic annuli satisfy
\begin{equation}\label{estimate}
 \sum_{j=0}^q\len(c_j)\le C\bigl(\len(c_0)+\len(c_q)\bigr).
\end{equation}
Consequently, for every $\lambda>1$ and all sufficiently large
$m$, every annulus indexed by $[-m,m]$ satisfies
\[
 \max\{\len(c_{-m}),\len(c_m)\}\ge\lambda\len(c_0).
\]
\end{thm}

To deduce the last assertion from \eqref{estimate}, put
$S_k=\sum_{j=-k}^k\len(c_j)$ for $0\le k\le m$. Applied to the
subannulus on $[-k,k]$, the estimate gives
$S_k\le C(S_k-S_{k-1})$ for $1\le k\le m$. Hence
\[
 \max\{\len(c_{-m}),\len(c_m)\}
 \ge\frac{S_m}{2C}\ge\frac{(1-1/C)^{-m}}{2C}\len(c_0).
\]
If $A=1$ there are no cyclic annuli. If $A\ne1$
and $H$ is abelian, the tree is a line and $D=G$ in both
conventions. The only line in the basis tree of $A$ has no marks,
so \eqref{estimate} holds. For the rest of the proof of
Theorems~\ref{area} and~\ref{comb} assume $A\ne1$ and $H$
nonabelian. We prove \eqref{estimate} in the next three sections.

\section{A stationary measure on paths and lines}\label{sec:measure}
We prove \eqref{estimate} by contradiction. Suppose that there
is no constant $C$ satisfying \eqref{estimate}. In this section
we use a sequence of cyclic annuli violating the inequality for
arbitrarily large $C$ to construct a nonzero measure on pairs
$(W,\ell)$, where $W$ is a path in $T$ and $\ell$ is a line in
$\T$. The essential property of this measure is its invariance
under a change of the distinguished edge of $W$.

\subsection{Paths and lines}
A \emph{centered path} $W=(E_j)_{j\in J_W}$ is a geodesic edge
path in $T$ with $E_0=e$. Its index set $J_W$ is an interval in
$\Z$ containing zero. Either end may be finite or infinite.
We write $W_j=E_j$ and retain the sign of the traversal of each
edge, positive for the given orientation and negative for its
reverse. A path with $J_W=\Z$ is called \emph{bilateral}.
Let $\Omega$ consist of the pairs $(W,\ell)$ in which $W$ is
a centered path and $\ell$ is an unoriented line of $\T$ satisfying
\[
             \ell\in\bd\Lambda K_U
\]
for every finite subpath $U$ of $W$ containing $e$. Thus both
endpoints of $\ell$ belong to $\Lambda K_U$. Give the paths the
product topology, taking the signed actual edges and a symbol for
missing indices to be discrete. Give the lines the topology of
agreement on finite segments and $\Omega$ the induced product
space topology.

\subsection{Changes of coordinates}
For $j\in\Z$ and $h\in G$ put
\[
 \Omega_{j,h}=\{(W,\ell)\in\Omega:j\in J_W,\ W_j=he\},
 \qquad S_h=A\cap hAh^{-1}.
\]
The equality $W_j=he$ refers to the underlying edge, irrespective
of the sign of traversal. The group $S_h$ is the full pointwise
stabilizer of the segment between $e$ and $he$. Thus
$S_h$ and $S_{h^{-1}}$ are finitely generated by the segment
argument of Section~\ref{inputs}. The isomorphism
\[
 \theta_h\colon S_h\longrightarrow S_{h^{-1}},\qquad
 x\longmapsto h^{-1}xh
\]
induces a homeomorphism
$\partial\theta_h\colon\Lambda S_h\to\Lambda S_{h^{-1}}$.
Write $\bd\theta_h\colon\bd\Lambda S_h
\to\bd\Lambda S_{h^{-1}}$ for the induced map on unordered
pairs of distinct points, given by
$\{\xi,\eta\}\mapsto\{\partial\theta_h(\xi),\partial\theta_h(\eta)\}$.
Define
\[
\begin{aligned}
 \Phi_{j,h}\colon\Omega_{j,h}&\longrightarrow\Omega_{-j,h^{-1}},\\
 (W,\ell)&\longmapsto
 \left((h^{-1}E_{j+k})_{k\in J_W-j},\ \bd\theta_h(\ell)\right).
\end{aligned}
\]
The line in the image is the line in the coordinates of row $j$.
Indeed $\ell\in\bd\Lambda S_h$. To check the defining condition
on any finite interval in the image, enlarge the corresponding
interval in $W$ to include $0$ and $j$. The conjugation on its
stabilizer is the restriction of $\theta_h$. This also proves
compatibility of successive changes of coordinates. Each
$\Phi_{j,h}$ is a homeomorphism between open and closed subsets
with inverse $\Phi_{-j,h^{-1}}$. For $p\in A$ the map
$\Phi_{0,p^{-1}}$ is the action $(W,\ell)\mapsto(pW,p\ell)$
of $p$ on $\Omega$.

\subsection{The pairs to be removed}
Call a line \emph{rational} if it is the axis of some
$1\ne a\in A$, and \emph{irrational} otherwise. For a rational
line its stabilizer in $A$ is the maximal cyclic subgroup
containing $a$. We call this subgroup the root subgroup of the
line. For a rational pair, meaning a pair with rational line, a
nonzero power of $a$ fixes each prescribed finite subpath of $W$,
where the exponent may depend on the subpath.
This follows from the limit set intersection identity in
Appendix~\ref{app:B}. Consequently in every row the line is
rational, and on conjugating its root subgroup back into $G$
by the chosen $h$ we obtain a subgroup commensurable with
$\langle a\rangle$. All these subgroups have the same maximal
abelian overgroup $C_G(a)$. Applying the inverse change of
coordinates shows that irrational lines remain irrational.

Remove from $\Omega$ the pairs for which $\ell$ is the axis of
$D\cap A$ and $W\subseteq Z_D$ for some maximal abelian group
$D$ containing $\Z^2$. Write $\X$ for the remaining space and
$\X_{j,h}=\X\cap\Omega_{j,h}$. The removed pairs are precisely
those for which the line in every row belongs to $\LL$. In fact
membership in $\LL$ at one row specifies the same group
$D=C_G(a)$ in the original coordinates, and puts the corresponding
edge in $Z_D$. In convention (b) this already gives
$W\subseteq T_D$, since every edge stabilizer contains a nonzero
power of $a$. In either convention the deletion is invariant
under the changes of coordinates. We continue to denote their
restrictions $\X_{j,h}\to\X_{-j,h^{-1}}$ by $\Phi_{j,h}$.

\subsection{A compact open set}
Put
\[
 \B=\{(W,\ell)\in\X:1\in\ell\text{ and }1\text{ is marked on }\ell\}.
\]
We claim that $\B$ is compact and open. Openness follows from
the definition of a mark. To prove compactness, fix a finite interval
about zero, the part of it occupied by $W$, and the traversal signs.
Let $U$ be the resulting segment. We first count the possible
$A$-orbits of $U$ for pairs in $\B$.

If $K_U$ is noncyclic, Lemma~\ref{lem:rank} bounds their number by
$\rr(A)$, reversing the traversal if necessary. A trivial stabilizer
carries no line. Suppose $K_U=\langle c\rangle$ is infinite cyclic.
Then $\ell$ is the axis of $c$. In convention (b), if $c$ belonged
to any member of $\A$, this axis would be in $\LL$ and would have
no mark. Thus $c$ lies outside every member of $\A$. The count of
Section~\ref{localfinite} applies. In convention (a) that count
already applies to every nontrivial stabilizer.

Fix a representative $U$ of such an orbit. For $p\in A$
we have $1\in Y(K_{pU})$ precisely when $p^{-1}\in Y(K_U)$, and
$pU=p'U$ precisely when $K_U p^{-1}=K_U(p')^{-1}$. Hence the translates
whose hull contains $1$ correspond to vertices of the finite core
$C(K_U)$. There are only finitely many actual segments at this level.

The lines through $1$ form a compact space. Diagonal extraction now
gives a limiting path and line, allowing either end of the path to
be finite. At each fixed level the condition
$\ell\in\bd\Lambda K_U$ is closed. The mark at $1$ persists in the
limit and excludes deletion. This proves compactness.

Every pair in $\X$ can be moved into $\B$ by changing the
distinguished edge and translating a mark to $1$. Indeed if this
were impossible every row would be unmarked and the pair would
have been deleted. Thus $\X$ is locally compact and second countable.
Each compact subset is covered by finitely many inverse images of
$\B$ under fixed changes of coordinates.

\subsection{Construction of the measure}
For a measurable map $f\colon X_1\to X_2$ and a measure $\rho$
on $X_1$, its pushforward $f_*\rho$ on $X_2$ is given by
$(f_*\rho)(E)=\rho(f^{-1}(E))$. We call a Radon measure $\rho$
on $\X$ \emph{stationary} if for every $j\in\Z$ and every $h\in G$,
\[
 (\Phi_{j,h})_*(\rho|_{\X_{j,h}})=\rho|_{\X_{-j,h^{-1}}}.
\]
Here $\rho|_U$ denotes restriction to the indicated subspace $U$.

By the assumed failure of \eqref{estimate}, choose a sequence of
annuli $(V,c)$ indexed by $i$, suppressing $i$ on the individual
rows and elements, such that
\[
 B_i=\sum_{j=0}^q\len(c_j)>0,\qquad
 \frac{\len(c_0)+\len(c_q)}{B_i}\longrightarrow0.
\]
For each $j$ put $\mathcal F_j=\langle c\rangle\backslash
\{g\in G:ge=E_j\}$. Here $\langle c\rangle$ acts by left
multiplication, since $c$ fixes each edge of $V$. Call an
element $g$ with $ge=E_j$ a \emph{frame} at row $j$, and write
$[g]$ for its orbit. Define
\[
\begin{aligned}
 F_j\colon\mathcal F_j&\longrightarrow\X,\\
 [g]&\longmapsto
 \left((g^{-1}E_{j+k})_{-j\le k\le q-j},\
       \ax_{\T}(g^{-1}cg)\right).
\end{aligned}
\]
The pair is independent of the representative since $c$ fixes $V$
pointwise. Its line satisfies the limit set condition for the same
reason. Deletion would give $\len(c_j)=0$ at every row, contrary
to $B_i>0$. For $x\in\X$ let $\delta_x$ denote the unit point
mass at $x$. Define
\[
 \mu_i=\frac{1}{B_i}\sum_{j=0}^q\ \sum_{[g]\in\mathcal F_j}
                        \delta_{F_j([g])}.
\]
We count distinct frame orbits with their full multiplicity even
when they give the same pair.

Exactly $\len(c_j)$ orbits at row $j$ give pairs in $\B$.
Indeed, writing $g=g_jp$, we can identify these orbits with the
marked vertices $p$ on the axis of $c_j$ modulo $\langle c_j\rangle$.
Thus $\mu_i(\B)=1$. For a change of coordinates $\Phi_{k,h}$,
right multiplication by $h$ gives a bijection
\[
 F_j^{-1}(\X_{k,h})\longrightarrow
 F_{j+k}^{-1}(\X_{-k,h^{-1}}),\qquad [g]\longmapsto[gh]
\]
whenever $0\le j+k\le q$. Otherwise the domain is empty.
This proves invariance of $\mu_i$ under all the partial maps.
The finite covers by inverse images of $\B$ now give uniform
bounds on every compact set. In particular each $\mu_i$ is Radon.

By passing to a subsequence we obtain a stationary Radon measure
$\mu$ with $\mu(\B)=1$. Indeed, one may diagonalize on a
countable basis of compact open sets and their finite unions.
The limiting values are finitely additive, and a disjoint cover
of a compact open set by compact open sets has only finitely many
nonempty members. The measure extension theorem therefore gives
a locally finite Borel measure on $\X$, which is Radon since
$\X$ is locally compact and second countable. Invariance passes
to the limit on compact open sets and hence on all Borel sets.
The event that the central row is first or last is open and
closed. Its intersection with $\B$ has $\mu_i$-mass at most
$(\len(c_0)+\len(c_q))/B_i$. It follows that
\begin{equation}\label{end}
 \mu\{(W,\ell)\in\B:0\text{ is an endpoint of }J_W\}=0 .
\end{equation}

\begin{lemma}\label{rational}
Almost every pair for $\mu$ has a bilateral path, an irrational
line and noncyclic stabilizers on all finite subpaths.
\end{lemma}

\begin{proof}
If the line at a finite endpoint of $J_W$ has a mark, we can
move that row to index zero and that mark to $1$. There are
only countably many maps $\Phi_{j,h}$. By stationarity and
\eqref{end}, almost surely the line at every finite endpoint
has no marks, and so belongs to $\LL$. If there are two finite
endpoints, their edges lie in the same $Z_D$ by the observation
about root subgroups. Convexity of $Z_D$ would then force deletion.
Thus almost every pair with a finite endpoint has a rational line.

Consider a rational pair satisfying this conclusion about its
endpoints. Write $a$ for a generator of the root subgroup of
$\ell$ and put $D=C_G(a)$, with the convention $Z_D=\varnothing$
if $D$ contains no $\Z^2$. The path has an infinite tail outside
$Z_D$. Indeed, its intersection with $Z_D$ is an interval
containing every finite endpoint, and the path is not contained
in $Z_D$.

At each row take the $A$-conjugacy class of the root subgroup
of its line. Call this the \emph{root class} of the row. It is
independent of the choice of frame. On the outside tail the same
root class cannot occur twice with the same traversal sign.
Otherwise choose frames $g_j,g_k$, $j<k$, so that the two root
subgroups in $A$ coincide. Then $u=g_kg_j^{-1}$ takes $E_j$
to $E_k$ and commensurates $\langle a\rangle$, since the two
root subgroups in the original coordinates are commensurable
with $\langle a\rangle$. By CSA, $u$ centralizes $a$. The
positive-length path between the two edge midpoints concatenates
with its $u$-translates without backtracking by equality of the
traversal signs. Thus $u$ is a translation and its axis contains
both edges. Some nonzero power of $a$ fixes $E_j$ and hence all
its $u$-translates. Together this power and $u$ generate a copy
of $\Z^2$ in $D$, with axis $L_D$. This puts both edges in $Z_D$,
a contradiction.

We show that at most countably many paths are possible for each
initial rational line. Call two consecutive edges a \emph{turn}.
Only finitely many incoming root classes are possible for turns
on the outside tail with cyclic stabilizer. Indeed, this stabilizer
determines the root class, and the fixed-length finiteness in
Section~\ref{localfinite} applies. In (b) it applies because a
power of $a$ fixing such a turn belongs to no designated cyclic
subgroup in its incoming edge.

For turns with noncyclic stabilizer, fix the incoming edge, its
traversal sign and its root subgroup. Put $E=I$ for a positive
traversal and $E=J$ for a negative traversal. If there are two
possible continuations, a common nonzero power of a generator of
the root subgroup lies in $pEp^{-1}\cap p'E(p')^{-1}$ for some
$p,p'\in A$ with $pE\ne p'E$. Conjugating by $p^{-1}$
puts that power in $E\cap xEx^{-1}$ with $x=p^{-1}p'\notin E$. The
off-diagonal intersections of Section~\ref{inputs} therefore give
only finitely many exceptional incoming root classes.

By nonrepetition, beyond a finite initial segment each outside
tail has a unique continuation. The same argument works backwards.
In (a) any tail remaining on $L_D$ is determined by its direction,
and in (b) a surviving rational pair has no row in $\LL$. Since
there are countably many choices for a finite segment, this proves
the required countability.

An atom at such a pair would give infinitely many distinct atoms
of the same mass in $\B$, by moving along the outside tail and
recentering a mark in each row. Distinctness follows from
nonrepetition. This contradicts $\mu(\B)=1$. There are countably
many rational lines, so the rational pairs under consideration
have zero mass. This also excludes finite endpoints almost surely.
Finally a cyclic stabilizer carries only a rational line.
\end{proof}

\section{Concentration on finite graphs}\label{concentration}
We show that almost every pair $(W,\ell)$ can be studied in
one of finitely many components of the inverse limit $\G$.
This will allow us to fix $W$ in Section~\ref{return}.
By Lemmas~\ref{rational} and~\ref{lem:rank}, almost every path
is bilateral and has constant traversal sign. Reversal of the
indexing, with reversal of the traversal signs, defines an
involution $\jmath\colon\X\to\X$ that leaves the line fixed and
interchanges $\Phi_{j,h}$ and
$\Phi_{-j,h}$ by conjugation. After pushing $\mu$ forward by
this involution if necessary, restrict it to the positive
bilateral paths. This gives a nonzero stationary measure, which
we still denote by $\mu$.

We call a pair \emph{supported} if each of its neighborhoods
in $\X$ has positive $\mu$-measure. We use the terms supported
path and supported line for the two entries of such a pair.
The partial homeomorphisms $\Phi_{j,h}$ preserve the support
on their domains. Every supported path is positive and bilateral
and has noncyclic stabilizer on every finite interval. Indeed,
failure of any of these properties would be witnessed on a finite
interval and thus on an open set of measure zero.

For a supported pair $(W,\ell)$ we have $\ell\subseteq Y_W$.
By the description of $\G$ in Section~\ref{inputs} the quotient
map $\rho_W\colon Y_W\to\Delta_W$, $x\mapsto K_Wx$, projects $\ell$ to an
immersed path in a component of $\G$. Denote the level projections
by $\pi_n\colon\G\to\Gamma_n$. In particular the vertex $x\in\ell$
projects at level $n$ to the actual segment $x^{-1}W[-n,n]$.

Any sequence of supported pairs whose lines pass through a fixed
vertex of $\T$ has a subsequence converging in $\Omega$. This
follows by the diagonal argument of Section~\ref{sec:measure},
using the rank bound and the finite cores at each level.
The limiting path still has the properties above and the
limiting line lies in its tree $Y_W$. If the pair survives
deletion, it is still in the support.

\begin{lemma}\label{rays}
No supported line projects into an attached infinite ray of a
branching component of $\G$.
\end{lemma}

\begin{proof}
Suppose it does. In one direction the line follows an infinite lift
$r_0,r_1,\ldots$ as in \eqref{drift}. Denote the path by $W$ and
the lifted endpoint by $\xi$. Use the return $v$ of
Section~\ref{inputs}. Write $p$ for the signed index of $ve$
in $W$. The change of coordinates
$\Phi_{p,v}\colon\X_{p,v}\to\X_{-p,v^{-1}}$ fixes the path $W$
and acts on lines by $\bd\theta_v$.
Choose $j_0$ far enough out that the projections from $r_{j_0}$
on have degree two and \eqref{drift} holds.

Fix $s>j_0$. For all sufficiently large $N$ depending on $s$,
every supported pair $(W',\ell')$ with
$[r_s,r_N]\subseteq\ell'$ satisfies
\begin{equation}\label{extension}
 W'_p=ve,\qquad [r_{j_0},r_N]\subseteq\ell'.
\end{equation}
If not, a subsequence with $N\to\infty$ gives a limit through
$r_s$ sharing the endpoint $\xi$. At any fixed level two distinct
positive segments would have at most cyclic common stabilizer.
Their limit sets cannot share the irrational point $\xi$, by the
limit set intersection identity for finitely generated subgroups of
a free group. The limiting path is therefore $W$. Its line lies in
$Y_W$ and degree two forces continuation back to $r_{j_0}$.
Both required finite conditions now hold eventually, a contradiction.

There is a constant $b_0$, independent of $s,N$, such that the
image line under the return comes within $b_0$ of both
$r_{f(j_0)}$ and $r_{f(N)}$. Indeed \eqref{extension} puts the
endpoints of $\ell'$ in $\Lambda S_v$. In a basis tree of $S_v$ take
the line with these endpoints. Its two images in $\T$ by inclusion
and by $\theta_v$ are uniform quasi-geodesics. For each
$j\in\{j_0,N\}$ the point $s_j$ is uniformly close to $\ell'$.
Thus the lower quasi-isometry bound for the
first embedding and the upper one for the second give the assertion
by \eqref{drift}.

Choose an integer $b>b_0$, then $s>\max\{j_0,f(j_0)+b\}$.
Let $U_N$ be the supported pairs whose lines contain $[r_s,r_N]$.
For every sufficiently large $N$, $f(N)-N>b+1$. The geodesic
joining the two indicated neighborhoods contains $[r_s,r_{N+1}]$.
Consequently $U_N\subseteq\X_{p,v}$ and
\[
                \Phi_{p,v}(U_N)\subseteq U_{N+1}\subseteq U_N.
\]
Each $U_N$ has positive measure, since the finite segment condition
defines an open neighborhood of our supported pair. The lifted
endpoint $\xi$ is irrational, so the ray has infinitely many marks.
For all large $N$ the segment $[r_s,r_N]$ contains one fixed mark
and its full length-$2R$ neighborhood. Translating this mark to $1$
puts $U_N$ in $\B$, so $\mu(U_N)<\infty$. Stationarity gives
$\mu(U_N)=\mu(U_{N+1})$ for all such $N$. By continuity from above
the intersection has positive measure, and every line in it contains
the entire ray from $r_s$.

Translate this intersection by $r_j^{-1}$ for infinitely many
marked vertices far out on the ray. The resulting sets have the
same mass in $\B$. Their prescribed endpoints $r_j^{-1}\xi$
are distinct by irrationality. Each unoriented line can occur in at
most two of these sets, since it has two endpoints. This contradicts
$\mu(\B)<\infty$.
\end{proof}

In each branching component choose a finite connected subgraph
containing all the circuits and branch vertices, with just the
attached rays remaining. We call this subgraph the \emph{finite
part} of the component.

\begin{lemma}\label{finite}
Every supported line projects entirely into the finite part of a
branching component.
\end{lemma}

\begin{proof}
Let $C$ be the union of the finite parts. There are only finitely
many branching components, so $C$ is finite and $\pi_n$ embeds $C$
for all sufficiently large $n$. No projected supported line can
leave $\pi_n(C)$ for arbitrarily large $n$. Otherwise orient each
such line to traverse an edge outside $\pi_n(C)$ starting at a
vertex of $\pi_n(C)$. If $x\in\T$ lies over the initial vertex
of this edge on the line, translate the pair by $x^{-1}$. We
call this operation rebasing at $x$. Pass to a subsequence with
the same vertex of $C$ and the same exiting letter. At each
fixed lower level the new vertex is the
projection of that fixed vertex of $C$. The limiting line uses the
exiting edge, which is outside $C$ by uniqueness of outgoing labels.
It enters an attached ray. Its endpoint there is irrational, so
the limit survives deletion, contrary to Lemma~\ref{rays}.

Suppose a supported line based at $1$ projects outside $C$ at
some fixed level $n$ large enough for the preceding conclusion,
where $C$ denotes its embedded image. Its entire projection there
misses $C$.
At each $k>n$ the projected line in $\Gamma_k$ must meet a branch
vertex. Indeed an immersed infinite path avoiding branches in a
finite graph of minimum degree two would lie in a circle component,
whereas all the cores at this level are noncyclic and connected
individually. Rebase at such a branch and let $k\to\infty$.
The resulting inverse-limit vertex is branching by immersion,
nested outgoing labels and compactness. Yet at level $n$ it projects
outside $C$, which is impossible. This last contradiction concerns
vertices alone, even if the limiting pair would be deleted.

Thus every sufficiently high projection of the line lies in the
image of $C$. Injectivity on $C$ and compatibility now give the
claim in $\G$.
\end{proof}

\section{Relative currents and the return automorphism}\label{return}
We complete the proof of Theorem~\ref{area} in this section.
First we obtain a nonzero invariant measure on a space of lines
of a finitely generated free group. We then use growth of
conjugacy classes to show that such a measure cannot exist.

By Lemma~\ref{finite} there is a positive bilateral path
$W$ for which
\[
              \X_W=\{(W',\ell)\in\X:W'=W\}
\]
has positive measure. Indeed, the support has full measure, there
are only finitely many branching components, and each represents
only countably many paths, the translates of one path by $A$.

The pointwise stabilizer $K_W$ is free of finite rank,
since it is the fundamental group of $\Delta_W$. The inverse
image in $Y_W$ of the finite part of $\Delta_W$ is a connected
tree on which $K_W$ acts cocompactly. Indeed, removing the attached
rays induces an isomorphism of fundamental groups. Thus every
supported line with path $W$ has both endpoints in $\Lambda K_W$.
A positive period $p$ of the component under change of distinguished
edge gives an element $v\in G$ translating $W$ by $p$ edges.
Since $v$ normalizes $K_W$, we obtain the \emph{return automorphism}
\[
                 \alpha\colon K_W\longrightarrow K_W,\qquad
                 x\longmapsto v^{-1}xv.
\]

\subsection{Periodic conjugacy classes}
The conjugacy class of $c\in K_W$ is \emph{periodic} under $\alpha$
if $\alpha^q(c)$ is conjugate to $c$ in $K_W$ for some $q>0$.
Within $\bd\Lambda K_W$ the lines deleted at $W$ are precisely
the axes of nonidentity elements of $K_W$ with periodic conjugacy
class. Indeed, if $u\alpha^q(c)u^{-1}=c$ for $u\in K_W$ and
$c\ne1$, the element $uv^{-q}$ translates $W$ and centralizes
$c$. Thus $D=C_G(c)$ contains $\Z^2$ and $W=L_D$, so the axis
of $c$ is deleted.

Conversely, suppose that $\ell\in\bd\Lambda K_W$ is deleted for
$D$. A nonzero power $c$ of a generator of $D\cap A$ belongs
to $K_W$ by the limit set intersection identity. Moreover
$W\subseteq Z_D$ implies $W=L_D$ in either convention. Choose
a translation $d\in D$ on $W$. There are integers $k\ne0$
and $q>0$ such that $d^k$ and $v^{-q}$ induce the same
translation on $W$. Then $u=d^kv^q\in K_W$ and
$u\alpha^q(c)u^{-1}=c$, proving periodicity.

If $K_W$ is trivial it has empty boundary. If $K_W$ is cyclic every
conjugacy class is periodic. Both cases contradict the positive
measure on $\X_W$, so $\rk K_W\ge2$.

\subsection{Polynomial subgroups}
For an automorphism of a free group of finite rank, a conjugacy
class grows \emph{polynomially} if its cyclically reduced length
under the $n$th iterate is bounded by a polynomial in $n$.
The automorphism is polynomially growing if this holds for every
class. For $u\in K_W$ put
$\operatorname{Inn}(u)\colon K_W\to K_W$, $x\mapsto uxu^{-1}$.
Following \cite[Section 1]{Levitt}, call $U\le K_W$ a
\emph{polynomial subgroup} of $\alpha$ if some
$\operatorname{Inn}(u)\alpha^q$, $q>0$, maps $U$ onto itself
and restricts to a polynomially growing automorphism of $U$.

By \cite[Proposition 1.4]{Levitt} there are finitely many
$K_W$-conjugacy classes of nontrivial maximal polynomial subgroups.
They form a malnormal family up to conjugacy. A nonidentity
element has polynomially growing conjugacy class if and only if
it belongs to one of these subgroups or a conjugate. Each such
subgroup is cyclic. Otherwise \cite[Lemma 1.5]{Levitt} gives an
automorphism $\operatorname{Inn}(u)\alpha^q$, $q>0$, with a
nonabelian fixed subgroup. The nonidentity element $uv^{-q}$
would centralize that subgroup, contradicting CSA. By malnormality
the cyclic subgroups are maximal cyclic in $K_W$.

Denote their conjugacy classes by $\CC$. The automorphism
$\alpha$ permutes $\CC$. A positive power preserving a cyclic
subgroup up to conjugacy sends a generator to a conjugate of
itself or its inverse. Hence every element of these subgroups
has periodic conjugacy class. Conversely every periodic conjugacy
class grows polynomially. Thus $\CC$ describes exactly the axes
deleted at $W$.

\subsection{Relative currents and counting currents}

For any free group $M$ of finite rank at least two with a fixed
basis, let $\CC$ be a finite, possibly empty, family of conjugacy
classes of maximal cyclic subgroups. Write $\partial M$ for the boundary of the basis tree of $M$
and $\partial^2 M$ for the set of unordered pairs of distinct
points in $\partial M$. Let $\LL_M$ consist of the axes of
representatives of the classes in $\CC$ and their translates
in that tree. Put
\[
               Y=\partial^2 M\setminus\LL_M .
\]
The action of $M$ on the basis tree induces an action
$M\times Y\to Y$, $(g,L)\mapsto gL$. A \emph{relative current}
on $(M,\CC)$ is an $M$-invariant Radon measure on $Y$. Denote
the set of these currents by $\mathcal J$. We use unoriented
lines throughout. An automorphism $\beta\colon M\to M$ permuting
$\CC$ induces the boundary homeomorphism
$\partial\beta\colon\partial M\to\partial M$. On lines it induces
\[
 \beta_Y\colon Y\to Y,\quad
 \{\xi,\eta\}\longmapsto\{\partial\beta(\xi),\partial\beta(\eta)\}.
\]
The induced map on currents is
$\beta_*\colon\mathcal J\to\mathcal J$,
$\nu\mapsto(\beta_Y)_*\nu$. Thus for a Borel set $E\subseteq Y$
we have $(\beta_*\nu)(E)=\nu(\beta_Y^{-1}(E))$.

Apply these definitions to $K_W$ and the conjugacy classes of its maximal polynomial subgroups. The inclusion $K_W\hookrightarrow A$ induces a
homeomorphism $\partial K_W\to\Lambda K_W$ and hence a homeomorphism
$\iota\colon\partial^2 K_W\to\bd\Lambda K_W$. By the description of the
deleted lines, the map
\[
        i\colon Y\longrightarrow\X_W,\qquad L\longmapsto(W,\iota(L))
\]
is a homeomorphism onto the relatively closed subset of pairs
whose lines have endpoints in $\Lambda K_W$. This subset has full
measure in $\X_W$. The formula $\nu(E)=\mu(i(E))$ for Borel
$E\subseteq Y$ defines a nonzero Radon measure on $Y$. It is a
relative current by stationarity under $\Phi_{0,m^{-1}}$ for
$m\in K_W$. For $\beta=\alpha$ the map on lines is $\alpha_Y\colon Y\to Y$. Since $\Phi_{p,v}\circ i=i\circ\alpha_Y$, we have
$\alpha_*\nu=\nu$.

We next prove a fact about relative currents on an arbitrary free group $M$ of finite rank at least two. It will
allow us to test a length inequality on this particular current.
Use the marking rule of Section~\ref{sec:defect} for $\LL_M$,
choosing $R$ so that distinct axes overlap in fewer than $2R-1$
edges. Put
\[
 \B_M=\{L\in Y:1\in L\text{ and }1\text{ is marked on }L\}.
\]
Every line in $Y$ has a mark. The set $\B_M$ is compact and
open, and its translates cover $Y$. A ray with finitely many
marks ends on a member of $\LL_M$. Define
$\len_M\colon M\setminus\{1\}\to\Z_{\ge0}$ by letting
$\len_M(g)$ count the marked vertices in a full period of
the axis of $g$ under $\langle g\rangle$.

Call $1\ne g\in M$ \emph{nonperipheral} if it belongs to no
subgroup in the classes $\CC$. For such a $g$ write $g=h^m$, where $m>0$ and
$h$ is not a proper power. The \emph{counting current} $\eta_g$
assigns mass $m$ to each distinct translate of the axis of $h$
and zero to the complement of that orbit. It is Radon since only
finitely many such axes pass through a given vertex. For a compact open set $D\subseteq Y$ we call the evaluation map
$\mathcal J\to\mathbb R_{\ge0}$, $\rho\mapsto\rho(D)$, a \emph{test}.

\begin{prop}\label{match}
Let $\nu$ be a nonzero $M$-invariant Radon measure on $Y$ giving
mass zero to the set of lines with only finitely many marks.
For any finite list of compact open sets
$D_1,\ldots,D_s\subseteq Y$ there is a finite positive linear
combination $\sigma$ of counting currents of nonperipheral elements
such that
\[
              \sigma(D_i)=\nu(D_i)\qquad(1\le i\le s).
\]
The zero-mass hypothesis holds automatically if $\beta_*\nu=\nu$
for some $\beta\in\operatorname{Aut}(M)$ permuting $\CC$ such that
$Q=M\rtimes_\beta\langle z\rangle$ is CSA, where $zgz^{-1}=\beta(g)$.
\end{prop}

\begin{proof}
We prove the last assertion first. For this purpose assume
that $\beta$ and $Q$ are as in the proposition. The height
homomorphism $Q\to\Z$ sends $gz^j$ to $j$ for $g\in M$.

The set of lines in $Y$ with only finitely many marks is countable.
Indeed, both ends of each such line are endpoints
of axes in the countable family $\LL_M$. The corresponding two
maximal cyclic subgroups $C_1,C_2$ are distinct, since the line
itself was not deleted. Suppose a line $L$ of this kind has
positive mass. Every $\beta_Y^i L$ has the same mass, and every
$M$-orbit of these lines meets $\B_M$. As $\nu(\B_M)<\infty$, there
exist $r>0$ and $d\in M$ such that $\beta_Y^r L=dL$.

Conjugation by $h=d^{-1}z^r$ on $M$ preserves the endpoint pair
of $L$, since an inner automorphism of $M$ induces left translation
on its boundary. Thus $h^2$ fixes both endpoints, hence normalizes
their stabilizers $C_1,C_2$ in $M$. By CSA it centralizes both.
Since $h^2$ has nonzero height in $Q$, it is nontrivial and
has abelian centralizer by CSA. Two distinct maximal cyclic subgroups of a free group
cannot commute. This contradiction excludes all such atoms.

We now use only the zero-mass hypothesis and $M$-invariance.
Let $Y_1$ consist of the lines in $Y$ through $1$, and let
$\widetilde Y_1$ be their oriented versions. Let
$\pi\colon\widetilde Y_1\to Y_1$ forget the orientation. Give
both orientations the full mass of the underlying line by putting
\[
 \lambda(E)=\int_{Y_1}\#(E\cap\pi^{-1}(L))\,d\nu(L)
 \qquad(E\subseteq\widetilde Y_1\text{ Borel}).
\]
Reading an oriented line with origin $1$ gives a bi-infinite
reduced word. The shift $S\colon\widetilde Y_1\to\widetilde Y_1$
moves to the next vertex and translates that vertex to $1$.
It is invertible and preserves $\lambda$, as one sees by
partitioning according to the first letter and using $M$-invariance.

Put $K=\pi^{-1}(\B_M)$. Then $0<\lambda(K)=2\nu(\B_M)<\infty$.
Let $K_+$ and $K_-$ consist of the points of $K$ with a later
mark and with an earlier mark, respectively. Define the return
time $r\colon K_+\to\Z_{>0}$ by $r(x)=\min\{j>0:S^jx\in K\}$.
The first return map is
\[
 \mathcal R\colon K_+\longrightarrow K_-,\qquad
 \mathcal R(x)=S^{r(x)}x.
\]
Its inverse $\mathcal R^{-1}\colon K_-\to K_+$ moves to the
previous mark. Partitioning by the
return time shows that $\mathcal R$ preserves measure. The set of first marks with
infinitely many later marks has disjoint images under $\mathcal R^i$ for
$i\ge0$, all of equal measure in $K$. It has measure zero, as do
all those images. Reverse orientation for the analogous assertion
about last marks. Together with the preceding paragraph this proves
that $\mathcal R$ is an invertible measure-preserving transformation on a
conull subset of $K$. We have used no finiteness of the measure
of the entire space of lines through $1$.

It suffices to consider compact open subsets of $\B_M$.
Cover each $D_i$ by finitely many translates of $\B_M$. Partition it
into disjoint compact open pieces subordinate to that cover and
translate the pieces separately into $\B_M$. Equality of the two
measures on these translated pieces suffices by invariance, even if
the translated pieces overlap. On $\B_M$ every compact open condition
is determined by a sufficiently long finite centered segment. Choose
a single $n\ge R$ valid for all pieces. We need only match the masses
of oriented words of length $2n$ centered at a mark, with the two
orientations then counted as above.

We reduce the problem to a system of linear equations on a finite graph.
Take the directed graph with the reduced $(2n-1)$-letter words as
vertices. Each reduced $2n$-letter word $w$ gives an edge from
its prefix to its suffix of length $2n-1$. Declare this edge marked
if the central $2R$ letters give a mark. Almost every point of $K$ determines
a directed path starting with a marked edge. Read up to, but
excluding, the next marked edge. The terminal vertex is the source
of the edge at the next return.

Keep the first edge and erase loops only in the remaining unmarked
part of this path, preserving its endpoints. For example, successively
erase the loop ending at the first repeated vertex of this part.
This operation is measurable by partitioning into finite words.
The shortened path has bounded length, at most one plus the number
of vertices of the graph. Integrate the number of traversals of each
edge in this path against $\lambda|_K$, obtaining a finite nonnegative
weight $f(w)$. Thus $f$ is a function from the edge set to
$\mathbb R_{\ge0}$. At each vertex the excess of outgoing over incoming
weight is the mass of paths starting there minus the mass of paths
ending there, which is zero by $\mathcal R$-invariance. Such a weight
function is called a circulation. For every marked
edge $w$ we have exactly
\[
      f(w)=\lambda\{\text{the centered word is }w\}.
\]
Indeed the initial edge is the only marked edge in the path.
Erasing loops avoids any assumption of integrability of the return
time.

Decompose $f$ into a finite sum of weighted directed circuits by
subtracting the smallest weight along a positive circuit at each
step. Discard circuits without marked edges. Every remaining circuit
reads a cyclically reduced word $g_i$ whose periodic line contains
a mark. It is nonperipheral. The overlap rule gives the same
statement for circuits shorter than $2n$, by periodic repetition.
If the circuit coefficients are $t_i$, put
\[
                        \sigma=\tfrac12\sum_i t_i\eta_{g_i}.
\]
In the oriented lift, the mass on a marked word $w$ is
$\tfrac12(f(w)+f(w^{-1}))=f(w)$, since the original oriented
measure is symmetric. Here $w^{-1}$ denotes reversal with inversion
of the letters. Counting a full period, including multiplicity for
powers, is necessary for this equality. The reduction of the tests
now proves the proposition.
\end{proof}

\subsection{Relative expansion}
We return to $K_W$ and its family $\CC$ of conjugacy classes of maximal polynomial subgroups.
\begin{lemma}\label{nocurrent}
Let $\alpha\colon K_W\to K_W$ be the return automorphism.
If $\nu$ is a relative current on $(K_W,\CC)$ and
$\alpha_*\nu=\nu$, then $\nu=0$.
\end{lemma}

\begin{proof}
Suppose, to the contrary, that $\nu\ne0$ and $\alpha_*\nu=\nu$.
Since $\alpha$ permutes
$\CC$, choose $k>0$ for which the iterate
$\beta=\alpha^k\colon K_W\to K_W$ fixes each class in $\CC$.
Taking a positive power does not change the polynomial subgroups.
Choose one representative $C_i$ of each class with a cyclically
reduced generator. Write $Q=K_W\rtimes_\beta\langle z\rangle$,
where $zgz^{-1}=\beta(g)$ for $g\in K_W$. The homomorphism
\[
            Q\longrightarrow G,\qquad gz^j\longmapsto gv^{-kj}
\]
is injective, since translation on $W$ detects the exponent $j$.
Thus $Q$ is CSA. Also $\beta_*\nu=\nu$. In particular the
last assertion of Proposition~\ref{match} applies to $\nu$.
The set $\B_{K_W}$ is compact and its countably many translates
cover $Y$. Hence $0<\nu(\B_{K_W})<\infty$.

To compare with the elementwise definition of polynomial growth in
\cite{DK}, observe that a subgroup in which all conjugacy classes grow
polynomially under $\beta$ cannot contain two noncommuting elements
$a,b$. Their axes are distinct members of $\LL_{K_W}$. For $N$ large the
axis of $a^N b^N$ contains long subsegments of the axis of $a$ and
of the translate by $a^N$ of the axis of $b$, in a suitable period.
For disjoint axes read the two powers from the ends of the bridge.
For intersecting axes base them in the intersection. At either
cyclic join the amount of cancellation is bounded by the overlap of
the two axes. A permitted axis containing both long segments would
have to equal both axes in these coordinates. This is impossible.
Thus the elementwise formulation gives the same maximal subgroups.

We first construct a hyperbolic graph on which $Q$ acts.
Let $X_Q$ be the Cayley graph of $Q$ with respect to a basis
of $K_W$, the letter $z$ and all nonidentity elements of the $C_i$.
We claim that $X_Q$ is hyperbolic. If $\CC$ is empty, $\beta$
has no nontrivial periodic conjugacy class, that is, it is
atoroidal. The claim then follows from \cite[Theorem 1.2]{Brinkmann}.

Otherwise choose $u_i\in K_W$ with $u_i\beta(C_i)u_i^{-1}=C_i$.
The subgroup $Q_i=\langle C_i,u_i z\rangle$ is the suspension
of $C_i$ in $Q$. By \cite[Theorem 4.1]{DK}, $Q$ is hyperbolic
relative to the $Q_i$. Let $h\colon Q\to\Z$ be the height
homomorphism $h(gz^j)=j$ for $g\in K_W$. For each left coset
$qQ_i$ use the projection
\[
               h|_{qQ_i}\colon qQ_i\longrightarrow\Z
\]
to a separate copy of the simplicial line. These maps are
uniformly Lipschitz even for the restricted ambient word metric,
since height changes by at most one on each generator.
In fact $u_i z$ normalizes $C_i$ and so centralizes it by CSA.
The height map gives $Q_i=C_i\times\langle u_i z\rangle$. Starting with an ordinary
Cayley graph of $Q$, attach the mapping cylinders of these
projections. One can use disjoint copies of the peripheral
Cayley graphs joined by unit segments to their images.
This construction, called partial electrocution, gives a
hyperbolic space by \cite[Definition 2.9 and Lemma 2.10]{MR}.

The resulting space is quasi-isometric to $X_Q$. Indeed, the
elements of $qQ_i$ at any fixed height form a left coset of
$C_i$, since $\ker(h|_{Q_i})=C_i$. Thus motion at fixed height
in the coset costs at most one $C_i$-step in $X_Q$. Consecutive
heights can be joined by a translate of the fixed word $u_i z$.
Conversely each $C_i$-step has bounded length through the
corresponding line. More explicitly, send the vertex of height
$j$ of the line belonging to $qQ_i$ to $q(u_i z)^{j-h(q)}$,
choosing one $q$ for each coset. Extend this assignment to the
vertices of the mapping cylinders by sending each copy of a
group element to that element. This gives a map to $V(X_Q)$
which is the identity on $Q$. The endpoints of every edge have
images a uniformly bounded distance apart and every vertex of
the cylinders is a bounded distance from $Q$. This proves the
claimed quasi-isometry.

We next compare lengths in different fibers of the height map.
Extend $h$ to a simplicial projection $X_Q\to\Z$. The fiber over
an integer $j$ is the left translate by $z^j$ of the electric
Cayley graph of $K_W$ for the family $\CC$. The fibers with their
intrinsic path metrics are uniformly hyperbolic, since a free
group is hyperbolic relative to a finite malnormal family of
maximal cyclic subgroups. As in Section~\ref{sec:defect}, write
$|\cdot|_{\el}\colon K_W\to\Z_{\ge0}$ for the electric word length
and $\tau_{\el}\colon K_W\to\mathbb R_{\ge0}$ for its stable length.

This projection is a metric graph bundle in the sense of
\cite[Definition 1.5]{MS}. Vertical edges join adjacent fibers
at every vertex. To check uniform metric properness, take a
path of length at most $r$ with endpoints in one fiber. Move
all letters $z^{\pm1}$ to the right in its label. Their total
exponent is zero, and only the maps $\beta^j\colon K_W\to K_W$ with
$|j|\le r$ act on the horizontal letters. Each map is Lipschitz
for the electric metric because $\beta$ preserves the family up
to conjugacy. Thus the intrinsic fiber distance of the endpoints
is bounded by a function of $r$ alone.

For $g\in K_W$ the maps $\Z\to X_Q$ given on vertices by
$j\mapsto z^j$ and $j\mapsto gz^j$ are geodesic lifts of the
base line. Their distance in the fiber over $j$ is
$|z^{-j}gz^j|_{\el}=|\beta^{-j}(g)|_{\el}$. By the flaring
condition of \cite[Definition 1.12 and Proposition 5.8]{MS},
there exist $m>0$, $\lambda>1$ and a threshold independent of
$g$ such that whenever $|g|_{\el}$ exceeds that threshold,
\[
 \max\{|\beta^m(g)|_{\el},|\beta^{-m}(g)|_{\el}\}
 \ge\lambda |g|_{\el}.
\]
For a nonperipheral $g$ we have $\len_{K_W}(g)>0$, and hence
$\tau_{\el}(g)>0$ by \eqref{compare} applied to $K_W$ and $\CC$.
Apply the inequality to $g^n$ for large $n$, divide by $n$, and
let $n\to\infty$. Since $\beta^{\pm m}(g^n)=\beta^{\pm m}(g)^n$,
we obtain
\[
 \max\{\tau_{\el}(\beta^m(g)),\tau_{\el}(\beta^{-m}(g))\}
 \ge\lambda\tau_{\el}(g).
\]
Once one direction expands, successive steps of size $m$ must
expand in that direction, since the preceding value is smaller.
Choose $C_*\ge1$ with
$C_*^{-1}\len_{K_W}(g)\le\tau_{\el}(g)\le C_*\len_{K_W}(g)$ uniformly in
$g\ne1$. Take $l=dm$ with $d$ a positive integer satisfying
$\lambda^d\ge3C_*^2$. Then every nonperipheral $g$ satisfies
\[
 \len_{K_W}(\beta^l(g))+\len_{K_W}(\beta^{-l}(g))\ge3\len_{K_W}(g).
\]

Apply Proposition~\ref{match} to the three compact open sets
\[
                   \B_{K_W},\quad\beta_Y^{-l}\B_{K_W},\quad\beta_Y^l\B_{K_W}.
\]
Here the action on lines is the boundary action. Since
$\eta_g(\B_{K_W})=\len_{K_W}(g)$ and $\beta_*\eta_g=\eta_{\beta(g)}$,
linearity and exact agreement give
\[
\begin{aligned}
 2\nu(\B_{K_W})&=\nu(\beta_Y^{-l}\B_{K_W})+\nu(\beta_Y^l\B_{K_W})\\
 &=\sigma(\beta_Y^{-l}\B_{K_W})+\sigma(\beta_Y^l\B_{K_W})\\
 &\ge3\sigma(\B_{K_W})=3\nu(\B_{K_W}).
\end{aligned}
\]
This contradicts $0<\nu(\B_{K_W})<\infty$.
\end{proof}

The current constructed from $\mu$ contradicts
Lemma~\ref{nocurrent}. This proves Theorem~\ref{area}.

\section{Proof of the combination theorem}\label{hallways}

Our aim is to construct a fine hyperbolic graph on which $G$
acts with finite edge stabilizers and finitely many orbits of
edges. We first construct a graph over the Bass--Serre tree $T$.
To establish hyperbolicity we use Theorem~\ref{area} to compare
distances in different edge spaces.
We use the peripheral subgroups of convention (b) in
Section~\ref{inputs}. We assume $A\ne1$ and $H$ nonabelian, the
other cases having been treated after Theorem~\ref{comb}.
The construction, the calculation through \eqref{rows} and the
arguments about projections and fineness in Section~\ref{finegraph}
also apply in Section~\ref{stable}. For these purposes we use
\eqref{F}, the CSA property and the relative hyperbolicity and
quasiconvexity hypotheses on $H,A,B$. In the stable case the bounds on girth
and on common segments in Section~\ref{stable} replace the two
flaring arguments. In particular that case uses neither (i), (ii)
nor Theorem~\ref{area}.

\subsection{Two graphs for the relative metric}
Fix a finite symmetric generating set of $H$, and use the fixed
basis of $A$ and its inverses. Write $\mathcal Q$ for the finite
set of representatives of the enlarged peripheral family of $H$
from Section~\ref{localfinite}, and $\mathcal C_A$ for the
representatives of the $A$-conjugacy classes in $\A$ chosen in Section~\ref{sec:defect}.
Use the pair $(U,\mathcal U)=(H,\mathcal Q)$ at a vertex and
$(U,\mathcal U)=(A,\mathcal C_A)$ at an edge, keeping the two
roles separate even if $A=H$.
The \emph{ordinary} graph of a coset $gU$ has vertex set $gU$
and edges of length one given by right multiplication by the
chosen generators. We use two further graphs on this coset.
\begin{itemize}
\item In the \emph{relative Cayley graph}, add an edge of length
one from $x$ to $xu$ for each $x\in gU$, $C\in\mathcal U$ and
$1\ne u\in C$. The label of this edge is a peripheral letter
from a separate copy of $C$. In particular an ordinary letter
representing $u$ is distinct from this letter.
\item In the \emph{coned graph}, add to the ordinary graph one
vertex, called a cone, for each left coset $xC\subseteq gU$ of
a member $C\in\mathcal U$. Join the cone to each element of $xC$
by an edge of length $1/2$, called a spoke.
\end{itemize}
We call the elements of $gU$ ordinary vertices. Distances between
ordinary vertices in the two new graphs agree, since a peripheral
letter can be replaced by two spokes and conversely. We call this
distance the \emph{electric distance} and use the same term for
the path metric on the coned graph. For $x,y\in gA$ it equals
$|x^{-1}y|_{\el}$. Ordinary distance always refers to the original
word metric.

\subsection{The two incidences of an edge}
For any graph $Z$ let $V(Z)$ be its vertex set and $d_Z$ its
path metric. For a vertex $v=gH$ of $T$ let $X_v$ be the coned graph of $gH$.
For an edge $f=ge$ let $X_f$ be the coned graph of $gA$.
The homomorphisms needed at its two ends are
\[
 \iota_+,\iota_-\colon A\longrightarrow H,
 \qquad \iota_+(p)=p,\quad \iota_-(p)=\varphi(p).
\]
At $gH$ use $(\eta,\iota)=(1,\iota_+)$ and at $gt^{-1}H$
use $(\eta,\iota)=(t^{-1},\iota_-)$.
For each $C\in\mathcal C_A$ and each $\iota\in\{\iota_+,\iota_-\}$
choose $h\in H$ and
$Q\in\mathcal Q$, depending just on $(\iota,C)$, such that
\[
                 \iota(A)\cap hQh^{-1}=\iota(C).
\]
This is possible by the description of the induced peripheral
families in Section~\ref{localfinite}. With $v=g\eta H$, define
the incidence on vertices by
\[
 \begin{aligned}
 i_{f,v}\colon V(X_f)&\longrightarrow V(X_v),\\
 gp&\longmapsto g\eta\iota(p),\\
 \text{cone of }gpC&\longmapsto
               \text{cone of }g\eta\iota(p)hQ .
 \end{aligned}
\]
The ordinary images are $gp$ and $gpt^{-1}$. These formulas
are independent of the representatives of $gA$ and $gpC$.
For the former assertion use $a\eta=\eta\iota(a)$ for $a\in A$,
and for the latter use $\iota(C)\le hQh^{-1}$.

Each incidence is injective. Indeed the stabilizer in $G_f$
of the cone of $g\eta\iota(p)hQ$ is $gpCp^{-1}g^{-1}$, by the
intersection formula. Equality of two image cones therefore
gives conjugate members of $\mathcal C_A$, hence the same $C$.
Since $N_A(C)=C$, the two cosets coincide. This also covers
$C=A$, when $X_f$ has just one cone.

For each ordinary edge of $X_f$ use a fixed word for the image
of its label under $\iota$. For a spoke from $gp$ to the cone
of $gpC$ use a fixed ordinary word for $h$ starting at
$g\eta\iota(p)$, followed by the spoke at $g\eta\iota(p)h$.
We call the ordinary part an \emph{attaching path}. These choices
extend the incidences to maps $i_{f,v}\colon X_f\to X_v$ by
parametrizing the chosen paths at constant speed. The lengths
of these paths are uniformly
bounded. The vertex and edge graphs are uniformly hyperbolic.
The ordinary and relative quasi-isometric embedding inequalities
of Section~\ref{localfinite} apply to the ordinary vertices.
Since each cone lies within $1/2$ of such a vertex, the incidences
are uniform quasi-isometric embeddings for the electric metrics
on the whole graphs. In particular there is $C_{\rm inc}\ge1$ such that
for all $a,b\in X_f$,
\[
 C_{\rm inc}^{-1}d_{X_f}(a,b)-C_{\rm inc}\le d_{X_v}(i_{f,v}(a),i_{f,v}(b))
                       \le C_{\rm inc}d_{X_f}(a,b)+C_{\rm inc}.
\]

\subsection{The total graph}
Start with the disjoint union of the $X_v$. For every edge
$f$ with endpoints $u,v$ and each $a\in V(X_f)$ add one edge
of length one from $i_{f,u}(a)$ to $i_{f,v}(a)$. Call this edge
a \emph{crossing} with parameter $a$. In particular the ordinary
crossings join $x$ to $xt^{-1}$ for $x\in G$. Denote the resulting
graph by $X$. The map $\pi\colon X\to T$ sends each $X_v$ to $v$
and maps each crossing isometrically to the corresponding edge.
It is $1$-Lipschitz and equivariant for left translation by $G$.
The edge graphs supply the parameters of the crossings.

This is the graph realization of a tree of hyperbolic spaces
in \cite[Remark 2.16(3b) and Definition 2.25]{KS}. In fact the
vertices of $X_f$ form a $1$-net, that is, every point of $X_f$
has distance at most one from a vertex. Let $X'$ be the realization
with crossings at all points of all edge graphs.
A crossing added at any other parameter can be
replaced by a crossing at a vertex and two paths of uniformly
bounded length in the incident vertex graphs. For a path with endpoints in $X$ it suffices to do this for
complete crossings, since partial crossings which return to
their initial endpoint can be deleted. Each complete crossing
costs one unit of length. Thus the inclusion
$X\hookrightarrow X'$ is a quasi-isometry, with the same intrinsic
vertex metrics in both realizations. In particular the restriction
to the base vertices of a quasi-isometric section in $X'$ is a
quasi-isometric section in $X$ with uniformly changed constants. One may also
subdivide edges or change the fixed edge lengths by uniformly
bounded factors.

A path in $X$ of length at most $s$ with both ends in $X_v$ gives
a path in $X_v$ with the same ends and length bounded in terms of
$s$ alone. Indeed, if there are crossings, choose two consecutive
crossings over the same edge of $T$ in opposite directions.
Between them the path lies in the vertex graph on the far side.
The lower incidence inequality bounds the distance of the two
parameters in the edge graph. The upper inequality now gives a
replacement path on the near side. Repeat at most $s/2$ times.
We shall use this argument also for subpaths of longer paths.

\subsection{Cone labels}
In this section $D$ ranges over the maximal abelian subgroups
of $G$ containing $\Z^2$. For each vertex or edge $x$ of $T$
the cones of $X_x$ correspond bijectively to the groups $D$
with $D\cap G_x\ne1$. Indeed the cone of a peripheral coset
has stabilizer in $G_x$ equal to the conjugate peripheral group.
By Section~\ref{localfinite} these subgroups are precisely the
nontrivial $D\cap G_x$. Each determines $D$ as the centralizer in
$G$ of any of its nonidentity elements, and determines the coset
since it is self-normalizing in $G_x$. We call $D$ the label of
the cone. The incidence formulas preserve labels.

For a given $D$ let $S_D\subset X$ consist of the cones labelled
$D$ and all crossings between them. The restriction
$\pi|_{S_D}\colon S_D\to T_D$ is a graph isomorphism, since over
each vertex and edge of the subtree $T_D$ there is exactly one
such cone or crossing. It is an isometry even for the distance
induced from $X$, since $\pi$ is $1$-Lipschitz. We call $S_D$
a \emph{cone tree}. Distinct cone trees have distance at least
one. Left translation by $g$ sends $S_D$ to $S_{gDg^{-1}}$,
so the stabilizer of $S_D$ is $N_G(D)=D$. There are finitely many
$G$-orbits of cone trees, since each contains a cone and the
vertex graphs together have only finitely many orbits of cones.

\subsection{Hallways}
Let $f_j$ be consecutive edges of a path in $T$, indexed by an
integer interval. A \emph{hallway} consists of an ordered pair of
vertices in each $X_{f_j}$ and a geodesic between them, called
row $j$. It is \emph{essential} if the path in $T$ has no
backtracking. It is $\rho$-\emph{thin} if corresponding endpoints
of consecutive rows have images at distance at most $\rho$ in the
intrinsic metric of the common vertex graph. It is \emph{cone-bounded}
if each of the two sequences of endpoints consists of cones with
a fixed label. For indices $[-m,m]$ the \emph{girth} is the length
of row zero. Write $L_j$ for the length of row $j$. Flaring by a
factor $b>1$ means the inequality
\[
                    \max\{L_{-m},L_m\}\ge b L_0 .
\]
We shall prove this for thin hallways of sufficiently large girth
and, separately, for cone-bounded hallways of every girth. In both
statements the hallways are essential.

\subsection{Hallways of large girth}\label{largegirth}

We first compare two consecutive rows.
Fix $m$ and $\rho$. In a $\rho$-thin hallway
on $[-m,m]$, replace every cone endpoint by an adjacent ordinary
vertex and join the resulting endpoints by a geodesic in the
relative Cayley graph of the edge coset. The new length differs
from $L_j$ by at most one. Corresponding endpoints in consecutive
rows still have images at bounded electric distance in their
common vertex graph, by the incidence inequalities.

We describe paths in the relative Cayley graph of that common
vertex coset. In a relative Cayley graph, a \emph{component} of a
path is a maximal nonempty subpath labelled by peripheral letters
from one peripheral subgroup. It lies in a left coset of that
subgroup. A path is \emph{without backtracking} if different
components use different peripheral cosets. Its \emph{phase vertices}
are the vertices outside the interiors of the components.
A relative geodesic is without backtracking and every component
has one edge, since any two distinct vertices of a peripheral
coset have distance one.

Denote the relative Cayley graph of a vertex or edge coset by
$R_v$ or $R_f$, respectively. For an edge $f$ and endpoint $v$
define $i^{\rm rel}_{f,v}\colon R_f\to R_v$ by the incidence on
ordinary vertices and the following paths, parametrized at constant
speed. For a basis letter use its fixed ordinary
word. For a peripheral edge from $gp$ to $gpc$, $1\ne c\in C$,
use the two attaching paths, the second in reverse, with the
single $Q$-letter $h^{-1}\iota(c)h$ between them. Different peripheral edges
on a row use different cosets in the image, by injectivity on
cones. Consequently the image path is without backtracking and
all its vertices are phase vertices. The row images are
uniform quasi-geodesics. Each edge is replaced
by a path of bounded length, and the lower incidence inequality
bounds the number of whole edges between two given endpoints by
a linear function of their electric distance.

The \emph{depth} of a vertex of a relative row is the smaller
of its electric distances to the two ends. We claim that any
vertex of sufficiently large depth in one row can be matched to
a vertex of the other row so that their images are at uniformly
bounded \emph{ordinary} distance in the common vertex group.
Indeed, bounded coset penetration \cite[Theorem 3.23(1)]{Osin}
puts the phase vertices of each image path and those of a relative
geodesic with the same ends within bounded ordinary distance of
one another in both directions. Join corresponding endpoints of
the two geodesics by relative geodesics. Each vertex on one side
of the resulting geodesic quadrilateral lies within bounded
ordinary distance of a vertex on one of the other three sides
\cite[Corollary 3.33]{Osin}. For a vertex of large depth the two
joining sides are excluded by their bounded electric lengths
and the lower incidence inequality. Apply bounded penetration
on the opposite side. Every vertex on the image path there is
within bounded ordinary distance of the image of a row vertex,
by the choices of ordinary words and attaching paths. This proves
the claim.

By the incidence inequalities and the endpoint bounds, the depth
of the matched vertex tends to infinity with the initial depth.
Also a bound on the electric distance to a specified end of one
row gives a bound on the distance of the matched vertex to the
corresponding end of the other row.

We now relate this calculation to the stabilizer of a segment of $T$.
Consider a sequence of essential $\rho$-thin hallways on $[-m,m]$
with $L_0\to\infty$. In the middle relative row choose two vertices,
one at a fixed distance $d$ from the first end and the other at
distance $d$ from the second end. Choose $d$ large enough to
apply the matching argument successively through all $m$ rows on
each side. More explicitly, the incidence inequalities and the
two endpoint bounds give constants $a\ge1$ and $b\ge0$ such
that an endpoint distance $t$ before matching gives a distance
between $a^{-1}t-b$ and $at+b$ from the corresponding endpoint
after matching. The same constants work at both ends and for
both directions. Choose $d$ so that the first $m$ iterates of
$t\mapsto a^{-1}t-b$ at $d$ exceed the depth required for a match.
The upper inequality then bounds the distances at the chosen
ends independently of the hallway. The resulting vertices $x_j,y_j$ in row $j$ stay at
bounded electric distance from the respective ends. Here and below
the additive bounds may depend on $m$ and $\rho$.

Regard $x_j,y_j$ as elements of $G$ with $x_je=y_je=f_j$.
Then $w_j=x_j^{-1}y_j\in A$. For adjacent indices the elements
$x_j^{-1}x_{j+1}$ and $y_j^{-1}y_{j+1}$ range over finite subsets
of $G$. Indeed the images in the common vertex coset have bounded
ordinary distance, and each incidence on ordinary vertices only
multiplies on the right by $1$ or $t^{-1}$. Pass to a subsequence
on which these increments have constant values $a_j,b_j$,
respectively. Thus
\[
       w_j=a_j w_{j+1} b_j^{-1}.
\]
Fix the values $w_j^*$ from one member of this subsequence and
put $d_j=w_j(w_j^*)^{-1}$. Then $d_j=a_jd_{j+1}a_j^{-1}$.
The elements $r_j=x_0^{-1}x_j$ are fixed throughout the subsequence
since $r_0=1$ and $r_{j+1}=r_ja_j$. Hence
\[
     U=(r_je)_{-m\le j\le m},\qquad
     d_0=r_jd_jr_j^{-1}\in r_j A r_j^{-1}
                    \quad(-m\le j\le m)
\]
give a single segment $U$ through $e$ and elements $d_0\in K_U$.
The length $|w_j|_{\el}$ differs from $L_j$ by a bounded amount,
and multiplication by $(w_j^*)^{-1}$ changes it by at most
$|w_j^*|_{\el}$. Thus
\begin{equation}\label{rows}
                  |d_j|_{\el}=L_j+O(1).
\end{equation}
The additive bound can depend on the subsequence. In particular
$K_U$ contains elements of unbounded electric length in $A$,
where $U$ has $2m+1$ edges. This is the conclusion needed in
Section~\ref{stable}.

We now use the hypotheses of Theorem~\ref{comb}. The group
$K_U$ is finitely generated by Section~\ref{inputs}, and the
homomorphisms
\[
       \psi_j\colon K_U\longrightarrow A,\qquad
       \psi_j(s)=r_j^{-1}s r_j
\]
are injective and satisfy $\psi_j(d_0)=d_j$. Choose a free basis
of $K_U$. For each $d_0\ne1$ append to its reduced word a word
$u$ of length at most one in this basis so that $d_0u$ is
cyclically reduced. In rank one take the empty word. In higher
rank one can avoid both the inverse of the last letter and the
inverse of the first.

Each $\psi_j$ is a quasi-isometric embedding for the ordinary
metrics, since its image is a finitely generated subgroup of a
free group. Thus the image of the axis of $d_0u$ in the basis tree
of $K_U$ is a quasi-geodesic line through $1$ at bounded Hausdorff
distance from the axis of $\psi_j(d_0u)$ in $\T$. The bound may
depend on the fixed embeddings but is uniform in $d_0$. Cyclic
reduction of $\psi_j(d_0u)$ therefore removes bounded ends.
Multiplication by $\psi_j(u)$ had changed only a bounded suffix
of the word for $d_j$. This is the simultaneous cyclic reduction
argument of \cite[Lemma 3.9]{OAI}. Since a mark depends on a
window of radius $R$, it gives
\[
           \len(\psi_j(d_0u))=b([1,d_j])+O(1).
\]
By \eqref{compare} and \eqref{rows} there is $K_1\ge1$ independent
of $m$, $\rho$ and the subsequence such that
\[
 K_1^{-1}L_j-O(1)\le\len(\psi_j(d_0u))\le K_1L_j+O(1).
\]
For a prescribed factor $b>1$, take $m$ sufficiently large for
Theorem~\ref{area} with factor $(b+1)K_1^2$, then fix $\rho$.
The cyclic annulus on $U$ for $d_0u\in K_U$ gives
$\max\{L_{-m},L_m\}\ge(b+1)L_0-O(1)$ on the subsequence.
Thus a sequence violating flaring by $b$ with $L_0\to\infty$
is impossible. This proves flaring by $b$ for every sufficiently
large $m$, every $\rho$ and all girths above a threshold depending
on $b,m,\rho$.

\subsection{Strict flaring for cone-bounded hallways}

We prove flaring by two for every sufficiently large $m$, without
a lower bound on the girth. If the labels of the two sequences of
cones agree, each row has length zero. Suppose then that the labels
$D_1,D_2$ are distinct.

For every $D$ fixing a vertex of $T$ the diameter of $T_D$ is
bounded by Section~\ref{inputs}. This bound is uniform, since
there are only finitely many orbits of cone trees. Take $2m+1$
larger than this bound. The two subtrees $T_{D_i}$ contain the
entire segment underlying the hallway. Thus both $D_i$ act by
translations on lines. For each $i\in\{1,2\}$ the groups
$D_i\cap G_{f_j}$, $-m\le j\le m$, are nontrivial subgroups
of the same infinite cyclic translation kernel. Hence for each
$i\in\{1,2\}$ we can choose
\[
                1\ne a_i\in\bigcap_{j=-m}^m (D_i\cap G_{f_j}).
\]

We first estimate the distance between the two cones in a fixed row.
In row $j$ write $f_j=ge$ and put $u_i=g^{-1}a_i g\in A$.
Let $L,L'$ be the axes in $\T$ of $u_1,u_2$, respectively.
These are distinct members of $\LL$, since the two labels give
different maximal cyclic subgroups of $A$ in these coordinates.
If the axes are disjoint let $\gamma$ be the shortest segment
joining them, called their bridge. Otherwise let $\gamma$ consist
of one vertex of their intersection. We claim that
\[
                        L_j\asymp 1+b(\gamma).
\]
Indeed the coset of each cone is at uniformly bounded ordinary
Hausdorff distance from its axis. The chosen generators of the
peripheral representatives are cyclically reduced and have bounded
length. The cone distance is one plus the electric distance
between the two cosets.

To compare with the bridge, add to $\T$ a unit edge between
any two distinct vertices of each line of $\LL$. On the vertices
of $\T$ the new metric is bi-Lipschitz equivalent to the electric
metric. Each peripheral step is one of the added edges, and its
converse estimate follows by moving the ends of any added edge
to the corresponding peripheral coset at bounded cost.
Tree projection $V(\T)\to V(\gamma)$, assigning to each vertex
its nearest point on $\gamma$ in $\T$, does not increase the new
metric. The ends of a basis edge project to equal or adjacent
vertices. If the projections of the ends of an added edge differ,
the segment between them lies on the very line giving that edge.
It follows that the distance between the axes in the new metric
is precisely the distance between the ends of $\gamma$ in that
metric. The claim now follows from \eqref{compare}, since the
additive errors are bounded and distinct cones have distance at
least one.

For all the rows fix the same integer $n>3J_0+2R$, with $J_0,R$ as in
Section~\ref{sec:defect}. We show that
\[
               \len(u_1^n u_2^n)\asymp 1+b(\gamma)
\]
with constants independent of the hallway, the row and the
choices of the $a_i$. For disjoint axes, orient $\gamma$ from
$p\in L$ to $q\in L'$. Starting at $p$, a period for the product
consists of the consecutive segments
\[
 [p,u_1^np],\quad u_1^n\gamma,\quad
 u_1^n[q,u_2^n q],\quad u_1^n u_2^n\overline{\gamma},
\]
where $\overline{\gamma}$ denotes the reverse segment. The path
and all its successive translates concatenate without cancellation
because the bridge meets each axis only at its endpoint. The two
copies of the bridge contribute $2b(\gamma)$ interior marks, and
all other marks are within $R$ of a join.

If the axes meet, start at a common vertex and use just the two
power segments and their successive translates. At each join the
two supporting lines are distinct translates of permitted axes
and overlap in length at most $J_0$. At most $J_0$ edges cancel
on each side of each join. Each power segment had length at least
$n$ and so retains more than $J_0+2R$ edges. This bounds the
number of marks by a constant in this case.

In either case there is at least one mark. Otherwise the product
axis itself belongs to $\LL$. Its long overlaps with $L$ and
$u_1^n L'$ force it to equal both, by the bound $J_0$. This would
give $L=L'$. This proves the comparison, including the case
$b(\gamma)=0$.

The element $a_1^n a_2^n$ fixes the entire segment and is
nontrivial by the preceding calculation. In every row its cyclic
mark count and $L_j$ are within a common multiplicative factor
$K_2\ge1$. Apply Theorem~\ref{area} with factor $2K_2^2$ to this
element. For every sufficiently large $m$ this gives the required
flaring, with no thinness assumption.

\subsection{Hyperbolicity and fineness}\label{finegraph}

For a geodesic interval $J$ in $T$ a section over its vertices
is a map $\sigma\colon V(J)\to X$ with $\pi(\sigma(v))=v$
for every $v\in V(J)$. For $\kappa\ge1$ call it a
$\kappa$-quasi-isometric section if
\[
  \kappa^{-1}d_T(v,w)-\kappa
     \le d_X(\sigma(v),\sigma(w))
     \le \kappa d_T(v,w)+\kappa
       \qquad(v,w\in V(J)).
\]
Consider two such sections over vertices $v_{-m},\ldots,v_m$
in order. Write $V_i$ for the distance of the two section points
in $X_{v_i}$. On each section join consecutive points by a path
of length bounded in terms of $\kappa$. Select one crossing of
$f_i=[v_i,v_{i+1}]$ in the direction of traversal on each path.
Write $E_i$ for the distance in $X_{f_i}$ of the two parameters
so obtained.

The path before a selected crossing starts and ends in $X_{v_i}$,
and the path after it starts and ends in $X_{v_{i+1}}$. Removing
pairs of crossings as above bounds the corresponding intrinsic
distances in terms of $\kappa$. Thus the edge rows are
$\rho_\kappa$-thin for some $\rho_\kappa$, and the incidence
inequalities give a constant $b_\kappa$ such that
\[
 C_{\rm inc}^{-1} E_i-b_\kappa\le V_i,V_{i+1}\le C_{\rm inc} E_i+b_\kappa .
\]
Here $C_{\rm inc}$ is the incidence constant, independent of $\kappa$.
Take $m$ large enough to apply flaring by $3C_{\rm inc}^4$ on the rows
$-m,\ldots,m-2$, centered at $-1$. We have
\[
 E_{-1}\ge (V_0-b_\kappa)/C_{\rm inc},\qquad
 V_{-m}\ge E_{-m}/C_{\rm inc}-b_\kappa,\qquad
 V_m\ge E_{m-2}/C_{\rm inc}^3-O_\kappa(1),
\]
using the extra edge at the right for the last inequality.
Consequently $\max\{V_{-m},V_m\}\ge2V_0$ whenever $V_0$ is
sufficiently large. This is the section flaring condition of
\cite[Definition 2.58]{KS} for every $\kappa$. Hence $X$ is
hyperbolic by \cite[Corollary 2.63(3)]{KS}.

For each $D$ choose a nearest-point projection
$P_D\colon V(X)\to V(S_D)$ in the metric of $X$. The minimum
exists since vertex distances are multiples of $1/2$. We claim
that $P_D(V(S_{D'}))$ has uniformly bounded diameter for $D'\ne D$.

Choose $x,y\in V(S_{D'})$ and put $p=P_D(x)$, $q=P_D(y)$.
Consider the geodesic quadrilateral with opposite sides $[p,q]$
in $S_D$ and $[x,y]$ in $S_{D'}$. Fix $a$ so that every vertex
of a side of any such quadrilateral lies within $a$ of a vertex
of another side, by hyperbolicity of $X$. If $z\in[p,q]$ is
within $a$ of $[x,p]$, then
\[
              d_X(x,z)+d_X(z,p)\le d_X(x,p)+2a .
\]
For a vertex $z$ the first term is at least $d_X(x,p)$, so
$d_X(z,p)\le2a$. The analogous estimate holds at $q$. Thus,
after bounded trimming at both ends, every remaining vertex
of $[p,q]$ lies within $a$ of a vertex of $[x,y]$.

The projections of the two tree segments under $\pi$ are
geodesics in $T$. Each end of the trimmed first segment projects
within $a$ of the second projected segment. In a tree the path
between these ends lies in the second segment except possibly
for initial and terminal pieces of length at most $a$.
Thus if $d_X(p,q)$ were unbounded, $T_D$ and $T_{D'}$ would
contain arbitrarily long common segments. Over each vertex of
this common middle part the corresponding cones are at distance
at most $2a$ in $X$, by moving at most $a$ along $S_{D'}$ to
align the projections. This conclusion up to the existence of
long common segments uses only hyperbolicity of $X$ and the
isometric projections of the cone trees.

Removing pairs of crossings gives a uniform bound on the intrinsic
distances of these cones in their vertex graphs. The lower
incidence inequality then bounds the lengths of the corresponding
edge rows. All lengths are at least one, since the labels differ.
Fix a half-length for which cone-bounded flaring by two holds.
Starting near the center of a long common segment, step by this
half-length to a row of at least twice the initial length. The
next doubling must occur in the same direction since the previous
length is smaller. Arbitrarily long segments would give arbitrarily
many doublings, contrary to the uniform upper bound. This proves
the projection claim.

Form $Y$ by collapsing each $S_D$ to one vertex and retaining all
other edges with their lengths. Write $q\colon X\to Y$ for this
quotient map. The graph $Y$ is hyperbolic. Indeed let $\widehat X$
be obtained by adjoining a new cone with spokes of length $1/2$
over each $S_D$. This space is hyperbolic
by \cite[Lemma 2.4(3)]{MR}, since the trees are uniformly separated
and quasiconvex. Extend $q$ to $\widehat q\colon\widehat X\to Y$
by collapsing the new spokes. This is a quasi-isometry. It does not
increase distances. Conversely a geodesic in $Y$ lifts using
at most one extra unit of length per visit to a collapsed
vertex, and possibly at the ends. Successive visits are separated
by distance at least one.

A graph is \emph{fine} if each edge is in only finitely many
simple circuits with any prescribed number of edges. To prove
fineness of $Y$, we bound first the lengths of lifted circuits
and then the ordinary distances across their collapsed vertices.

Lift a simple circuit of $n$ edges of $Y$ to $X$ by joining the
two ends over each collapsed vertex by the geodesic in the
corresponding cone tree. Consider one inserted segment in $S_D$
and project the complementary path by $P_D$. The projections of
the ends of each original edge have uniformly bounded distance.
Indeed nearest projection to a geodesic subtree in a hyperbolic
space is coarsely Lipschitz, as follows by the same quadrilateral
argument with $d_X(x,y)\le1$. The ends of each other inserted
segment also have projections at uniformly bounded distance,
by the projection claim, since the circuit visits each collapsed
vertex at most once. As $P_D$ fixes the ends of the segment in
$S_D$, that segment has length $O(n)$. The entire lift has length
$O(n^2+n)$. In particular the two ordinary neighbors of any
collapsed vertex used by the circuit are joined in $X$ by a path
of this bounded length avoiding the corresponding tree.

In a vertex graph $X_v$, suppose two ordinary neighbors of a cone
are joined by a path of length at most $s$ avoiding that cone.
Their ordinary distance in the vertex coset is bounded in terms
of $s$. Indeed for distinct neighbors take a simple such path
and replace each passage through a cone by one peripheral letter.
This gives a relative path without backtracking of length at
most $s$, hence a quasi-geodesic with constants depending only
on $s$. None of its components uses the coset of the omitted cone.
Compare with the single peripheral letter joining the neighbors.
By \cite[Theorem 3.23(2)]{Osin} this letter has bounded ordinary
length, since there is no corresponding component on the path.

Use the chosen generators of $H$ together with $t$ to measure
ordinary distance in $G$. Let $x,y$ be ordinary vertices adjacent
to $S_D$ by spokes. We prove that their ordinary distance in $G$
is bounded in terms of $s$ whenever there is a path of length at
most $s$ between them in $X\setminus S_D$. First replace each
crossing at a cone by an ordinary crossing. Choose any ordinary
vertex joined by a spoke to its parameter in the edge graph.
The two incidence images of that spoke connect the ends of the
old crossing to the ends of the new one at bounded cost. Only
the original cone label is used, so the new path avoids $S_D$.

We first remove backtracking in the projection to $T$. Take two
consecutive crossings of the same edge $f$ in opposite directions,
with ordinary parameters $p,q$. The intervening path in the far
vertex graph bounds $d_{X_f}(p,q)$ by the lower incidence inequality.
Choose a geodesic from $p$ to $q$ in $X_f$. If it avoids the cone
labelled $D$, or if this cone is absent, its image on the near
side avoids $S_D$ and replaces the two crossings and the intervening
path.

Otherwise let $p',q'$ be the ordinary neighbors just before and
after the cone on this geodesic. The part from $p$ to $p'$ and
the part from $q'$ to $q$ avoid that cone. Map both parts to the
far side and add the two attaching paths at the images of $p',q'$.
Together with the original intervening path this gives a path of
bounded length between neighbors of the far cone, avoiding that
cone. By the preceding local argument the two neighbors have
bounded ordinary distance. Undo the bounded attaching paths.
Ordinary undistortion of the edge inclusion now bounds the
ordinary distance of $p',q'$ in the edge coset. Replace the two
spokes between them by a bounded ordinary path before mapping
the geodesic to the near side. This removes the two crossings
and avoids $S_D$. At each step the new length is bounded in
terms of the old one, and the number of crossings decreases.

The remaining crossings follow the geodesic from $\pi(x)$ to
$\pi(y)$, which lies in $T_D$. We argue by induction on their
number. If there are none, use the local argument. Otherwise
let $p$ be the parameter of the first crossing over $f$.
The initial path from $x$ to the near image of $p$, together
with the spoke at $x$, bounds the distance in $X_f$ from the
cone labelled $D$ to $p$ by the lower incidence inequality.
Join this cone to $p$ by an edge-graph geodesic, and let $c$ be
its first ordinary vertex. The remaining part from $c$ to $p$
avoids the cone. On the near side its image and the attaching
path at the image of $c$, together with the initial path, join
$x$ to a neighbor $x'$ of the near cone without passing through
it. Thus $x,x'$ are at bounded ordinary distance. The ordinary
crossing at $c$ and the two attaching paths give a bounded
ordinary distance in $G$ from $x'$ to a neighbor of the far cone.
From that neighbor take the reverse attaching path, then the far
image of the part from $c$ to $p$, and resume the given path.
This path to $y$ avoids $S_D$ and has one fewer crossing. Both
procedures have at most $s$ steps, so all the bounds depend
only on $s$ and the fixed graphs, as required.

It remains to prove that $Y$ is fine and to determine the infinite vertex stabilizers.
Every ordinary vertex of $Y$ has finite degree, since there are
finitely many ordinary generators and peripheral representatives.
For a simple circuit of $n$ edges entering a collapsed vertex
from a given ordinary vertex, the two preceding arguments bound
the ordinary distance in $G$ to the next vertex in terms of $n$.
An ordinary ball in $G$ is finite, and for a given ordinary
neighbor there is only one spoke to that collapsed vertex.
Thus at every step there are finitely many continuations of a
circuit through a given edge, proving fineness.

The graph $Y$ is connected and has finitely many $G$-orbits
of edges. The action of $G$ is free on ordinary vertices.
The group is torsion-free, since a finite-order element fixes a
vertex of $T$ and the vertex groups are torsion-free. Hence no
edge with ordinary endpoints can be inverted, and a spoke cannot
be inverted since its endpoints have different types. Every
edge stabilizer is therefore trivial. The infinite vertex
stabilizers are precisely the groups $D$. They are finitely
generated free abelian by Section~\ref{inputs}. Taking one
representative of each conjugacy class, the fine graph definition
of relative hyperbolicity \cite[Definition 1.1]{BW} proves
Theorem~\ref{comb}.\hfill$\square$

\section{The graph of conjugacy classes of powers}\label{sec:C}
In this section we study conjugacy of nonzero powers of
elements of the vertex groups of an amalgamated product. We
associate a graph to this problem and describe the connected
components which contain circuits (Theorem~\ref{conjC}).

Let $L$ be a group. Two elements $g,h\in L$ of infinite order are
\emph{commensurable up to conjugacy} if $g^m$ is conjugate in $L$
to $h^n$ for some nonzero integers $m,n$. This is an equivalence
relation. For transitivity, in two successive conjugacies take
powers so that the two powers of the intermediate element agree.
We call the equivalence class $[g]_L$ of $g$ its \emph{power class}
and denote the set of power classes by $\mathcal R(L)$.

In a free group each nonidentity element lies in a unique maximal
cyclic subgroup. Thus power classes correspond to conjugacy classes
of maximal cyclic subgroups. In particular, for a fixed basis, the
set of basis elements occurring in a cyclically reduced representative
of a power class is independent of the representative. We call this
set the \emph{support} of the class. An embedding $\iota\colon L\to L'$
induces the map
\[
 \mathcal R(\iota)\colon\mathcal R(L)\longrightarrow\mathcal R(L'),
 \qquad [g]_L\longmapsto[\iota(g)]_{L'}.
\]
This map need not be injective.

Fix an integer $k\ge1$. In the free group $F(a_0,\ldots,a_k)$ put
\[
 M=F(a_1,\ldots,a_{k-1}),\qquad A=M*\langle a_0\rangle,\qquad
 B=M*\langle a_k\rangle,
\]
where $M=1$ for $k=1$. Define the isomorphism
$\sigma\colon A\to B$ by $\sigma(a_i)=a_{i+1}$ for $0\le i<k$.
For $j\in\Z$ put $I_j=\{i\in\Z:0\le i\le k,\ 0\le i+j\le k\}$.
The shift by $j$ is the isomorphism
\[
 \sigma^j\colon F(a_i\mid i\in I_j)\longrightarrow
 F(a_{i+j}\mid i\in I_j),\qquad a_i\longmapsto a_{i+j}.
\]

Choose $x\in A\setminus M$ and $y\in B\setminus M$, and set
\[
 E_x=\langle M,x\rangle\le A,\qquad E_y=\langle M,y\rangle\le B.
\]
Let $K$ be a group with embeddings $E_x\to K$ and $E_y\to K$
which agree on $M$. Suppose that the induced maps
\begin{equation}\label{middle}
       \mathcal R(E_x)\longrightarrow\mathcal R(K),\qquad
       \mathcal R(E_y)\longrightarrow\mathcal R(K)
\end{equation}
are injective. Let $H$ be the fundamental group of the path of
groups with successive vertex groups $A,K,B$ and edge groups
$E_x,E_y$. Thus
\[
                       H=A*_{E_x}K*_{E_y}B.
\]
Here and below the outside edge maps are the inclusions $E_x\to A$
and $E_y\to B$. Either embedding into $K$ may be an isomorphism.
For example, consider the group
\[
 H=\langle a_0,\ldots,a_k\mid UV=1\rangle,\qquad
 U\in A\setminus M,\quad V\in B\setminus M.
\]
Take $x=U$, $y=V$ and $K=M*\langle s\rangle$, and identify $U$
with $s$ and $V$ with $s^{-1}$. The two identifications give
isomorphisms onto $K$ by Lemma~\ref{strip} below.

Define a graph $\Gamma$ with vertex set $\mathcal R(H)$ and edge
set $\mathcal R(A)$. The endpoints of the edge $[w]_A$ are
\[
                      [w]_H,\qquad [\sigma(w)]_H .
\]
Distinct edges may have the same endpoints. We disregard orientation
when considering paths and circuits. By a \emph{circuit} we mean a
simple closed edge path, including a loop or a pair of parallel
edges. A \emph{pendant path} is a simple path which meets the
remainder of its component in just one endpoint. We measure length
by the number of edges.

\begin{thm}\label{conjC}
Every component of $\Gamma$ containing a circuit is finite and
has exactly one circuit. At most one such component has edges
outside its circuit. Those edges form at most two pendant paths,
each of length at most $k-1$, of total length at most $k$.
The two paths may have the same point of attachment.
\end{thm}

We make no CSA assumption on $H$ or on its HNN extension with
associated isomorphism $\sigma$. We first determine which power
classes can be identified by the inclusions of the edge groups
in the two outside vertex groups.

\subsection{A calculation in a free group}

In this subsection let $M$ be a finitely generated free group
with a fixed basis, $F=M*\langle a\rangle$, $x\in F\setminus M$
and $E=\langle M,x\rangle$. Write $x=mX m'$ without cancellation,
where $m,m'\in M$ are the maximal initial and terminal subwords
on the basis of $M$. Then $X$ begins and ends with $a^{\pm1}$.
Write
\[
             X=u c u^{-1}
\]
without cancellation, where $c$ is cyclically reduced. For a
reduced word $w$ in the given basis of $F$ denote its length by
$|w|$ and the number of occurrences of $a^{\pm1}$ by $d(w)$.

\begin{lemma}\label{strip}
We have $E=M*\langle X\rangle=M*\langle x\rangle$.
The map $\mathcal R(E)\to\mathcal R(F)$ induced by inclusion
is injective if $d(c)>0$. If $d(c)=0$, its only fiber with
more than one element is
\[
                              \{[X]_E,[c]_E\}.
\]
In this latter case, if a cyclically reduced word $w$ involves
$a^{\pm1}$ and $|w|\le |c|$, no nonzero power of $w$ is conjugate
in $F$ into $E$.
\end{lemma}

\begin{proof}
Let $R$ be the rose with one oriented loop for each basis element
of $F$. Construct a labelled graph $Y$ by joining the rose for $M$
at a vertex $o$ to a circle labelled $c$ by a path labelled $u$.
When $u$ is empty, attach the circle at $o$.
The labelling map $Y\to R$ is an immersion. Indeed, if $u$ is
empty, the two directions of the circle at $o$ have distinct labels
outside the rose for $M$, since $c=X$ is cyclically reduced.
Otherwise the path leaves $o$ with label $a^{\pm1}$, and the three
directions at its other endpoint have distinct labels since
$ucu^{-1}$ is reduced and $c$ is cyclically reduced.
It follows that the induced homomorphism $\pi_1(Y,o)\to F$ is
injective, with image $M*\langle X\rangle$. Replacing $X$ by
$mXm'$ is an invertible change of free basis fixing the basis
of $M$. This proves the free product decompositions.

A conjugacy class in $F$ meets $E$ if and only if its cyclic word
labels a closed immersed path in $Y$. Indeed, cyclic reduction of
a based loop removes inverse initial and terminal paths. Conversely,
joining a closed immersed path to $o$ by a path and its inverse
gives a representative of the class in $E$.

Suppose $d(c)=0$. Then $u$ is nonempty. A periodic reduced path
whose label contains $a^{\pm1}$ must traverse the joining path.
Before returning it goes at least once around the circle. Its
label therefore contains $|c|$ consecutive letters from $M$.
Every block of length $|c|$ in the bi-infinite repetition of a
word $w$ as in the last assertion contains $a^{\pm1}$. The same
holds for $w^{-1}$. Thus no cyclic permutation of a nonzero power
of $w$ has a closed lift. This argument allows proper powers for
both $c$ and $w$.

Now suppose that nonzero powers of two elements of $E$ are
conjugate in $F$. By choosing the orientations and initial
vertices of the corresponding closed immersed paths in $Y$, we
obtain two periodic lifts of the same bi-infinite reduced word,
with a common period. If the two lifts meet at the same time,
they coincide throughout by the immersion property. The two
powers are then conjugate in $E$. We may therefore assume that
at each integer time the lifts are at distinct vertices.

If the common label uses only letters from $M$, each lift stays
on the rose or on a circle labelled entirely in $M$. The latter
possibility occurs only for $d(c)=0$ and accounts for precisely
the pair $[X]_E,[c]_E$. Indeed, $X$ and $c$ then belong to
distinct free factors of $E$ and are conjugate in $F$.
Henceforth the common label contains $a^{\pm1}$.

Suppose first that the joining path is empty.
Here $d=d(c)>0$. Each trip around the circle uses $d$ successive
occurrences of $a^{\pm1}$. The two lifts thus partition the
ordered sequence of these occurrences into blocks of size $d$.
The two partitions differ by a fixed offset modulo $d$.
Offset zero would give a simultaneous departure from $o$.
With nonzero offset each block overlaps two blocks of the other
partition. At each overlap a nonempty suffix of one oriented
circle word equals a prefix of the other, since each circle word
begins and ends with $a^{\pm1}$. Opposite orientations would
make this suffix equal to its inverse. Thus all trips have the
same orientation.

At a block boundary in either lift the intervening $M$-word is
the gap at a fixed position within a block of the other lift.
It is therefore constant in each lift. To see that the two
constants agree, compare, in a common period, the multisets of
$M$-words between successive occurrences of $a^{\pm1}$, allowing
empty gaps. The two lifts have the same number of blocks, so
the internal gaps of the oriented circle word occur with the
same multiplicities. The remaining boundary gaps must agree.
Hence the two lifts repeat the same closed path up to a change
of initial vertex and give the same power class in $E$.

Suppose now that the joining path is nonempty.
In each lift call a maximal interval of consecutive integer times
at $o$ a \emph{visit}. If neither lift visits $o$, both run on
the circle and give the class $[X]_E$. Otherwise, between
successive visits in one lift the label is $u c^n u^{-1}$ with
$n\ne0$. The word read during each visit is a nonempty word
in $M$, since a reduced path cannot immediately reverse the
joining path.

Order the visits of both lifts together. They are disjoint in
time. We claim that the gap from the end of one visit to the
beginning of the next has length greater than $2|u|$.
For two visits in the same lift this follows from the formula
for the intervening word. For different lifts let $l$ be the
gap length. If $l<|u|$, the gap word is a nonempty prefix of $u$
and also the inverse of that prefix. If $|u|\le l<2|u|$, the
outgoing $u$ and the incoming $u^{-1}$ overlap in a nonempty
suffix of $u$ equal to its inverse. Finally, $l=2|u|$ gives
immediate cancellation. This proves the claim.

Every traversal of the joining path is within $|u|$ of a visit.
Thus, when one lift leaves $o$, the other is on the circle and
continues along it. The first letter of $u$ is $a^{\pm1}$,
which is impossible for $d(c)=0$. This settles that case.

Suppose $d(c)>0$. If two consecutive visits in the combined
order belonged to one lift, the gap estimate would keep the
other lift on the circle throughout the intervening excursion
$u c^n u^{-1}$. Reading at least one whole period of the circle
word determines the next letter by periodicity. The first lift,
however, leaves the circle along $u^{-1}$, whose first letter
differs from the next circle letter by immersion. This excludes
also the case when only one lift visits $o$. Thus the visits
alternate.

Index the successive gaps by $i\in\Z$. The word in gap $i$ has
the form $u P_i u^{-1}$ with $P_i$ nonempty. During $P_i$ one
lift begins a run around the circle and the other ends one.
Opposite orientations would make $P_i$ equal to its own inverse,
since it is a prefix of one periodic word and a suffix of the
oppositely oriented word. All runs therefore have the same
orientation. Replace $c$ by $c^{-1}$ if necessary, replacing
$X$ by $X^{-1}$ as well. If $|P_i|\ge |c|$, periodicity again
forces the same next letter when one lift leaves the circle
and the other continues. Hence $P_i$ is both a proper prefix
and a suffix of $c$.

Let $m_i$ be the word read during the visit between gaps $i$
and $i+1$. The other lift runs around the circle a positive
number $n_i$ of times, giving the equality of reduced words
\[
            c^{n_i}=P_i u^{-1}m_i u P_{i+1}.
\]
Put $r_i=d(P_i)$ and $d=d(c)$. We have $0\le r_i<d$.
Indeed, if a proper prefix and suffix contained all occurrences
of $a^{\pm1}$, the first such occurrence in $c$ would have two
different positions. Counting occurrences in the displayed
equality and subtracting consecutive equations gives
\[
 d n_i=r_i+r_{i+1}+2d(u),\qquad
 d(n_{i+1}-n_i)=r_{i+2}-r_i .
\]
Since $|r_{i+2}-r_i|<d$, we obtain $r_{i+2}=r_i$ and $n_i=n$
independent of $i$. The $(r_i+1)$-st occurrence of $a^{\pm1}$
in $c^n$ is the first such occurrence in the displayed copy
of $u^{-1}$. Its position in $u^{-1}$ is fixed, since $u$
contains $a^{\pm1}$. Thus $|P_{i+2}|=|P_i|$ and $P_{i+2}=P_i$.

Finally put $V_i=u^{-1}m_i u$. A cyclic permutation takes
\[
 c^n V_{i+1}=P_i V_i P_{i+1} V_{i+1}
 \quad\text{to}\quad
 P_{i+1} V_{i+1} P_i V_i=c^n V_i .
\]
Conjugating by $u$ shows that $X^n m_{i+1}$ and $X^n m_i$ are
conjugate in $F$. After reducing $X^n$ to $u c^n u^{-1}$, both
words are cyclically reduced. Their multisets of gaps between
successive occurrences of $a^{\pm1}$ agree. Removing the common
internal gaps of $u c^n u^{-1}$ leaves $m_{i+1}=m_i$. Thus
both lifts repeat the same closed path up to a change of initial
vertex and represent the same power class in $E$.
\end{proof}

\subsection{Proof of Theorem~\ref{conjC}}

\begin{proof}
We first keep the power classes of the three vertex groups separate.
Let $\Lambda$ be the graph with vertex set
\[
              \mathcal R(A)\ \sqcup\ \mathcal R(K)\
                           \sqcup\ \mathcal R(B)
\]
and the following edges. For each class in $\mathcal R(E_x)$
join its images in $\mathcal R(A)$ and $\mathcal R(K)$.
For each class in $\mathcal R(E_y)$ join its images in
$\mathcal R(K)$ and $\mathcal R(B)$. Call these edges
\emph{internal}. For each $[w]_A$ add a \emph{shift edge}
from $[w]_A$ to $[\sigma(w)]_B$. The shift edges form a matching
between the two outside sets of vertices, since
$\mathcal R(\sigma)\colon\mathcal R(A)\to\mathcal R(B)$
is a bijection.

We describe the relation between $\Lambda$ and $\Gamma$.
The inclusions of the three vertex groups induce the map
\[
 V(\Lambda)\longrightarrow\mathcal R(H),\qquad
 [u]_J\longmapsto[u]_H\quad (J\in\{A,K,B\}).
\]
Two vertices
have the same image if and only if they can be joined by a path
of internal edges. One implication follows from the edge relations.
For the converse let $g,f$ be elements of infinite order in two
vertex groups, possibly of the same type. Suppose
$g^m=h f^n h^{-1}$ for $h\in H$ and $mn\ne0$. In the Bass--Serre
tree of the path of groups for $H$ the common element fixes the
vertex for $g$ and the translate by $h$ of the vertex for $f$.
It therefore fixes the segment between them. For each edge of
this segment, conjugating the common element into the corresponding
edge group gives a power class in that group. At consecutive edges
the two classes have the same image in the intervening vertex
group, since the two choices of coordinates differ by conjugation
in that group. This gives the required internal path. If the
segment is a point, the two classes already agree in one vertex
group.

Consequently, contracting each component of the internal subgraph
of $\Lambda$ to a point and retaining each shift edge gives
$\Gamma$ up to isolated vertices. In particular, a shift edge
whose endpoints have the same image becomes a loop.

We next determine the degrees of the vertices of $\Lambda$.
Every vertex of $\mathcal R(K)$ has degree at most two
by \eqref{middle}. At a vertex of $\mathcal R(A)$ there is one
shift edge, and the internal edges correspond to the fiber of
$\mathcal R(E_x)\to\mathcal R(A)$. The analogous assertion holds
for $\mathcal R(B)$ and $\mathcal R(E_y)\to\mathcal R(B)$.
By Lemma~\ref{strip}, on each side at most one vertex has degree
greater than two, and its degree is three. On the $A$ side such
a vertex is $[c]_A$, where removing the initial and terminal
$M$-words from $x$ gives $ucu^{-1}$ with $1\ne c\in M$
cyclically reduced. On the $B$ side denote the corresponding
vertex by $[d]_B$, with $1\ne d\in M$ obtained in the same way
from $y$.

Let $\Lambda_0$ be the spanning subgraph of $\Lambda$ consisting
of all shift edges and just those internal edges which come from
power classes in $M$. The maps from $\mathcal R(M)$ to
$\mathcal R(A),\mathcal R(B)$ and $\mathcal R(K)$ are injective.
Indeed, $M$ is a free factor of $A,B,E_x,E_y$, and the two
maps in \eqref{middle} are injective. For each $1\ne h\in M$
the two internal edges at $[h]_K$ join it to $[h]_B$ and
$[h]_A$, with no further choices.

Every component of $\Lambda_0$ containing a shift edge is a
finite path. To see this, take a cyclically reduced representative
of the class labelling that edge and shift it down until the
least index in its support is zero. Denote this word by $w_0$,
its greatest index by $s$, and put $n=k-s$. The successive
translates are $w_j=\sigma^j(w_0)$ for $0\le j\le n$.
The path consists of the $n$ shift edges
\[
              [w_j]_A\longrightarrow [w_{j+1}]_B
                        \qquad(0\le j<n)
\]
joined in order by the two internal edges through $[w_j]_K$
for $1\le j<n$. Its endpoints are $[w_0]_A$ and $[w_n]_B$.
Neither admits an internal edge in $\Lambda_0$, since its
support contains $a_0$ or $a_k$, respectively. The least index
increases by one at every shift, and distinct intermediate
translates remain distinct in $\mathcal R(K)$. This proves the
assertion, with $1\le n\le k$. The other components of $\Lambda_0$
are isolated vertices in $\mathcal R(K)$.

Suppose $[c]_A$ has degree three in $\Lambda$. It is an interior
vertex of one of the paths of $\Lambda_0$. Let $r$ be the least
index in the support of $c$. The left endpoint of its path is
$[\sigma^{-r}(c)]_A$. The word $\sigma^{-r}(c)$ is cyclically
reduced, has length $|c|$ and contains $a_0^{\pm1}$. By
Lemma~\ref{strip} no nonzero power of this word is conjugate
in $A$ into $E_x$. Hence this endpoint has degree one even
in $\Lambda$. Likewise, if $[d]_B$ has degree three and $s'$
is the greatest index in the support of $d$, the right endpoint
$[\sigma^{k-s'}(d)]_B$ of its path has degree one in $\Lambda$.

If a path of $\Lambda_0$ contains just one vertex of degree
three in $\Lambda$, remove the segment from the endpoint of
degree one just found up to that vertex, retaining the vertex.
Every interior vertex of this segment has degree two in $\Lambda$.
If both vertices of degree three are on the same path, both
endpoints have degree one. Starting at each end, remove the
segment up to the \emph{first} vertex of degree three encountered,
retaining that vertex. The two segments are disjoint, irrespective
of the order of the two vertices. In either case we have removed
a pendant path for each vertex of degree three. Each removed path
uses at most $k-1$ shift edges, since its vertex of attachment
occurs at an intermediate index $1\le j<n$ and $n\le k$.

Each deletion preserves connectedness of the rest of the component
and preserves all its circuits. The remaining graph has maximum
degree at most two. Thus each of its components containing a
circuit consists of that circuit alone. In particular, every
component of $\Lambda$ containing a circuit is finite and has a
unique circuit, with only the removed paths attached to it.

If both vertices of degree three lie on one path of $\Lambda_0$,
the two removed paths belong to the same component and together
use at most $n\le k$ shift edges. Suppose they lie on different
paths. Choose the shorter of $c,d$ in ordinary word length,
choosing either in case of equality. \emph{Both} endpoints of
its path in $\Lambda_0$ have degree one in $\Lambda$. Indeed,
the two extreme translates of the shorter word each have length
at most $|c|$ and at most $|d|$, so Lemma~\ref{strip} applies at
both ends. Each direction along this path from its only vertex
of degree three leads to a leaf without an intervening branch.
The one remaining incident edge cannot alone put the vertex on
a circuit. Thus the vertex lies on no circuit. Since each removed
path in a component with a circuit is attached directly to that
circuit, at most one removed path contributes in this case.
This bound also holds when $\Lambda$ has at most one vertex of
degree three.

We can now pass from $\Lambda$ to $\Gamma$.
A circuit in $\Gamma$ lifts to a circuit in $\Lambda$ by joining
consecutive shift edges by simple internal paths. Distinct vertices
of the circuit use disjoint internal components. For a loop, join
the endpoints of its single shift edge in one internal component.
Thus the corresponding component of $\Lambda$ has a unique circuit
and this circuit contains a shift edge. Contracting its internal
edges gives a circuit, possibly a loop. The attached paths contract
to paths of lengths equal to their respective numbers of shift
edges. There are no further identifications along these paths,
since all edges off the circuit in this component of $\Lambda$
are bridges. The two attachment points may become equal. This
proves the theorem.
\end{proof}

For Section~\ref{exc} we need the finiteness assertion \emph{before}
contraction. As proved above, every component of $\Lambda$
containing a circuit is finite. At most one component contains
a circuit made up entirely of internal edges. Indeed, at a middle
vertex of such a circuit one edge leads to the $A$ side and the
other to the $B$ side by \eqref{middle}. Each outside vertex on
the circuit has two internal edges and one shift edge. There is
at most one such vertex on each side, so every internal circuit
must pass through both of these vertices. In fact the circuit
has length four. It alternates between middle and outside
vertices, and there are precisely two outside vertices on it.

We record also what happens to this component under contraction.
Let $P$ be a component of $\Lambda$ containing an internal circuit,
and let $u$ be the image of the circuit in $\Gamma$. The
contraction maps $P$ onto the component of $u$. Indeed, the
preimage in $\Lambda$ of any vertex in the image is a whole
connected component of the internal subgraph. Every incident
edge in $\Gamma$ is the image of a shift edge with one endpoint
in that preimage. Induction on the length of a path starting at
$u$ proves the assertion. Since the only circuit of $P$ is
internal, every shift edge of $P$ lies in one of the deleted
pendant paths. Consequently the component of $u$ is a finite
tree with at most $k$ edges. This conclusion also applies to
walks with backtracking.

\section{The two families of primitive extension groups}\label{primitive}
We now describe the two types of primitive extension groups
to which we apply Theorem~\ref{conjC}. In both cases the first
step is to rewrite the defining relation in a free group with
an indexed basis.

We use the notation of \cite[Section 3.1 and Definition 5.1]{HL}.
For coprime positive integers $p,q$ let $\operatorname{pr}_{p/q}$
be the lower Christoffel word in two letters. It is read along
the shortest lattice path from $(0,0)$ to $(q,p)$ below the
straight segment joining these points, with no lattice point
strictly between the path and the segment. The first letter
denotes a horizontal step to the right and the second a vertical
step upwards. This is a primitive word with respective exponent
sums $q,p$.

In the free group $F(a,t)$ put $a_i=t^{-i}at^i$ for $0\le i\le k$.
These elements freely generate a subgroup which we identify with
$F(a_0,\ldots,a_k)$ of Section~\ref{sec:C}. Use the subgroups
$M,A,B$ of that section. For $x\in A\setminus M$, $y\in B\setminus M$
and, in the second family, $1\ne z\in M$, consider the presentations
\[
 \begin{aligned}
 E_{p/q}(x,y)&=\langle a,t\mid\operatorname{pr}_{p/q}(x,y)\rangle,\\
 F_{p/q}(x,y,z)&=\langle a,t\mid\operatorname{pr}_{p/q}(xy,z)\rangle.
 \end{aligned}
\]
In either case the Magnus base $H$ is the group on $a_0,\ldots,a_k$
with the indicated rewritten relator. The associated isomorphism
of the Magnus splitting is $\sigma\colon A\to B$. Indeed the
rewritten relator is cyclically reduced in the amalgam $A*_M B$
up to cyclic permutation and combining adjacent factors. In the
first case it alternates nonzero powers of $x$ and $y$, and in
the second it alternates $x$ and $yz^j$ with $j\ge0$. All these
syllables lie outside $M$, since $M$ is a free factor on both
sides. Hence it is conjugate into neither $A$ nor $B$. The
Freiheitssatz now applies to the two sets of generators.

For the assertion about $\Gamma$ we need only the displayed word
conditions. When we speak of \emph{primitive extension groups}
we impose all the hypotheses of \cite{HL}. In the first family
$\langle x\rangle,\langle y\rangle$ must form a malnormal family
in $F(a_0,\ldots,a_k)$, that is, both are malnormal and no
conjugate of one meets the other nontrivially. In the second
family $\langle z\rangle$ must be malnormal in $M$. In addition,
for slope one in the first family and integral slope in the
second, every expression of the defining word as $x'y'$ in the
free group, with $x'\in A\setminus M$ and $y'\in B\setminus M$,
must give a malnormal family $\langle x'\rangle,\langle y'\rangle$.

\begin{cor}\label{allslopes}
For both presentations the graph $\Gamma$ of the Magnus splitting
satisfies the conclusion of Theorem~\ref{conjC} for every positive
reduced slope.
\end{cor}

\begin{proof}
Introduce two formal letters $X,Y$ standing for $x,y$.
Let $K$ be the group on the basis of $M$ and $X,Y$ with defining
relation $\operatorname{pr}_{p/q}(X,Y)=1$ in the first case and
$\operatorname{pr}_{p/q}(XY,z)=1$ in the second. By Lemma~\ref{strip}
there are homomorphisms
\[
 E_x\longrightarrow K,\quad x\longmapsto X,\qquad
 E_y\longrightarrow K,\quad y\longmapsto Y
\]
which fix the basis of $M$. We verify that these homomorphisms
are injective and induce the injections \eqref{middle}. Eliminating
$X,Y$ from the presentation of the resulting path of groups
then gives $H$.

The quotient of the free group of rank two by the normal closure
of the primitive word $\operatorname{pr}_{p/q}$ is infinite cyclic.
Since the exponent sums are $q,p$ and $\gcd(p,q)=1$, we can
choose a generator $w$ so that the two letters have images
$w^p,w^{-q}$, respectively.

In the first family we obtain
\[
          K=M*\langle w\rangle,\qquad X=w^p,\quad Y=w^{-q}.
\]
For every nonzero integer $j$ the inclusion
$M*\langle w^j\rangle\hookrightarrow M*\langle w\rangle$
induces a map
$\mathcal R(M*\langle w^j\rangle)\to\mathcal R(M*\langle w\rangle)$.
It is injective. Indeed, two cyclically reduced products of at
least two syllables in a free product are conjugate if and only
if their syllable sequences agree up to cyclic permutation.
This applies to their nonzero powers as well, and equality of
syllables in $K$ gives equality in the subgroup. For elements in
a single factor the assertion follows from conjugacy in that factor.

In the second family take $XY$ in place of the generator $Y$.
Applying the same exponent calculation to $XY,z$, we obtain
\[
 C=M*_{\langle z\rangle=\langle w^{-q}\rangle}\langle w\rangle,
 \qquad K=C*\langle X\rangle=C*\langle Y\rangle,\qquad XY=w^p .
\]
Here $z=w^{-q}$, so the amalgamated subgroup has index $q$
in $\langle w\rangle$. The two free product descriptions follow
by eliminating $Y$ and $X$, respectively. In particular the
maps $M*\langle X\rangle\to K$ and $M*\langle Y\rangle\to K$
are embeddings.

To see that the inclusion induces an injection
$\mathcal R(M)\to\mathcal R(C)$, consider two elements of $M$
with nonzero powers conjugate in $C$. In the Bass--Serre tree
of the amalgam the common element fixes the segment between
the vertex for $M$ and its translate by the conjugator.
If the segment has positive length, its first and last edges
show that both elements have powers conjugate in $M$ into
$\langle z\rangle$. Thus both have class $[z]_M$. Otherwise
the conjugator belongs to $M$. This argument also applies when
$z$ is a proper power. The free product conjugacy argument above
now proves \eqref{middle} for the second family.
Theorem~\ref{conjC} applies in both cases.
\end{proof}

In the following cases the relator has the form $UV$ up to
cyclic permutation. In the first family take $(U,V)=(x^q,y)$
if $p=1$ and $(U,V)=(x,y^p)$ if $q=1$. In the second family
take $(U,V)=(x,yz^p)$ if $q=1$. In each case
Theorem~\ref{conjC} applies directly. The factors may be proper powers.

\subsection{Sharpness of the length bound}\label{sharp}

For every $k\ge2$ an individual pendant path can have length $k-1$,
even for a CSA primitive extension group. Put $b=a_{k-1}$ and
consider $G=E_1(x,y)$ with
\[
              x=a_0 b a_0^{-1},\qquad y=a_k^{-1}.
\]
The cyclic subgroups generated by $x,y$ are conjugates of
distinct basis factors. For the additional condition at slope one
let $xy=x'y'$ with $x'\in A$, $y'\in B$. Then $x'=xm$,
$y'=m^{-1}y$ for some $m\in M$, since $A\cap B=M$ in the
ambient free group. Call an element \emph{root-free} if it is
nontrivial and is not a proper power. The word $m^{-1}y$
contains exactly one $a_k^{\pm1}$ and is root-free. If $m\ne1$,
the word $xm$ is cyclically reduced with exactly one positive
occurrence of $a_0$, hence is root-free. For $m=1$ it is conjugate
to $b$. The supports of the two cyclic words distinguish their
power classes. Thus the cyclic subgroups form a malnormal family,
as required in \cite[Section 3.1]{HL}.

Eliminating $a_k$ gives $H=A$. Define $\phi\colon A\to A$ by
\[
 \phi(a_i)=a_{i+1}\quad(0\le i<k-1),\qquad
 \phi(b)=a_0 b a_0^{-1}.
\]
The endomorphism $\phi$ is injective by Lemma~\ref{strip}, so
we have the ascending HNN extension
\[
 G=\langle A,t\mid t^{-1}g t=\phi(g)\ (g\in A)\rangle .
\]
The component of $[b]_A$ consists of a path of length $k-1$
and a loop, given by
\[
 [a_i]_A\longrightarrow [a_{i+1}]_A\quad(0\le i<k-1),
 \qquad [b]_A\longrightarrow[b]_A .
\]
Indeed, by the last assertion of Lemma~\ref{strip}, $[a_0]_A$
has no preimage under $\mathcal R(\phi)\colon\mathcal R(A)\to
\mathcal R(A)$. Only $[b]_A$ has two preimages, already accounted
for by $[a_{k-2}]_A$ and $[b]_A$. Thus the displayed edges
exhaust the component.

We verify directly that $G$ is CSA. First, $\phi$ preserves
root-free elements. If a cyclically reduced word involves $b$
and another generator, write its cyclic form as a product of
blocks $b^{m_i}v_i$ with $m_i\ne0$ and nonempty reduced $v_i$
on $a_0,\ldots,a_{k-2}$. Its image is cyclically reduced,
with blocks
\[
                a_0 b^{m_i}a_0^{-1}\sigma(v_i).
\]
Positive occurrences of $a_0$ mark precisely the beginnings of
the blocks. A nontrivial rotational period of the image must
permute these beginnings, and each block determines $m_i,v_i$
uniquely. Such a period gives a nontrivial period of the original
cyclic word. For words avoiding $b$ or supported on $b$ alone
the assertion follows immediately from the formula for $\phi$.

Cyclic length never decreases under $\phi$ and strictly increases
in the mixed case just considered. Every word with at least two
generators in its cyclic support reaches that case after finitely
many shifts. A power of a single generator other than $b$ moves
through distinct supports until it reaches a power of $b$.
Consequently, if $\phi^h(g)$ is conjugate in $A$ to $g$ for
$h>0$ and $g\ne1$, then $g$ is conjugate to a nonzero power of $b$.

Let $\eta\colon G\to\Z$ be the height homomorphism given by
$\eta(t)=-1$ and $\eta(A)=0$. Its kernel
$N=\bigcup_{j\ge0}t^j A t^{-j}$ is an increasing union of free
groups. The inclusions preserve root-free elements, so $C_N(g)$
is infinite cyclic for $1\ne g\in N$. Indeed, a generator of
its centralizer at any stage remains a maximal cyclic generator
at all later stages.

Define $\epsilon\colon G\to\Z$ by $\epsilon(a_i)=1$ and
$\epsilon(t)=0$. If $z$ has nonzero height, the restriction
$\epsilon\colon C_N(z)\to\Z$ is injective. To see this, after
inverting $z$ if necessary write $z=n t^{-h}$ with $n\in N$,
$h>0$. For $1\ne g\in C_N(z)$ conjugate the equation
$zgz^{-1}=g$ by a sufficiently large power of $t^{-1}$ so that
$n,g$ are both in $A$. Now $n\phi^h(g)n^{-1}=g$, so $g$ is
conjugate to a nonzero power of $b$ and $\epsilon(g)\ne0$.
In particular $C_N(z)$ is abelian. Moreover, no $1\ne g\in N$
is conjugate to its inverse. Inside $N$ this follows by local
freeness. A conjugator $z$ of nonzero height would give
$g\in C_N(z^2)$ and $\epsilon(g)=0$.

For $1\ne g\in N$ put $C=C_N(g)$. Its normalizer centralizes
$C$ by the absence of inversions. Conversely, every element
centralizing $g$ normalizes $C$, since $N$ is normal in $G$.
Thus $D=C_G(g)=N_G(C)$ is abelian, since $C$ is central in $D$
and the homomorphism $D/C\to\Z$, $dC\mapsto\eta(d)$, is injective
since $D\cap N=C$.
If $D\cap fDf^{-1}$ contains $z\ne1$, then $C$ and $fCf^{-1}$
lie in the abelian group $C_N(z)$, whether or not $z$ has height
zero. Maximal cyclicity in $N$ forces equality, so $f\in D$.

Finally, suppose $z\ne1$ lies outside all these subgroups $D$.
Every nonzero power of $z$ also lies outside them by malnormality.
Hence $C_G(z^m)\cap N=1$ for $m\ne0$, since a nonidentity element
of this intersection would have a centralizer containing $z^m$.
Each $C_G(z^m)$ therefore embeds in $\Z$ by the height map.
It is cyclic and equals $C_G(z)$, since it contains $z$.
Any conjugacy between nonidentity elements of $C_G(z)$ preserves
height and hence identifies equal elements. Their centralizers
coincide with $C_G(z)$ by taking a common nonzero power with $z$.
Thus the conjugator belongs to $C_G(z)$. All centralizers of
nonidentity elements are therefore abelian and malnormal, proving
that $G$ is CSA.

\section{The finiteness condition in the Magnus splitting}\label{application}
We prove that for a CSA primitive extension group the
intersections occurring in \eqref{F} represent only finitely
many conjugacy classes in $A$. The point is to relate these
intersections to the circuits considered in Section~\ref{sec:C}.

Let $G$ be the Magnus HNN extension of $H$ with associated
isomorphism $\sigma\colon A\to B$. With the indexing convention
of Section~\ref{primitive}, the stable letter in the convention
of the introduction is $t^{-1}$, so that $t^{-1}gt=\sigma(g)$
for $g\in A$. Denote the Bass--Serre tree by $T$ and the stabilizer
of a cell $f$ by $G_f$. The distinguished edge $e$ has endpoints
$tH,H$ and stabilizer $A$.

Recall that in a CSA group distinct maximal abelian subgroups
intersect trivially. Indeed, by malnormality the centralizer of
any nonidentity element lies in every maximal abelian subgroup
containing the element. For a maximal abelian subgroup $D$ of $G$
containing $\Z^2$, let $T_D$ consist of the vertices and edges $f$
of $T$ for which $D\cap G_f\ne1$.

\begin{lemma}\label{embedC}
Suppose $G$ is CSA and $H$ is torsion-free hyperbolic.
For every maximal abelian subgroup $D$ of $G$ containing $\Z^2$,
the quotient $D\backslash T_D$ embeds as a connected subgraph
of $\Gamma$ containing a circuit. The embeddings for nonconjugate
subgroups $D$ have disjoint images.
\end{lemma}

\begin{proof}
A copy of $\Z^2$ cannot fix a vertex, since $H$ is hyperbolic.
It therefore contains an element acting by a nontrivial translation
on a line $L_D$ in $T$. The group $D$ centralizes this element,
so it acts on $L_D$ by translations. The translation homomorphism
$D\to\Z$ has nontrivial kernel since $\Z^2$ does not embed in
$\Z$. The kernel is cyclic since it is abelian and lies in a
free edge group. In particular $D\cong\Z^2$.
The subgraph $T_D$ contains $L_D$ and is connected, since an
element of $D$ fixing a vertex fixes also the segment from that
vertex to $L_D$. Every nontrivial cell stabilizer in $D$ is
cyclic, being contained in the translation kernel.

Define a graph map $D\backslash T_D\to\Gamma$ as follows.
For a vertex $gH$ of $T_D$ put $U=H$, and for an edge $gA$
put $U=A$. In each case let $c$ generate $g^{-1}Dg\cap U$.
Assign the label $[c]_U$ to the orbit of the cell $gU$.
This gives a vertex of $\Gamma$ in the first case and an edge
in the second.
Changing the representative $g$ of the coset conjugates the
generator in $U$ up to inversion, and left translation by $D$
does not change the intersection. The labels are thus well
defined. For an edge $gA$ labelled $[c]_A$, the endpoints
$gH,gtH$ have labels $[c]_H,[t^{-1}ct]_H=[\sigma(c)]_H$,
respectively. Indeed, the edge stabilizer in $D$ is a nontrivial
subgroup of each cyclic endpoint stabilizer in $D$.

If $g_1 U,g_2 U$ have the same label for $D_1,D_2$, respectively,
there is $u\in U$ such that $g_2ug_1^{-1}$ conjugates a
nonidentity element of $D_1$ to an element of $D_2$. Hence it
conjugates $D_1$ onto $D_2$ by CSA. For $D_1=D_2=D$ it belongs
to $D$ by malnormality and takes the first cell to the second.
This proves injectivity and disjointness. The quotient of
$L_D$ by the nontrivial translation action gives a circuit in
$D\backslash T_D$.
\end{proof}

Hyperbolicity of $H$ was used only to exclude a fixed vertex for
$D$. For arbitrary $H$ the same proof applies to every such $D$
acting without a fixed vertex. Indeed, if a copy of $\Z^2$ in
$D$ fixed a vertex, that vertex would be unique since the edge
groups are free. It would therefore be fixed by $D$.

\begin{thm}\label{allCSA}
Every CSA primitive extension group of either type satisfies
the edge finiteness condition \eqref{F} in its Magnus splitting.
In particular, it is toral relatively hyperbolic.
\end{thm}

\begin{proof}
By the calculation in Section~\ref{primitive}, the cyclically
reduced rewritten relator involves both extreme letters. Under
the additional hypotheses of that section $H$ is a primitive
exceptional intersection
group in the sense of \cite[Section 3.1]{HL}. By
\cite[Theorem 3.5]{HL} it is $2$-free, that is, every subgroup
generated by at most two elements is free. In particular $H$ is
torsion-free. The characterization of negative immersions and
the hyperbolicity theorem in \cite[Introduction and Theorem 7.2]{OL}
give hyperbolicity of $H$. The Magnus subgroups are quasiconvex
by \cite[Theorem 4.7]{HL}.

The conjugate intersection alternative in (i) and finite generation
in (ii) follow from \cite[Theorems 1 and 2]{Collins}. For the reduced rank inequality in (ii), called strong inertia, apply \cite[Lemma 2.10]{OL} to the two Magnus subroses
in both orders. Their intersection is connected. The first
application gives the inequality for $I=A\cap B$ in $A$.
The second gives it for $I$ in $B$. Transporting the latter
inequality by $\sigma^{-1}\colon B\to A$ gives it for
$J=\sigma^{-1}(I)$ in $A$.
Thus Corollary~\ref{cor:count} gives finitely many $G$-conjugacy
classes of maximal abelian subgroups $D$ containing $\Z^2$.

By Lemma~\ref{embedC} and Corollary~\ref{allslopes} each
$D\backslash T_D$ is finite. For each of its edge orbits choose
an edge $g e$ in $T_D$. Transporting it to $e$ gives the subgroup
$g^{-1}Dg\cap A$. Replacing $g$ by $dgp$ with $d\in D$ and
$p\in A$ conjugates this subgroup by $p^{-1}$, so the orbit
determines a single $A$-conjugacy class. Conversely, every
nontrivial intersection $g^{-1}Dg\cap A$ arises in this way
since $ge\in T_D$. Taking the finitely many representatives
$D$ proves \eqref{F}. Theorem~\ref{comb} now gives toral relative
hyperbolicity.
\end{proof}

In fact, among representatives of distinct $G$-conjugacy classes
of $D$ at most one can have $T_D\ne L_D$, and the total number of
edge orbits outside the axes is at most $k$. Indeed, the embedded
axis circuit is the unique circuit of its component by
Theorem~\ref{conjC}, and the images for nonconjugate groups
are disjoint by Lemma~\ref{embedC}.

\section{Stable HNN extensions and their base groups}\label{stable}

In this section we consider a stable HNN extension. Recall that
this means that the pointwise stabilizer of every sufficiently
long segment of $T$ is cyclic or trivial. In this case we can
dispense with conditions (i) and (ii) of Theorem~\ref{comb}.
Furthermore, we show that the base group is undistorted in $G$.
We use the original peripheral structure of $H$ until explicitly
enlarging it. Recall that $\D$ consists of the maximal abelian
subgroups of $G$ containing $\Z^2$. A subgroup $D\in\D$ is
transverse if it has no fixed vertex in $T$.

\begin{lemma}\label{transverse}
Let $G$ be a CSA HNN extension of a toral relatively hyperbolic
group $H$ with finitely generated free associated subgroups $A,B$
which are relatively quasiconvex in $H$.
\begin{enumerate}
\item Under conditions (i), (ii) there are finitely many
$G$-conjugacy classes of transverse subgroups $D\in\D$.
\item For each $n\ge1$ there are finitely many $G$-orbits of
oriented segments of length $n$ whose pointwise stabilizer
contains a nonidentity element loxodromic in the group of every
interior vertex.
\end{enumerate}
\end{lemma}

\begin{proof}
If $A=1$, all edge stabilizers are trivial. A transverse $D$
would have a nontrivial translation kernel, which is impossible.
No segment of positive length has a nonidentity element in its
stabilizer, so the second assertion is vacuous. If $A\ne1$ and $H$ is abelian, the argument following
Theorem~\ref{comb} gives $H=A=B\cong\Z$, $G\cong\Z^2$ and
$\varphi=\mathrm{id}$. The tree is a line on which $t$ translates
by one edge, and the only transverse group is $G$. Both assertions
follow. Henceforth $H$ is nonabelian and $A\ne1$.

For the second assertion, let $U$ be an oriented segment ending
at a vertex $v$. By Section~\ref{localfinite}, $K_U$ is relatively
quasiconvex in $G_v$. Choose coordinates identifying $G_v$ with
$H$, and write $S$ for the image of $K_U$. Consider separately
the two types of incident edges. For an incoming edge put $V=A$,
and for an outgoing edge put $V=B$. For each type the possible
next edges modulo $K_U$ are parametrized by double cosets
$ShV\in S\backslash H/V$, excluding a reversal.
The extended stabilizer in these coordinates is $S\cap hVh^{-1}$.
If the extended segment satisfies the hypothesis, this intersection
contains an element loxodromic in $H$. There are finitely many
such double cosets by Section~\ref{localfinite}. Induction on the
length proves the assertion.

For the first assertion take a transverse $D$ and a nontrivial
element $c$ of its translation kernel. Then $c$ is loxodromic in
every vertex group on the axis. Indeed, otherwise a noncyclic
abelian vertex peripheral containing $c$ would be contained in
$C_G(c)=D$. This peripheral fixes a unique vertex since edge
groups are free. The group $D$ centralizes it and would fix that
vertex, a contradiction. Theorem B of
Appendix~\ref{app:B} uses only (i), (ii), freeness and CSA.
Apply the second assertion to the bounded lengths given there.
A cyclic segment stabilizer on the axis determines $D$ by taking
the centralizer of a nonidentity element. For axes having no such
segment the last part of Corollary~\ref{cor:count} is unchanged.
It uses only the inverse limit and the automorphism of the pointwise stabilizer of the axis. This proves the first assertion.
\end{proof}

\begin{thm}\label{vertex}
Let $G=\langle H,t\mid tat^{-1}=\varphi(a),\ a\in A\rangle$
be a CSA group, where $H$ is toral relatively hyperbolic and
$\varphi\colon A\to B$ is an isomorphism of finitely generated
free subgroups of $H$. Suppose $A,B$ are relatively quasiconvex
in $H$ and the splitting is stable. Then $G$ is toral relatively
hyperbolic and $H$ is undistorted and relatively quasiconvex in $G$.
\end{thm}

\begin{proof}
For $A=1$ the assertion follows from the free product decomposition.
For $H$ abelian and $A\ne1$ it follows from the description in
Lemma~\ref{transverse}. Henceforth $H$ is nonabelian and $A\ne1$.
Choose $N$ such that the stabilizer of every segment of $N$ edges
is cyclic or trivial. We use only the second assertion of
Lemma~\ref{transverse}.

We first verify condition \eqref{F}.
Take $D\in\D$ and $1\ne c\in A\cap D$. Starting with $e$,
travel towards the
fixed vertex of an elliptic $D$, or towards and then along the
axis of a transverse $D$. Choose the direction of $e$ accordingly.
The element $c$ fixes this entire route by the tree action.
Stop after $N$ edges or upon first reaching the terminal vertex
of a traversed edge where $c$ is parabolic, whichever occurs
first. The fixed vertex in the elliptic case is such a vertex.
At every interior vertex of this prefix $c$ is loxodromic.
Consequently Lemma~\ref{transverse}(2), applied separately to each length
from $1$ to $N$, gives finitely many orbits of prefixes, hence finitely many
$A$-orbits after fixing $e$ as the first edge and allowing both
directions of traversal. At length $N$ the stabilizer is cyclic.
If we stop earlier, the stabilizer $S$ of the prefix is relatively
quasiconvex in the terminal vertex group by
Section~\ref{localfinite}. Its
nontrivial intersections with conjugates of peripherals have
finitely many $S$-classes by \cite[Theorem 9.1]{Hruska}, and are
cyclic since $S$ is free. In both cases take the unique maximal
cyclic overgroup in $A$ of the group containing $c$ so obtained.
It is $A\cap D$, since $C_G(c)=D$. This proves \eqref{F}.

We next prove a uniform bound which will be used twice,
first to establish relative hyperbolicity of $G$ and then to
prove relative quasiconvexity of $H$. We do not use the
conclusion of Theorem~\ref{comb}.

We claim that there is an integer $L\ge N$ such that the pointwise
stabilizer of every segment of length at least $L$ is trivial or
is cyclic and contained in a maximal abelian subgroup $D$ containing
$\Z^2$. Suppose $1\ne c$ fixes a segment and belongs to no such $D$.
Then $c$ is loxodromic at every vertex of the segment for the
original vertex structure. The consecutive subsegments of length
$N$, ordered in the direction of traversal, belong to a fixed
finite list of orbits by Lemma~\ref{transverse}(2). Denote its
cardinality by $b_N$.

If two of them are in the same orbit, choose $g$ taking the first
to the second in order. Both $c$ and $gcg^{-1}$ lie in the cyclic
stabilizer of the second, so $g$ commensurates $\langle c\rangle$
and hence centralizes $c$. Let $p$ be the midpoint of the first
edge of the first subsegment. The translates of $[p,gp]$ by powers
of $g$ concatenate without backtracking, since the directions at
$p$ and $gp$ agree under $g$. Thus $g$ acts by a nontrivial
translation, whereas $c$ is elliptic. It follows that
$\langle g,c\rangle\cong\Z^2$, a contradiction. Thus we can take
$L=N+b_N$. Apply the argument to a generator of any nontrivial
stabilizer of a segment of length at least $L$.

We now prove that $G$ is toral relatively hyperbolic.
Use \eqref{F} to enlarge the vertex peripherals as in
Section~\ref{localfinite} and construct $X$ as in
Section~\ref{hallways}. Fix $m$ with $2m+1\ge L$ and fix $\rho$.
For every such $m$ and every $\rho$ there is a bound $B(m,\rho)$
for the girths of essential $\rho$-thin hallways on $[-m,m]$. Otherwise the argument through \eqref{rows} in
Section~\ref{largegirth} gives elements $d_0\in A$ of unbounded
electric length fixing a \emph{single} segment of $2m+1$ edges
with middle edge $e$. Indeed the two sequences of matching
increments in the ordinary word metric take only finitely many
values for fixed $m,\rho$. After passing to a subsequence and
translating the middle edge to $e$, the edges of the whole segment
are fixed. For a fixed reference member of the subsequence, the
elements $d_j=w_j(w_j^*)^{-1}$ satisfy $d_j=a_jd_{j+1}a_j^{-1}$.
It follows that $d_0$ fixes the segment and
$|d_0|_{\el}=L_0+O(1)$. No cyclic reduction or estimate
from Theorem~\ref{area} is involved. By the claim its nontrivial stabilizer lies
in a fixed $A\cap D$. Write $A\cap D=hCh^{-1}$ with $h\in A$
and $C$ one of the chosen edge peripherals. Every element of this
subgroup has electric length at most $2|h|_{\el}+1$, a contradiction.

In particular the section flaring condition holds. Choose $r\ge2$
with $2r-1\ge L$. For any fixed $\kappa$, the crossings of a pair
of $\kappa$-quasi-isometric sections over $[-r,r]$ give rows on
$[-r,r-2]$ of bounded thinness, as in Section~\ref{finegraph}.
For $\rho_\kappa$ as in Section~\ref{finegraph} the middle row
has length $E_{-1}\le B(r-1,\rho_\kappa)$. Hence the distance
of the two sections in the central vertex graph satisfies
\[
 V_0\le C_{\rm inc}B(r-1,\rho_\kappa)+b_\kappa .
\]
Taking the threshold strictly above this bound verifies \cite[Definition 2.58]{KS} with factor two. Hence
$X$ is hyperbolic by \cite[Corollary 2.63(3)]{KS}.

For distinct $D_1,D_2$ the intersections $T_{D_1}\cap T_{D_2}$
have uniformly bounded diameter. Indeed the elliptic subtrees
$T_D$ have uniformly bounded diameter by \eqref{F} and
Section~\ref{inputs}. If both groups are transverse and the
intersection contains a segment of length $L$, then for each $i$
the stabilizers in $D_i$ of the edges of this segment are nontrivial
subgroups of its cyclic translation kernel. The intersection of
these finitely many subgroups contains an element $c_i\ne1$.
Now $c_1,c_2$ lie in the
same cyclic segment stabilizer. Hence
$D_1=C_G(c_1)=C_G(c_2)=D_2$, a contradiction.

The quadrilateral argument in Section~\ref{finegraph} shows that
unbounded projections between distinct cone trees would give
arbitrarily long common segments of the corresponding subtrees of
$T$. Thus the projections are uniformly bounded. Collapsing the
cone trees, lifting circuits and applying the detour argument of
that section gives a fine hyperbolic graph with infinite vertex
stabilizers precisely the groups $D$. This proves toral relative
hyperbolicity of $G$ directly.

To prove the assertion about $H$ we construct a retraction onto the graph corresponding to $H$.
For a vertex or an edge $a$ of $T$ let $X_a$ be its coned graph.
For each oriented edge $f$ from $u$ to $v$, write
\[
 i_{f,u}\colon V(X_f)\to V(X_u),\qquad
 i_{f,v}\colon V(X_f)\to V(X_v)
\]
for its incidences. Choose a map $\rho_f\colon V(X_u)\to V(X_f)$
such that for every $x\in V(X_u)$ the vertex $i_{f,u}(\rho_f(x))$
is nearest to $x$ in $i_{f,u}(V(X_f))$. Such a choice is possible
since distances belong to $\tfrac12\N_0$. Put
\[
 p_f=i_{f,v}\circ\rho_f\colon V(X_u)\longrightarrow V(X_v).
\]
The incidence images are uniformly quasiconvex by the
quasi-isometric embedding property. Nearest point projections
to these sets are uniformly coarsely Lipschitz by thin
quadrilaterals. Thus the same is true of the maps $p_f$.
Injectivity of the incidences gives
$p_f(i_{f,u}(a))=i_{f,v}(a)$ for every $a\in V(X_f)$,
including the cones.

Fix an odd integer $s\ge\max\{L,3\}$. If
$f_1,\ldots,f_s$ is a geodesic from $v_0$ to $v_s$ in $T$, put
\[
 p_{[v_0,v_s]}=p_{f_s}\circ\cdots\circ p_{f_1}
       \colon V(X_{v_0})\longrightarrow V(X_{v_s}).
\]
We claim that the diameters of the images of all these maps
are uniformly bounded. Suppose otherwise and choose a sequence
of such segments and pairs of inputs whose images have distance
tending to infinity. For one input $x_0$, put
$a_j=\rho_{f_j}(x_{j-1})$ and $x_j=p_{f_j}(x_{j-1})$,
$1\le j\le s$. For the other input use $a'_j,x'_j$.
Join $a_j$ to $a'_j$ by a geodesic in $X_{f_j}$, called row $j$.
The length of the last row tends to infinity.

Consider two successive rows in the common vertex graph.
Their images are uniform quasi-geodesics. At either end, let $x$
be the endpoint of the earlier image and $p$ the corresponding
endpoint of the later one. For every vertex $z$ of the later row
in vertex coordinates,
\[
                         d(x,p)\le d(x,z).
\]
Here $d$ is the distance in the common coned graph, and $z$ is
the image of an edge-graph vertex. By hyperbolicity, every such $z$
is within a fixed distance $b$ of the earlier image or one of the
two geodesics joining corresponding endpoints. We may enlarge $b$
to use vertices of the earlier image. If $d(z,[x,p])\le b$, then
\[
 d(x,z)+d(z,p)\le d(x,p)+2b,\qquad d(z,p)\le 2b.
\]
Thus a vertex whose distances from both endpoints tend to infinity
must be within $b$ of the earlier image. Moreover
$d(z,p)\le 2d(z,x)$, so the matching vertex is also arbitrarily
far from the two ends. These assertions pass to the edge graphs
by the uniform quasi-isometry inequalities.

For completeness, let $z,z'$ be images of vertices of the
later row, and let $y,y'$ be images of matching vertices of
the earlier row, at distance at most $b$ from $z,z'$ respectively.
For the corresponding endpoints $x,p$ we have
\[
 d(y,x)\ge \tfrac12 d(z,p)-b,\qquad
 d(y,y')\ge d(z,z')-2b .
\]
The first inequality applies at either end. The incidence
inequalities therefore give uniform lower bounds in the earlier
edge graph of the form $a^{-1}t-c$, $a\ge1$, $c\ge0$, for each
of the two endpoint distances and the mutual distance $t$ in
the later edge graph.

Choose two vertices at one third and two thirds of the last
row, up to an error of one edge. All these distances tend to
infinity. Iterating the inequalities at most $s-1$ times shows
that both vertices can be matched all the way back to the first
row and that the mutual distance tends to infinity in every row.
Keep the order of the two chosen vertices under matching, and
orient the intervening geodesic in each row accordingly. These
subsegments give essential $b$-thin hallways with $s$ rows and
unbounded middle length, contrary to $B((s-1)/2,b)$. This proves
the uniform diameter bound.

Take the vertex $o=H$ as root. Using the same composition for
paths of any length, define
\[
 R\colon V(X)\longrightarrow V(X_o),\qquad
 R|_{V(X_v)}=p_{[v,o]},\qquad p_{[o,o]}=\mathrm{id}_{V(X_o)}.
\]
On the vertex set of every vertex graph $R$ is coarsely Lipschitz
with the same constants. For paths shorter than $s$ this follows by composition.
For paths of length at least $s$ the last $s$ projections have
uniformly bounded image. The two endpoints of every crossing have
equal images under $R$. Indeed, orient $f$ from $u$ to $v$
towards $o$. For $a\in V(X_f)$ we have
\[
 R(i_{f,u}(a))=p_{[v,o]}(p_f(i_{f,u}(a)))
              =p_{[v,o]}(i_{f,v}(a))=R(i_{f,v}(a)).
\]

Let $q\colon X\to Y$ be the collapse of the cone trees of
Section~\ref{finegraph}. Each such tree meets $X_o$ in at most
one vertex, so $q|_{X_o}\colon X_o\to Y$ identifies $X_o$ with
a subgraph of $Y$. Here the total graph has only vertex graphs
and crossings, so the displayed formula for $R$ covers all vertices. Every edge of a cone tree is a crossing, so $R$ is constant on
every cone tree.
It therefore induces a retraction
\[
 \overline R\colon V(Y)\longrightarrow V(X_o),\qquad
                      \overline R(q(x))=R(x).
\]
The images of the endpoints of each edge of $Y$ are at uniformly
bounded distance. Summing along paths and using the positive lower
bound on edge lengths gives a quasi-isometric embedding of $X_o$
in $Y$. The subgraph $X_o$ is connected, $H$-invariant and has
finitely many $H$-orbits of edges. Giving each edge length one changes both path
metrics by a factor of at most two. By the fine graph criterion
\cite[Definition 1.3 and Theorem 1.7]{MPW}, $H$ is relatively
quasiconvex in $G$. Every subgroup of a finitely generated free
abelian group is finitely generated and undistorted. Apply
\cite[Theorem 10.5]{Hruska} to the intersections of $H$ with
conjugates of the peripherals of $G$ to obtain the undistortion
of $H$.
\end{proof}

\section{Undistortion of Magnus subgroups}\label{transfersec}

Suppose that the base group of a Magnus HNN splitting is
undistorted in the ambient group. We show in Proposition~\ref{pass}
how to deduce undistortion of an arbitrary Magnus subgroup from
the corresponding assertion for the base group.
We adapt the argument of \cite[Section 5.4]{OL}. In a peripheral
coset two quasi-geodesics with the same endpoints may be arbitrarily
far apart. We shall use the following additive estimate in the
ordinary word metric.

\begin{lemma}\label{rough}
Let $Q$ be a toral relatively hyperbolic group. There is a finite
symmetric generating set $X$ of $Q$ with the following property.
Let $F\le Q$ be a finitely generated undistorted free subgroup
acting freely and cocompactly on a simplicial tree $R$. Let
$\eta\colon V(R)\to Q$ be an $F$-equivariant map, where $F$ acts
on $Q$ by left multiplication. Let $d_X$ be the word metric of $X$
on $Q$. Define a pseudometric $d\colon V(R)^2\to\Z_{\ge0}$ by
$d(x,y)=d_X(\eta(x),\eta(y))$.
There is a constant $C$ such that for any vertices $x,y$ of $R$
and any vertex $z$ on the segment $[x,y]_R$,
\begin{equation}\label{add}
                d(x,z)+d(z,y)\le d(x,y)+C .
\end{equation}
For finitely many such trees with given maps one can take the same
$C$ for all of them and all their left translates.
\end{lemma}

\begin{proof}
If $Q=1$ the assertion is immediate. Assume that $Q\ne1$.
Let $Q_1,\ldots,Q_s$ represent the conjugacy classes of peripheral
subgroups of $Q$. Suppose first that $Q$ is nonabelian. Choose $X$
by the generating set lemma of Antol\'in and Ciobanu
\cite[Lemma 5.3]{AC}. Write $|g|_X=d_X(1,g)$. For $a\in Q_h$
we have $|a|_X=|a|_{X\cap Q_h}$. Moreover, replacing each maximal
subword on $X\cap Q_h$ of a geodesic word by its value in $Q_h$,
for all $h$, gives a uniform quasi-geodesic without vertex
backtracking in the Cayley graph of $Q$ for
$X\cup\bigcup_{h=1}^s(Q_h\setminus\{1\})$. Here absence of vertex
backtracking means that no subpath of length greater than one
has both endpoints in the same left coset of a $Q_h$.
Indeed, a geodesic word admits no parabolic shortening and contains
no nongeodesic subword. When $s=0$ we keep the original word.

Consider an $X$-geodesic with endpoints in $F$. The successive
vertices $p_0,\ldots,p_l$ retained after these replacements are
within bounded $d_X$-distance of $F$. To see this, compare the
resulting path with a relative geodesic having the same endpoints.
The vertices of the latter are within bounded $d_X$-distance of $F$
by \cite[Theorem 1.5 and Definition 6.10]{Hruska}. Both paths
are without backtracking and all their peripheral components
are single edges. The assertion follows by bounded coset penetration
\cite[Definition 2.7 and Theorem 2.8(1)]{AC}.

If $Q$ is abelian, take any finite symmetric generating set $X$.
For this argument alone take $s=1$, $Q_1=Q$ and retain just the two
endpoints of the geodesic. The two properties just obtained,
the equality of word lengths on $Q_1$ and the bound on the distance
of the retained vertices from $F$, then hold trivially.

For each $h$ identify $Q_h$ with an integer lattice. The norm
on its real span whose unit ball is the convex hull of $X\cap Q_h$
differs from $|\cdot|_X$ on the lattice by a bounded amount.
Indeed, express a lattice vector as a nonnegative real combination
of the generators with the sum of the coefficients equal to its
norm. Round the coefficients down. The remainder belongs to a
bounded set of lattice vectors, hence has bounded word length.
The reverse inequality follows from the triangle inequality for
the norm. Thus for $a\in Q_h$ and integers $j,n$ with $j$ between
$0$ and $n$, in either order,
\begin{equation}\label{abel}
              |a^j|_X+|a^{n-j}|_X\le |a^n|_X+O(1).
\end{equation}
The bound is uniform since there are only finitely many $Q_h$.

Fix a vertex $o$ of $R$. We may suppose that $\eta(fo)=f$ for
$f\in F$, since this change moves the coordinates on $Fo$ by
the constant $|\eta(o)|_X$. By cocompactness every vertex is
within bounded distance of $Fo$, and the images of the endpoints
of an edge are at uniformly bounded distance. Moving $x,y$ to
$Fo$ changes the segment by bounded Hausdorff distance. Thus it
suffices to prove \eqref{add} for $x,y\in Fo$. We may assume
$x\ne y$, which also disposes of the case $F=1$.

Apply the preceding construction to a geodesic from $\eta(x)$
to $\eta(y)$. Choose $f_i\in F$ within the above bound of $p_i$,
taking $f_0=p_0$ and $f_l=p_l$. The union of the segments
$[f_i o,f_{i+1}o]_R$ contains $[x,y]_R$. Fix one containing $z$.
If $d_X(p_i,p_{i+1})$ is bounded, then $f_i^{-1}f_{i+1}$ ranges
over a finite set. Hence the chosen segment has bounded length
and $\eta(z)$ is within bounded distance of $p_i$. This proves
\eqref{add} in this case since $p_i$ lies on the original geodesic.

It remains to consider a step in a peripheral coset. Write
$p_i=f_i u$, $p_{i+1}=f_{i+1}v$, where $u,v$ have bounded word
length and $p_i^{-1}p_{i+1}\in Q_h$. Choose one representative
$w$ in each nonempty set $F\cap uQ_hv^{-1}$. Then
\[
 f_i^{-1}f_{i+1}\in F\cap uQ_hv^{-1}
                     =(F\cap uQ_hu^{-1})w .
\]
There are only finitely many choices of $u,v,h$, hence of $w$.
The subgroup $F\cap uQ_hu^{-1}$ is abelian and free, so it is
trivial or infinite cyclic. In the first case the step is bounded.
In the second, fix a generator $c$ and write
$f_{i+1}=f_i c^n w$. Join $o$ to $c^n o$ by successive translates
of $[o,co]_R$ or $[o,c^{-1}o]_R$ (no steps if $n=0$),
and then join $c^n o$ to $c^n w o$ by the translate of $[o,wo]_R$.
This path contains $[o,c^n w o]_R$. Since only finitely many
$c,w$ occur, $z$ is within bounded distance of $f_i c^j o$ for
some $j$ between $0$ and $n$.

Put $a=u^{-1}cu$ and $b=u^{-1}wv$. Both belong to $Q_h$ and
$|b|_X$ is bounded. Now $p_{i+1}=p_i a^n b$ and $\eta(z)$ is
within bounded distance of $p_i a^j=f_i c^j u$. By \eqref{abel},
\[
\begin{aligned}
 d_X(p_i,\eta(z))+d_X(\eta(z),p_{i+1})
 &\le |a^j|_X+|a^{n-j}b|_X+O(1)\\
 &\le |a^n b|_X+2|b|_X+O(1)
  =d_X(p_i,p_{i+1})+O(1).
\end{aligned}
\]
As $p_i,p_{i+1}$ occur in this order on the original geodesic,
this proves \eqref{add}. Left translation preserves $d_X$, and for
a finite family we take the largest of the constants.
\end{proof}

Let $X_0$ be obtained from a finite connected graph $\Sigma$
by attaching a disc along a nontrivial immersion
$\lambda\colon S^1\to\Sigma$. Let $C$ be a Magnus subgraph of
$\Sigma$ and $v$ a vertex of $C$. By the Freiheitssatz
\cite[Theorem 2.6]{OL}, the homomorphism
$\pi_1(C,v)\to\pi_1(X_0,v)$ induced by inclusion is injective.
This applies also when the omitted edge separates $\Sigma$.

Let $p\colon Y\to X_0$ be an infinite cyclic cover and let
$\tau\colon Y\to Y$ generate its group of deck transformations.
A \emph{tree domain} for $p$ is a connected subcomplex $Z$ of $Y$
whose translates cover $Y$, such that $Z\cap\tau Z$ is connected
and nonempty and, for every open cell $e$ of $Y$, the set
$\{i\in\Z:\tau^i e\subset Z\}$ is an interval of integers.
This is a $\Z$-domain in the terminology of \cite[Definition 4.1]{OL}.

When $Z$ has one face, the two overlaps $Z_-=Z\cap\tau^{-1}Z$
and $Z_+=Z\cap\tau Z$ are graphs. If both are Magnus subgraphs
of the $1$-skeleton of $Z$, we call the corresponding decomposition
of $\pi_1X_0$ a \emph{Magnus HNN splitting}. Its base group is
$\pi_1Z$. Choose a vertex $v$ of $Z_-$ and paths in $Z$ from
a fixed base point to $v$ and $\tau(v)$. The inclusions and these
paths identify $\pi_1(Z_-,v)$ and $\pi_1(Z_+,\tau(v))$ with subgroups
of $\pi_1Z$. The associated isomorphism is
\[
 (\tau|_{Z_-})_*\colon\pi_1(Z_-,v)\longrightarrow\pi_1(Z_+,\tau(v)),
 \qquad [\gamma]\longmapsto[\tau\circ\gamma],
\]
induced by $\tau|_{Z_-}\colon Z_-\to Z_+$.

\begin{prop}\label{pass}
Suppose $p\colon Y\to X_0$ has a finite tree domain $Z$ with one
face giving a Magnus HNN splitting with base group $H=\pi_1 Z$
and ambient group $G=\pi_1 X_0$. Suppose that $G$
is toral relatively hyperbolic, that $H$ is undistorted
in $G$, and that the fundamental groups of all connected Magnus
subgraphs of $Z$ are undistorted in $H$. Then the fundamental
group of every connected Magnus subgraph of $X_0$ is undistorted
and relatively quasiconvex in $G$.
\end{prop}

\begin{proof}
Fix a connected Magnus subgraph $C$ of $\Sigma$ and an edge $f$
traversed by $\lambda$ and omitted by $C$. The inverse image of
$C$ in $Z$ may be disconnected. We first enlarge the graph so
that for each of the two overlaps there is a connected Magnus
subgraph containing that overlap and all the lifted edges of $C$
in the new domain.

Choose a vertex $v_*$ of $C$ as basepoint and a spanning tree
$T_0$ of $\Sigma$. Number the lifts of $T_0$ by the integers so
that $\tau$ increases the number by one. The lift of a vertex $v$
in the $i$-th tree is denoted by $(v,i)$ and has height $i$.
For a fixed orientation of $f$, denote by $f_i$ the lift whose
initial vertex has height $i$. Let $m$ and $M$ be the least and
greatest indices of the lifts of $f$ traversed in either direction
by the attaching circuit of the face of $Z$. Remove from $Z$ just
the open edges $f_i$ with $i\notin[m,M]$, keeping all vertices.

Adjoin to $X_0$ a parallel copy of each edge of $T_0$ and a loop
at $v_*$. Call the resulting complex $X'$ and put
$G'=\pi_1(X',v_*)$. Collapsing $T_0$ gives
$G'=G*F(\mathcal Y)$, where $\mathcal Y$ consists of the new
edges with chosen orientations. Thus $G'$ is toral relatively
hyperbolic. Extend the cover to $p'\colon Y'\to X'$ by adding
a copy of the new tree at each height $i$ and a lift of the new
loop from $(v_*,i)$ to $(v_*,i+1)$. Denote the extended deck
transformation by $\tau'\colon Y'\to Y'$.

Choose a finite interval $\mathcal I$ of integers containing all
heights of vertices of $Z$ in its interior. Complete the trimmed subcomplex
to a subcomplex $Z'$ of $Y'$ by taking the new trees at every
height in $\mathcal I$ and all the new loop edges between consecutive
heights in $\mathcal I$.
For every cell the set of indices of its occurrences is still
an interval. The new edges connect $Z'$ and each of the overlaps
\[
 E_-=Z'\cap(\tau')^{-1}Z',\qquad E_+=Z'\cap\tau' Z'.
\]
In particular $Z'$ is a tree domain for $p'$. Both overlaps
are graphs since $Z'$ has just one face. The graph $E_-$
omits $f_M$ and $E_+$ omits $f_m$. Put
\[
 R_-=(Z')^{(1)}\setminus\mathring f_M,\qquad
 R_+=(Z')^{(1)}\setminus\mathring f_m .
\]
Then $E_-\subset R_-$ and $E_+\subset R_+$. These two connected
Magnus subgraphs $R_-$ and $R_+$ of $Z'$ coincide if $m=M$.
Both contain all the lifts in $Z'$ of individual edges of $C$.

The deck transformation restricts to an isomorphism $\tau'|_{E_-}\colon E_-\to E_+$.
Form $W$ from $Z'$ and $E_-\times[0,1]$ by the attaching maps
$\iota_-,\iota_+\colon E_-\to Z'$ given by
$\iota_-(x)=x$ and $\iota_+(x)=\tau'(x)$ at $0$ and $1$,
respectively. For a vertex $v$ of $E_-$ the homomorphisms
$(\iota_\pm)_*\colon\pi_1(E_-,v)\to\pi_1(Z',\iota_\pm(v))$
are injective by the Freiheitssatz applied to $R_\pm$.
The map $q\colon W\to X'$ given by $p'$ on $Z'$ and by
$q(x,t)=p'(x)$ on the cylinder is a homotopy equivalence
by \cite[Definition 4.1 and Proposition 4.3]{OL}. We use the HNN
splitting of $G'$ thus obtained. Call the edges of $Z'$ horizontal
and the edges $\{x\}\times[0,1]$ over vertices $x$ of $E_-$ vertical.

We next estimate the lengths of reduced paths in $R_-$ and $R_+$.
For a vertex $v$ of $\Sigma$ let $s_v$ be the path in $T_0$
from $v_*$ to $v$. Let $\operatorname{Path}(W)$ be the set of finite
edge paths of $W$, including constant paths at vertices. Define
$L\colon\operatorname{Path}(W)\to\N_0$ by letting $L(\alpha)$
be the number of edges of $\alpha$. Define
$\ell\colon\operatorname{Path}(W)\to G'$ by
\[
 \ell(\alpha)=[s_{q(x)}\,q(\alpha)\,s_{q(y)}^{-1}]
 \quad\text{if $\alpha$ goes from $x$ to $y$.}
\]
Labels multiply under concatenation. Vertical edges have label $1$,
and a path in $E_-$ and its image under $\tau'$ have the same
label.

Fix a finite symmetric generating set $S$ of $G$ and give $G'$
the word metric for $S'=S\cup\mathcal Y\cup\mathcal Y^{-1}$.
We claim that for some $K$ and every reduced path $\alpha$ in
either $R_-$ or $R_+$,
\[
 L(\alpha)\le K\bigl(|\ell(\alpha)|_{S'}+1\bigr).
\]
Indeed, in either graph the connected components formed by the
old edges and their endpoints are Magnus subgraphs of $Z$. The
group of each such component embeds in $G$ and is undistorted
there by the two undistortion hypotheses. Thus for a reduced
old path $\rho$ in a component we have
$L(\rho)\le K_0(|\ell(\rho)|_S+1)$ with a uniform $K_0$.
To see this, fix paths in the component from a basepoint to all
its vertices and use them to close $\rho$ to a loop. In the basis
given by a spanning tree of the component each letter is represented
by a loop of bounded length. Undistortion bounds the number of
letters in the reduced word of the loop, and tightening after
removing the closing paths recovers $\rho$.

Write $\alpha$ as a product of old paths separated by single
new edges. If two successive new letters are inverses and the
intervening old path has label $1$, its endpoints project to the
same vertex of $\Sigma$ and have the same height, since the projected
loop is null-homotopic in $X_0$. Thus the old path is a loop.
By injectivity it is empty, and the two new edges cancel in $\alpha$,
a contradiction. Hence by the free product normal form
$|\ell(\alpha)|_{S'}$ is the number of new edges plus the sum
of the $S$-lengths of the intervening and end labels. Summing the
bounds on the old paths proves the claim.

Choose a vertex $z_*$ of $Z'$ over $v_*$. For $\epsilon\in\{-,+\}$
the restriction $q|_{R_\epsilon}\colon R_\epsilon\to X'$ induces a
homomorphism $(q|_{R_\epsilon})_*\colon\pi_1(R_\epsilon,z_*)\to G'$.
It is injective by the Freiheitssatz and the HNN splitting.
The claim shows that its image $F_\epsilon$ is undistorted
in $G'$. Let $\pi_\epsilon\colon T_\epsilon\to R_\epsilon$ be the
universal covering map, with a chosen lift of $z_*$ in the tree
$T_\epsilon$. Define
$\eta_\epsilon\colon V(T_\epsilon)\to G'$ by taking the label of
the projection of the path from that lift to the given vertex.
This map is equivariant for the deck action of $F_\epsilon$.

Apply Lemma~\ref{rough} to $Q=G'$ and these two trees. For the
generating set $X$ given by the lemma define
$\|\cdot\|\colon\operatorname{Path}(W)\to\N_0$ by
$\|\alpha\|=|\ell(\alpha)|_X$.
Increasing $K$ if necessary, we have
$L(\alpha)\le K(\|\alpha\|+1)$ for every reduced path in either
graph, since the two word metrics are bi-Lipschitz equivalent.
If $\rho\alpha$ is a reduced path in one of the two graphs, it
lifts to a segment of its covering tree. Applying \eqref{add} at
the common endpoint of the two lifted paths gives a constant $D$
such that
\[
                  \|\rho\|+\|\alpha\|\le\|\rho\alpha\|+D .
\]

We recall Britton's lemma in the form we need. A vertical edge
traversed from $E_-$ to $E_+$ has sign $+$ and the reverse
traversal has sign $-$. For a crossing of sign $\epsilon$ call
$E_{-\epsilon}$ the departure graph and $E_\epsilon$ the arrival
graph. A \emph{pinch} consists of two successive vertical crossings
of opposite signs with an intervening horizontal path homotopic
in $Z'$ relative to its endpoints to a path in the arrival graph
of the first crossing. Replace the intervening path by such a path
and move it across the cylinder. This removes the two crossings.
A null-homotopic edge loop with at least one vertical edge has a
pinch. Indeed, fix a vertex $u$ in $E_-$ and join it to each
vertex $x$ of $E_-$ by a path $a_x$ in $E_-$. The positive
vertical edge $v_x$ over $x$ is homotopic relative to its endpoints
to $a_x^{-1}v_u\tau'(a_x)$. Using these expressions and fixed
paths in $Z'$ from $z_*$ to $u$ and $\tau'(u)$ gives the ordinary
HNN word, for which Britton's lemma gives exactly the stated pinch.

Let $\gamma$ be a reduced loop in $C$ based at $v_*$. Represent
it by an edge loop in $W$ based at $z_*$, taking the edges of
$\gamma$ in order and inserting vertical edges between occurrences
of the same vertex as needed. This is possible since every edge
of $C$ has a lift in $Z'$ and the occurrences of each vertex form
an interval. Among such loops take one with the least number of
vertical edges and, subject to this, with the least sum over these
edges of the numbers of horizontal edges following them. Write it as
\[
             \alpha=\alpha_0 r_1\alpha_1\cdots r_l\alpha_l ,
\]
where $r_1,\ldots,r_l$ are the vertical edges. Each horizontal
piece $\alpha_i$ is reduced and belongs to both $R_-$ and $R_+$.
For $i\ge1$, if $\alpha_i$ is nonempty its first edge lies outside
the arrival graph of $r_i$. Otherwise one can move this edge across
the cylinder to precede $r_i$, decreasing the second minimum.

We claim that $\alpha$ has no pinch. If $r_i\alpha_i r_{i+1}$
were a pinch, choose a reduced path in the arrival graph $E_\epsilon$
of $r_i$ homotopic to $\alpha_i$ relative to its endpoints in $Z'$.
Both paths lie in $R_\epsilon$. By injectivity of its fundamental
group they are homotopic there and, being reduced, coincide.
For a nonempty $\alpha_i$ this contradicts the preceding paragraph.
If $\alpha_i$ is empty the crossings cancel, contrary to minimality.

We compare the length of $\alpha$ with the word length of the element it represents.
Put $n=|\ell(\alpha)|_X$. The isomorphism
$q_*\colon\pi_1(W,z_*)\to G'$ allows us to represent each generator
in $X$ by a fixed loop at $z_*$. Thus $\alpha$ is homotopic relative
to its basepoint to a loop of length $O(n)$ in $W$. Remove pinches
from this loop until none remains. This does not increase the sum
of the norms $\|\cdot\|$ of the horizontal pieces. Indeed, moving
an overlap path across the cylinder preserves its label, and joining
horizontal pieces can only decrease the sum of the norms. Write
the resulting loop as
\[
              \beta=\beta_0 t_1\beta_1\cdots t_k\beta_k ,
 \qquad k+\sum_{i=0}^k\|\beta_i\|=O(n),
\]
where the $t_i$ are vertical edges.

Apply Britton's lemma to $\beta^{-1}\alpha$. If at least one
crossing remains, then, since neither word has a pinch, the
only possible first pinch is at
$t_1^{-1}\beta_0^{-1}\alpha_0 r_1$. Thus $t_1$ and $r_1$ have
the same sign and $\beta_0^{-1}\alpha_0$ can be replaced by a
reduced path in their common departure graph. Moving it across
the cylinder gives a reduced path $\delta_1$ in their common
arrival graph, from the endpoint of $t_1$ to that of $r_1$.
At each subsequent pinch replace the intervening path
$\beta_i^{-1}\delta_i\alpha_i$ by a reduced path in the common
departure graph and denote its copy in the arrival graph by
$\delta_{i+1}$. Continuing, we get $k=l$,
since otherwise one word would have crossings left and no pinch
would be possible. Corresponding crossings have the same sign.
With $\delta_0$ and $\delta_{l+1}$ the constant paths at $z_*$,
we obtain
\[
        \ell(\delta_i)\ell(\alpha_i)
              =\ell(\beta_i)\ell(\delta_{i+1})
                 \qquad(0\le i\le l).
\]
For the last equality the remaining horizontal loop is trivial
in the vertex group. This also gives the equality when $l=0$.

For $i\ge1$ the path $\delta_i\alpha_i$ is reduced in the graph
$R_\epsilon$ corresponding to the sign $\epsilon$ of $r_i$.
Indeed, $\delta_i$ lies in $E_\epsilon$ and the first edge of
$\alpha_i$, if any, lies outside $E_\epsilon$. Consequently
\[
 \|\delta_i\|+\|\alpha_i\|
 \le \|\delta_i\alpha_i\|+D
 \le \|\beta_i\|+\|\delta_{i+1}\|+D .
\]
For $i=0$ the triangle inequality suffices. On summing, the
terms $\|\delta_i\|$ cancel and we get
\[
 \sum_{i=0}^l\|\alpha_i\|\le
 \sum_{i=0}^l\|\beta_i\|+D(l+1)=O(n+1).
\]
It follows that
$L(\gamma)=\sum_{i=0}^l L(\alpha_i)\le
K\sum_{i=0}^l(\|\alpha_i\|+1)=O(n+1)$.
Since $\ell(\alpha)=[\gamma]\in G$ and the inclusion $G\to G'$
is Lipschitz in the chosen word metrics, this proves undistortion
of $\pi_1(C,v_*)$ in $G$. Relative quasiconvexity follows from
\cite[Theorem 1.5]{Hruska}.
\end{proof}

\section{A bound for the image of a subgroup in \texorpdfstring{$\Z$}{Z}}\label{heightsec}
Let $G$ be a one-relator group. We are interested in epimorphisms
of $G$ onto $\Z$ for which the index of the image of a finitely
generated freely indecomposable noncyclic subgroup is bounded in
terms of its first Betti number, provided the image is nontrivial.
We give a sufficient condition on the epimorphism and use it
to prove stability of the corresponding HNN splitting.

Let $F$ be a free group of finite rank and let $1\ne w\in F$
be neither primitive nor a proper power. Put
$G=F/\langle\!\langle w\rangle\!\rangle$ and denote the canonical
epimorphism by $\pi\colon F\to G$. Suppose that an epimorphism
$\chi\colon F\to\Z$ satisfies $\chi(w)=0$ and
\begin{equation}\label{kill}
 \chi(K)=0\quad\text{for every rank-two }K\le F
 \text{ containing }w\text{ as a nonprimitive element}.
\end{equation}
Denote the induced epimorphism by $\bar\chi\colon G\to\Z$,
where $\bar\chi(\pi(u))=\chi(u)$ for every $u\in F$.

Such a character exists if $\rk F\ge3$. Indeed, if there are
subgroups $K$ as in \eqref{kill}, they are all contained in a
single subgroup of rank two by \cite[Lemma 6.4 and Proposition
6.19]{LW}. Let $K_0$ be this subgroup, and put $K_0=\langle w\rangle$
if there are no such $K$. The image of $K_0$ under the abelianization
map $F\to F/[F,F]$ has rank at most two. Hence there is an
epimorphism $F/[F,F]\to\Z$ vanishing on this image. Its composition
with the abelianization map has the required properties.

We shall bound the index of $\bar\chi(J)$ in $\Z$ for certain subgroups
$J$ of $G$. In Corollary~\ref{forced} we use this bound to prove
stability of the HNN splitting associated with $\bar\chi$.
For a group or a complex $L$, let $b_i(L)=\dim_{\mathbb Q}H_i(L;\mathbb Q)$.

\begin{thm}\label{height}
There is a constant $C=C(F,w,\chi)$ such that for every finitely
generated noncyclic freely indecomposable subgroup $J\le G$ with
$\bar\chi(J)=d\Z$, $d>0$, we have
\[
                         d\le C\bigl(b_1(J)-1\bigr).
\]
\end{thm}

\begin{proof}
Fix a basis of $F$ and replace $w$ by a cyclically reduced conjugate.
This does not affect \eqref{kill}, since we conjugate the subgroups
$K$ by the same element. Let $X$ be the corresponding presentation
complex of $G$. Its $1$-skeleton is the rose on the chosen basis.

For a finite $2$-complex $Y$ denote its $1$-skeleton by $G_Y$, the
disjoint union of its face boundary circles by $S_Y$, and the
attaching map by $\lambda_Y\colon S_Y\to G_Y$. We use complexes
with immersed attaching maps. A \emph{corner} at a vertex $v$ of
$G_Y$ is a vertex of $S_Y$ with image $v$ under $\lambda_Y$.
A morphism $f\colon Y\to Z$ is given by a combinatorial map
$f_G\colon G_Y\to G_Z$ and a combinatorial map
$f_S\colon S_Y\to S_Z$ which restricts on each circle to a
covering of a circle and satisfies $\lambda_Z f_S=f_G\lambda_Y$. We use this notation for all
morphisms below.

Write $w=x_1\cdots x_\ell$ in basis letters and their inverses.
Number the vertices of $S_X$ from $0$ to $\ell-1$ in the order in
which $w$ is read. Define the height $h\colon V(S_X)\to\Z$ by
\[
         h(0)=0,\qquad h(j)=\chi(x_1\cdots x_j)
                         \quad(1\le j<\ell).
\]
Since $\chi(w)=0$, the increment on each oriented edge of $S_X$,
including the last, is the value of $\chi$ on its label.
For a morphism $f\colon Y\to X$ define the height of a corner by
\[
 V(S_Y)\longrightarrow\Z,\qquad c\longmapsto h(f_S(c)).
\]
Denote by $b(Y)$ the number of vertices of $G_Y$ at which two
corners have different heights. We suppress $f$ in this notation.
We estimate $b(Y)$ using the linear system of Louder and Wilton.

We express the number $b(Y)$ and the total curvature, defined below, as linear functions of the numbers of vertex pieces.
Recall that a face immersion for $f\colon Y\to X$ is a factorization
\[
                Y\xrightarrow{p}Z\xrightarrow{q}X
\]
with the following properties \cite[Definitions 2.12--2.20]{ULW}.
The map $p_S\colon S_Y\to S_Z$ is an isomorphism, in which
case $p$ is called a \emph{face-equivalence}. We require $q$
to be a \emph{branched immersion}, that is, $q_G\colon G_Z\to G_X$
is an immersion and the map
\[
    S_Z\longrightarrow G_Z\times_{G_X}S_X,\qquad
    c\longmapsto(\lambda_Z(c),q_S(c))
\]
is injective. The fiber product is taken with respect to $q_G$
and $\lambda_X$. If $C_1,\ldots,C_r$ are the components of $S_Y$,
orient them so that each covering $f_S|_{C_i}\colon C_i\to S_X$
has positive degree $n_i$. A branched immersion is an immersion
if every face degree is one.

We use visibly irreducible complexes $Y$ in the sense of
\cite[Definition 3.1]{ULW}. In terms of vertex links, every vertex of
$G_Y$ has valence at least two, no edge is traversed just once by
the attaching maps, and each link is connected and has no cut vertex.
Here the vertices of the link are the incident directions and its
edges are the corners joining them. An unused edge would give an
isolated vertex of a link. Consequently every edge is traversed
at least twice and every component of $Y$ contains a face.

For a vertex $y$ of $G_Y$ denote by $\operatorname{St}(y)$
its star, consisting of $y$ and the incident half-edges.
Let $\operatorname{Cor}(y)=\lambda_Y^{-1}(y)$ be its set of corners. Use the same notation in $Z$
and $X$. A vertex piece at $z\in V(G_Z)$ consists of its star,
the stars of all $y\in V(G_Y)$ with $p_G(y)=z$, and the maps
\[
 p_G|_{\operatorname{St}(y)}\colon\operatorname{St}(y)\to\operatorname{St}(z),
 \qquad
 q_G|_{\operatorname{St}(z)}\colon\operatorname{St}(z)\to\operatorname{St}(q_G(z))
\]
together with the restrictions of $p_S$ and $q_S$ to the corners,
\[
 \operatorname{Cor}(y)\xrightarrow{p_S}\operatorname{Cor}(z)
 \xrightarrow{q_S}\operatorname{Cor}(q_G(z)).
\]
Let $\mathcal V$ be the finite set of isomorphism
types of vertex pieces over $X$. Write $v(Y)\in\mathbb R^{\mathcal V}$
for the vector counting the pieces of each type in the given
factorization. By \cite[Definitions 4.1 and 4.4, Lemma 4.2 and
Proposition 4.7]{ULW}, these vectors are precisely the integral
points of a rational polyhedral cone
$\mathcal C\subseteq\mathbb R_{\ge0}^{\mathcal V}$ defined by the
equations for gluing matching edge pieces. The realizing complex
may be disconnected.

Write $\chi_{\rm top}$ for Euler characteristic. By
\cite[Lemmas 4.9 and 4.11]{ULW}, the total curvature
\[
                \tau(Y)=\chi_{\rm top}(G_Y)+\sum_{i=1}^r n_i
\]
is the value at $v(Y)$ of a linear form
$\tau\colon\mathbb R^{\mathcal V}\to\mathbb R$.
Likewise $b(Y)$ is the value of a linear form
$b\colon\mathbb R^{\mathcal V}\to\mathbb R$. Indeed, the coefficient
of a piece is the number of preimage stars in it whose centers
have corners of different heights. The map to $S_X$ is part of
the data of the piece, and gluing half-edges does not identify
centers. In particular $b$ is nonnegative on $\mathcal C$.

We prove that $\tau(Y)\le0$ and that equality implies $b(Y)=0$.
Both quantities are additive over components, so we may assume
that $Y$ is connected. Fold the map $f_G\colon G_Y\to G_X$ to
obtain the folded representative of $f$,
\[
                    Y\xrightarrow{\rho}\bar Y
                     \xrightarrow{\eta}X .
\]
By \cite[Definitions 2.17--2.20 and Lemma 2.21]{ULW}, the existence
of the face immersion above implies that
$\rho_S\colon S_Y\to S_{\bar Y}$ is an isomorphism and
$\eta\colon\bar Y\to X$ is a branched immersion.
The folds induce an epimorphism
$(\rho_G)_*\colon\pi_1 G_Y\to\pi_1 G_{\bar Y}$.
Every edge of the folded graph is still traversed at least twice.
Indeed the folds map every old edge to an edge, and distinct
occurrences of that edge on the face circles remain distinct
because $\rho_S$ is an isomorphism. No cancellation is possible
on a face boundary, since its image in $G_X$ is immersed.
Thus there is no free face, and every edge of the folded graph
lies on an immersed circuit. The branched $w$-cycles theorem
\cite[Theorem 3.19]{ULW} now gives
\[
                       \tau(Y)\le\tau(\bar Y)\le0.
\]

Suppose $\tau(Y)=0$. The two graphs have equal rank, so the
folds give a homotopy equivalence. Let $o_i$ be a vertex of $C_i$
over position $0$ of $S_X$, and put
$z_i=\lambda_{\bar Y}(\rho_S(o_i))$.
Use the monomorphism
$(\eta_G)_*\colon\pi_1(G_{\bar Y},z_1)\to\pi_1 G_X=F$
to identify its domain with a subgroup $U\le F$. We have
$\rk U=1+\sum_i n_i\ge2$. For each $i$ choose a path in $G_{\bar Y}$
from $z_1$ to $z_i$ and let $g_i\in F$ be the label of its image in
$G_X$, taking $g_1=1$. The attaching classes in $U$ are represented by
\[
                       v_i=g_iw^{n_i}g_i^{-1}.
\]
By \cite[Proposition 3.8]{ULW} there is no nontrivial free splitting
of $U$ in which each $v_i$ is conjugate into a factor. Indeed,
the same holds in $\pi_1 G_Y$ by visible irreducibility, and the
graph homotopy equivalence preserves the attaching classes.

The cyclic subgroups $\langle v_i\rangle$ form a malnormal family
in $U$. To see this, identify $G_{\bar Y}$ with the core of the
covering graph of $G_X$ corresponding to $U$. The circles of
$S_{\bar Y}$ give distinct circle components of
$G_{\bar Y}\times_{G_X}S_X$, since $\eta$ is a branched immersion.
Every closed reduced lift of a power of $w$ in the covering graph
lies in the core. Thus the orbits of $Ug_i$ under right multiplication
by $w$ are distinct and have lengths $n_i$. Equivalently, the
double cosets $Ug_i\langle w\rangle$ are distinct and
\[
           U\cap g_i\langle w\rangle g_i^{-1}=\langle v_i\rangle.
\]
As $w$ is not a proper power, $\langle w\rangle$ is malnormal in $F$.
Hence if $u\in U$ and
$\langle v_i\rangle\cap u\langle v_j\rangle u^{-1}\ne1$, then
$g_i^{-1}ug_j\in\langle w\rangle$. It follows that $i=j$ and
$u\in\langle v_i\rangle$, as claimed.

The family is dependent in the sense of \cite[Definition 1.14]{LW},
since a splitting $U=U_0*\langle v_i\rangle$ with every other $v_j$
conjugate into $U_0$ would contradict the preceding free splitting
criterion. To apply the dependence theorem, form the group
\[
 D=\langle U,s,t_2,\ldots,t_r\mid
       v_1=s^{n_1},\quad v_i=t_i s^{n_i}t_i^{-1}\ (2\le i\le r)\rangle.
\]
This is the fundamental group of the graph of groups with vertices
$U,\langle s\rangle$ and $r$ cyclic edges, with the first edge in the
maximal tree. Put $F'=\langle U,w,g_2,\ldots,g_r\rangle\le F$.
The epimorphism $D\to F'$ given by $u\mapsto u$ for $u\in U$,
$s\mapsto w$ and $t_i\mapsto g_i$ is injective on $U$.
By \cite[Theorem 1.16]{LW},
\[
          \rk F'-2+\sum_i n_i\le \rk U-1=\sum_i n_i .
\]
Since $F'$ contains the nonabelian group $U$, it has rank two.
If $w$ were primitive in $F'$, we could write $F'=\langle w\rangle*B$.
By the Kurosh subgroup theorem the intersections
$U\cap g_i\langle w\rangle g_i^{-1}$ would then occur, up to
conjugacy in $U$, as distinct factors in a free product decomposition
of $U$. This decomposition is nontrivial since $\rk U\ge2$ and
each indicated factor is cyclic. This contradicts the free splitting
criterion again. We conclude from \eqref{kill} that $\chi(F')=0$.

In particular $\chi$ vanishes both on $U$ and on every $g_i$.
Define $\bar h\colon V(G_{\bar Y})\to\Z$ by taking $\bar h(z)$
to be the value of $\chi$ on the label of a path from $z_1$ to $z$.
This is independent of the path since $\chi(U)=0$. For a corner
at $z$ on the $i$th face over position
$j$ of $S_X$, take the path to $z_i$ chosen above and continue
around the face to the corner. Since $\chi(g_i)=\chi(w)=0$, we get
$\bar h(z)=h(j)$. Hence all corners at $z$ have the same height.
Pulling back by $\rho$ gives $b(Y)=0$.

We now obtain a bound for $b(Y)$ which is uniform in $Y$.
Choose integral generators of the finitely many extreme rays of
$\mathcal C$. Every such generator is realized by a face immersion.
Thus $\tau$ is nonpositive on the generators and $b$ vanishes on
those of curvature zero. Let $C_0$ be the maximum of $b/(-\tau)$
over the generators of negative curvature, or zero if there are
none. Since the cone lies in the nonnegative orthant, its extreme
rays generate it. By linearity,
\[
                          b(Y)\le C_0(-\tau(Y)).
\]

Put $R=\max h-\min h$. Let $\gamma$ be an oriented simple circuit
in $G_Y$ and let $u\in F$ be the label of $f_G(\gamma)$. On each
edge of $\gamma$ choose one occurrence on a face boundary. The
value of $\chi$ on the edge label is the height of the terminal
corner minus that of the initial corner in the direction of traversal.
On summing, the two contributions at each vertex cancel unless
the vertex is counted by $b(Y)$. Since $\gamma$ visits each of
its vertices only once, we obtain
\[
                    |\chi(u)|\le R b(Y)\le R C_0(-\tau(Y)).
\]

Recall the unfolding operation of \cite[Section 3.1]{ULW}.
It reverses an essential fold, which identifies two edges with
a common initial vertex and distinct terminal vertices, preserving
the face circles. In a sequence of such operations the resulting
map $p\colon Y\to Z$ to the initial complex induces an isomorphism
$p_S\colon S_Y\to S_Z$ and a homotopy equivalence
$p_G\colon G_Y\to G_Z$. Thus $p$ is a homotopy equivalence.
A finite complex $Z$ is \emph{irreducible} if it unfolds to a
visibly irreducible complex \cite[Definition 3.5]{ULW}.

We now apply \cite[Lemma 6.2]{ULW} to $J$. Up to conjugating
$J$, there are compact connected irreducible complexes $Y_i$,
immersions $f_i\colon Y_i\to X$ and $p_i\colon Y_i\to Y_{i+1}$
with $f_i=f_{i+1}p_i$, and epimorphisms
$(p_i)_*\colon\pi_1Y_i\to\pi_1Y_{i+1}$ whose direct limit is $J$.
Each $(f_i)_*\colon\pi_1Y_i\to G$ has image $J$.
Rational abelianization commutes with direct limits. The dimensions
$b_1(Y_i)$ are finite and nonincreasing, so they eventually equal
$b_1(J)$.

Fix such an $i$ and choose an unfolding $p\colon Y\to Y_i$
with $Y$ visibly irreducible. The factorization $Y\xrightarrow{p}Y_i
\xrightarrow{f_i}X$ is a face immersion with every face degree
equal to one. Thus
\[
             -\tau(Y)=-\chi_{\rm top}(Y)
               = b_1(J)-1-b_2(Y)\le b_1(J)-1 .
\]
The induced homomorphism $(f_i p)_*\colon\pi_1Y\to G$ has image
$J$. The inclusion $G_Y\hookrightarrow Y$ induces an epimorphism
$\pi_1G_Y\to\pi_1Y$, and simple circuits generate $H_1(G_Y;\Z)$.
Consequently some simple circuit has label $u\in F$ with
$0\ne\chi(u)=\bar\chi(\pi(u))\in d\Z$. The preceding estimate gives
$d\le R C_0(b_1(J)-1)$, as required.
\end{proof}

\begin{cor}\label{forced}
Suppose $G$ has an HNN splitting as in the introduction satisfying
(i) and (ii). If the homomorphism $G\to\Z$ sending $H$ to $0$
and $t$ to $1$ agrees up to sign with the character $\bar\chi$ above,
then the splitting is stable.
\end{cor}

\begin{proof}
Replacing $\chi$ and $\bar\chi$ by their negatives if necessary,
assume $\bar\chi(t)=1$.
Call a segment of the Bass--Serre tree positive if the height
$G/H\to\Z$, $gH\mapsto\bar\chi(g)$, increases along it.
Suppose the splitting is not stable. By Lemma~\ref{lem:rank},
there are positive segments of arbitrary length with noncyclic
stabilizer. Fix $N\ge1$. The positive segments of length $N$
starting at $H$ with noncyclic stabilizer form at most $\rr(A)$
orbits under $H$. Indeed, $H$ acts transitively on the possible
first edges, and after fixing this edge we apply the rank bound
of the same lemma. Write $g_1H,\ldots,g_sH$ for the terminal
vertices of a set of representatives. Put
$J_N=\langle H,g_1,\ldots,g_s\rangle$. Since $\bar\chi(g_i)=N$,
\[
          \rk J_N\le \rk H+\rr(A),\qquad \bar\chi(J_N)=N\Z .
\]

For each $k\ge1$ take a positive segment of length $kN$ starting
at $H$ with noncyclic stabilizer. Divide it into $k$ pieces of
length $N$. Each piece has noncyclic stabilizer. If its initial
vertex is $uH$ with $u\in J_N$, translation by $u^{-1}$ shows
that its terminal vertex is $uhg_iH$ for some $h\in H$ and some
$i$. Thus the last vertex is $u_kH$ for some $u_k\in J_N$.
The stabilizer of the segment fixes both endpoints, whence
\[
       \bar\chi(u_k)=kN,\qquad H\cap u_k H u_k^{-1}\ne1 .
\]

Now choose $N>C(\rk H+\rr(A))$, where $C$ is the constant of
Theorem~\ref{height}. For every noncyclic freely indecomposable
Grushko factor $L$ of $J_N$ we have $\bar\chi(L)=0$. Otherwise
the positive generator of $\bar\chi(L)$ would be at least $N$,
whereas the theorem bounds it by $C(b_1(L)-1)$ and
$b_1(L)\le\rk L\le\rk J_N$. Changing the basis of the free part
of the Grushko decomposition, we obtain
\[
            J_N=K*\langle s_0\rangle,\qquad
            \bar\chi(K)=0,\qquad \bar\chi(s_0)=N .
\]
Let $V$ be the kernel of $\bar\chi|_{J_N}\colon J_N\to\Z$.
By the normal form theorem for free products,
\[
                  V=\mathop{*}_{j\in\Z}s_0^jK s_0^{-j}.
\]
Since $H\le V$ is finitely generated, there is a finite interval
$I_0\subset\Z$ such that $H$ lies in the free product $V_0$
of the factors indexed by $I_0$. Let $r\colon V\to V_0$ be the
retraction killing all the other factors. For large $k$ the
intervals $I_0$ and $I_0+k$ are disjoint, so
$r(s_0^k Hs_0^{-k})=1$. Since $u_k s_0^{-k}\in V$, we also
have $r(u_kHu_k^{-1})=1$. But $r$ is the identity on $H$,
contrary to $H\cap u_kHu_k^{-1}\ne1$.
\end{proof}

\section{The exceptional intersection in rank two}\label{exc}
In this section we consider the Magnus decomposition of a
two-generator one-relator group. We verify condition \eqref{F}
when the intersection of the associated subgroups is larger
than the subgroup generated by their common generators.

Fix $k\ge1$. In $F=F(a_0,\ldots,a_k)$ put
\[
 M=F(a_1,\ldots,a_{k-1}),\qquad A=\langle M,a_0\rangle,\qquad
 B=\langle M,a_k\rangle,
\]
where $M=1$ if $k=1$. Let $R$ be a cyclically reduced word in $F$
involving $a_0$ and $a_k$. Let $\pi\colon F\to H$ be the natural
epimorphism onto $H=F/\langle\!\langle R\rangle\!\rangle$.
By the Freiheitssatz, $\pi$ embeds $A$ and $B$ in $H$. We use
the same notation for these subgroups and their images. In
particular, $M$ denotes the subgroup on the common letters.
Define $\sigma\colon A\to B$ by $\sigma(a_i)=a_{i+1}$, $0\le i<k$,
and put
\[
 G=\langle H,t\mid t^{-1}at=\sigma(a),\ a\in A\rangle.
\]
Thus $t^{-1}$ plays the role of the stable letter of Section~1.
We call the Bass--Serre tree $T$ of this splitting
the outer tree. We shall also use a splitting of $H$.

Suppose that $G$ is CSA, that $H$ is toral relatively hyperbolic
and that $A,B$ are relatively quasiconvex in $H$. Conditions
(i), (ii) hold by \cite[Theorems 1 and 2]{Collins} and
\cite[Lemma 2.10]{OL}, as in Section~\ref{application}.

\begin{prop}\label{torus}
If the intersection of the two Magnus subgroups $A,B$ in $H$
is exceptional, that is, larger than $M$, then $G$ is toral
relatively hyperbolic.
\end{prop}

\begin{proof}
If $k=1$, then $M=1$ and some nonzero powers of $a_0,a_1$
coincide. The two generators commute by CSA, so $H$ is cyclic
by torsion-freeness. The abelian case following Theorem~\ref{comb}
applies. Assume $k\ge2$. We construct the path of groups of
Section~\ref{sec:C} for $H$ and show that every copy of $\Z^2$
in $H$ acts without a fixed vertex on its Bass--Serre tree.

Apply \cite[Theorem 3.9 and Corollary 3.13]{HL} to the partition
$\{a_0\},\{a_1,\ldots,a_{k-1}\},\{a_k\}$. There exist a word
$r\in F(a,c)$, elements $x\in A\setminus M$, $y\in B\setminus M$,
nonzero integers $m,n$ and, in the second case below, an element
$1\ne z\in M$, with the following properties. Put
$Q=\langle a,c\mid r=1\rangle$. The monomorphism
$\iota\colon F(a,c)\to F$ given by one of the rows of the table
takes $r$ to a conjugate of $R$ and induces a monomorphism
$\bar\iota\colon Q\to H$. The last column gives an equality in $Q$.
\[
\begin{array}{c|cc|c}
 &\iota(a)&\iota(c)&\text{equality in }Q\\ \hline
 \mathrm{I}&x&y&a^m=c^n\\
 \mathrm{II}&xy&z&ac^ma^{-1}=c^n
\end{array}
\]
In both cases $c$ has
infinite order, since its image under $\bar\iota$ is either
$y\ne1$ in the free subgroup $B$ or $z\ne1$ in $M$. In
case~$\mathrm{I}$ both
generators centralize $c^n\ne1$, so they commute by CSA. The
relation and torsion-freeness imply $Q\cong\Z$. In
case~$\mathrm{II}$ the element $a$ commensurates $\langle c\rangle$,
hence centralizes $c$. The group $Q$ is therefore a nontrivial torsion-free abelian
group on two generators. It follows that $Q\cong\Z$ or $Q\cong\Z^2$.

Suppose first that $Q$ is cyclic.
Choose a generator $w$ of $Q$ so that
\[
                a=w^u,\qquad c=w^{-q},\qquad
                q>0,\quad u\in\Z,\quad \gcd(u,q)=1 .
\]
We may replace $r=1$ by these two equations with the additional
generator $w$. Indeed the resulting group on $a,c,w$ is infinite
cyclic by elimination of $a,c$, and $w=a^i c^j$ whenever
$ui-qj=1$. Thus the two presentations define the same quotient
of $F(a,c)$. Identifying $a,c$ with their prescribed words and
then eliminating them gives the corresponding presentation of $H$.

Use $X,Y$ for the elements identified with $x,y$ in the middle
vertex group $K$ of the path $A,K,B$. In case~$\mathrm{I}$ we have
\[
                   K=M*\langle w\rangle,\qquad
                   X=w^u,\qquad Y=w^{-q},
\]
where $u\ne0$ since $x$ has infinite order. In case~$\mathrm{II}$
we have
\[
 C=M*_{\langle z\rangle=\langle w^{-q}\rangle}\langle w\rangle,
 \qquad K=C*\langle X\rangle=C*\langle Y\rangle,\qquad XY=w^u .
\]
The second free product description follows by eliminating $X$
instead of $Y$. It holds also for $u=0$, when $q=1$ and $Y=X^{-1}$.
We verify \eqref{middle} before identifying the fundamental
group of the path with $H$. In case~$\mathrm{I}$, the two
images are $M*\langle w^u\rangle$ and $M*\langle w^{-q}\rangle$.
As in Corollary~\ref{allslopes}, conjugacy of powers of mixed
cyclically reduced products is detected by cyclic permutation
of the syllables. The syllables already belong to the indicated
subgroup. For words in a single factor we use conjugacy in that
factor.

In case~$\mathrm{II}$ suppose that $g,h\in M$ are nontrivial
and that $g^i=d h^j d^{-1}$ in $C$, where $ij\ne0$. If $d\in M$
the two power classes in $M$ coincide. Otherwise the common
element fixes the path from $M$ to $dM$ in the amalgam tree.
The first and last edges show that $g^i$ and $h^j$ are each
conjugate in $M$ into $\langle z\rangle$. Thus $[g]_M=[z]_M=[h]_M$.
This proves injectivity of $\mathcal R(M)\to\mathcal R(C)$
without any assumption on roots of $z$. Apply the preceding
free product argument separately to $C*\langle X\rangle$ and
$C*\langle Y\rangle$. In either decomposition the subgroup
generated by $M$ and the displayed free generator is their free
product. This argument includes $u=0$.
Thus the maps
\[
  E_x=\langle M,x\rangle\longrightarrow K,\quad x\longmapsto X,
  \qquad
  E_y=\langle M,y\rangle\longrightarrow K,\quad y\longmapsto Y,
\]
which are the identity on $M$, are embeddings and satisfy
\eqref{middle}. Eliminating the auxiliary generators from
$A*_{E_x}K*_{E_y}B$ gives the defining presentation of $H$.

Suppose now that $Q\cong\Z^2$.
Only case~$\mathrm{II}$ occurs. The kernel of $F(a,c)\to Q$ is
the commutator subgroup, since the induced epimorphism
$\Z^2\to Q$ is an isomorphism. Thus $r$ and $[a,c]$ have the same
normal closure. Their substituted words have the same normal
closure in the ambient free group. The relation $[xy,z]=1$
is equivalent to $UV=1$, where
\[
                         U=x^{-1}zx,\qquad V=yz^{-1}y^{-1}.
\]
Malnormality of the free factor $M$ in $A$ and $B$ gives
$U\in A\setminus M$ and $V\in B\setminus M$. Put
$E_U=\langle M,U\rangle$, $E_V=\langle M,V\rangle$ and
$K=M*\langle s\rangle$. The maps $E_U\to K$, $E_V\to K$ which
fix $M$ pointwise and take $U$ to $s$ and $V$ to $s^{-1}$,
respectively, are isomorphisms by Lemma~\ref{strip}.
In particular both maps on power classes are bijections.
Elimination of $s$ gives $H=A*_{E_U}K*_{E_V}B$. In this case
we use Theorem~\ref{conjC} with $U,V$ in place of $x,y$.

Let $S$ be the Bass--Serre tree of the path just constructed.
Theorem~\ref{conjC} applies in all cases. We claim that no vertex
group of $S$ contains $\Z^2$. The groups $A,B$ are free. For $K$
only the amalgam $C$ above needs consideration, since a copy of
$\Z^2$ in a free product is conjugate into a factor.

If $q=1$ then $C=M$. Suppose $q>1$. If $z=v^d$ in $M$ with
$|d|>1$, the elements $v,w$ centralize $z$ and hence commute by
CSA in $G$. But $v\notin\langle z\rangle$ and
$w\notin\langle w^q\rangle$, so their commutator is a nontrivial
reduced word in the amalgam $C$. This proves that $\langle z\rangle$
is maximal cyclic and hence malnormal in $M$. A copy of $\Z^2$ in
$C$ could not fix a vertex of its amalgam tree. It would act by
translations on a line with nontrivial kernel. At an $M$-vertex
of that line the kernel would fix two distinct incident edges,
contrary to malnormality. This proves the claim.

We return to the action of $G$ on $T$.
For each transverse $D$ the argument following Lemma~\ref{embedC}
embeds $D\backslash T_D$ in a component of $\Gamma$ containing
a circuit. This component is finite by Theorem~\ref{conjC}.
Lemma~\ref{transverse} gives finitely many $G$-conjugacy classes
of such $D$. Thus these groups contribute only finitely many
$A$-classes to \eqref{F}, as in the proof of Theorem~\ref{allCSA}.

Let $D\in\D$ fix a vertex of $T$ and let $f$ be an edge of $T$
with $D\cap G_f\ne1$. Conjugating $D$ and translating $f$ by the
same element, we may assume $D\le H$. Write $f=gA$ and choose
\[
                         1\ne b\in D\cap gAg^{-1}.
\]
Since $b$ fixes the path from $H$ to $f$, it belongs to the
stabilizer of the first edge of this path, an $H$-conjugate of
$A$ or $B$. Hence $b$ fixes a vertex of the inner tree $S$.
Observe that $C_H(b)=C_G(b)=D$, since $1\ne b\in D\le H$.

No vertex stabilizer of $S$ contains $\Z^2$. Consequently a copy
of $\Z^2$ in $D$ contains an element acting as a nontrivial
translation on a line $\ell_D$ of $S$. The group $D$ centralizes
this element and acts on $\ell_D$ by translations. Orient the
line and let $\lambda_D\colon D\to\Z$ be signed translation
distance. Its kernel is cyclic since it is abelian and fixes
an edge of $S$. As $b$ fixes a vertex of $S$, it belongs to the
kernel and fixes every cell of $\ell_D$. If $d\in D$ has the least
positive translation distance, the graph $D\backslash\ell_D$ is
obtained by identifying the ends of one period $[v,dv]$ for a
vertex $v$ of $\ell_D$.

Let $\Lambda_{\rm int}$ be the subgraph of $\Lambda$ consisting
of the vertices and the internal edges in the proof of
Theorem~\ref{conjC}. A vertex or edge of $S$ is a coset $hJ$
of the corresponding vertex or edge group $J$ of the path of
groups. We distinguish the types even if two groups coincide.
Define a graph map
\[
 \psi_b\colon D\backslash\ell_D\longrightarrow\Lambda_{\rm int},
 \qquad D(hJ)\longmapsto [h^{-1}bh]_J .
\]
This is well defined since $D$ centralizes $b$, and a change of
representative of $hJ$ conjugates $h^{-1}bh$ in $J$. The two
inclusions of each edge group give the prescribed incidences.
If the labels of $h_1J,h_2J$ agree, some $j\in J$ gives
\[
  (h_2jh_1^{-1})b^m(h_2jh_1^{-1})^{-1}=b^n,\qquad mn\ne0 .
\]
Thus $h_2jh_1^{-1}\in C_H(b)=D$ by CSA. The cells have the same
$D$-orbit. This proves injectivity on both vertices and edges.

The image is therefore an internal circuit. By the last observation
in the proof of Theorem~\ref{conjC}, every such circuit passes
through the same two vertices of degree three, one on each
outside part of $\Lambda$. Thus for \emph{all} choices of $D,f,b$
the circuits lie in a single finite component of $\Lambda$,
provided any such choice exists.

All the vertices of the image of $\psi_b$ have the same
image $[b]_H$ in $\Gamma$. By the observation following
Theorem~\ref{conjC}, the component of this vertex is a fixed
finite tree with at most $k$ edges, independent of $D,f,b$.

To see which of these edges occur, let $P_f$ be the segment
from $H$ to the more distant endpoint of $f$ in $T$. Since
$b$ fixes $P_f$ pointwise, the rule
\[
 P_f\longrightarrow\Gamma,\qquad
 hH\longmapsto[h^{-1}bh]_H,\qquad
 hA\longmapsto[h^{-1}bh]_A
\]
defines a graph map. Changing a coset representative only
conjugates the label in its group. For an edge $hA$ the endpoint
labels are the classes in $H$ of $h^{-1}bh$ and
$t^{-1}h^{-1}bht=\sigma(h^{-1}bh)$, as required. Its image
is a walk starting at $[b]_H$ whose last edge is $[g^{-1}bg]_A$.
Thus even if the walk backtracks, its last edge is one of at
most $k$ possibilities.

The maximal cyclic subgroup of $A$
containing $g^{-1}bg$ is $A\cap g^{-1}Dg$, since $C_G(b)=D$.
Conversely, if $D_0\in\D$ is elliptic and $D_0\cap A\ne1$,
choose $g$ taking its fixed vertex to $H$. Then $D=gD_0g^{-1}$
and $f=gA$ are among the choices just considered. Since power
classes in $A$ correspond to conjugacy classes of maximal cyclic
subgroups, this proves \eqref{F} for all elliptic groups. The proposition
now follows from Theorem~\ref{comb}.
\end{proof}

\noindent\textit{Remark.}
Among the groups $D\le H$ considered in the last part
of the proof there is at most one $H$-conjugacy class. Indeed,
the internal circuits have a common vertex. Equality of its
labels gives an element of $H$ conjugating a nonzero power of
one chosen element $b$ to a nonzero power of the other. Taking
centralizers in $H$ gives the assertion. The proof also gives
the bound $k$ on the total number of $A$-conjugacy classes in
\eqref{F} arising from elliptic groups.

\section{Proof of Theorem A}\label{induction}

Let $\Sigma$ be a finite connected graph and let
$\lambda\colon S^1\to\Sigma$ be a nonconstant immersed circuit.
Write $X_0=\Sigma\cup_\lambda D^2$. After choosing a base point
and a base path, let $w\in F=\pi_1\Sigma$ represent $\lambda$.
Set $G=\pi_1X_0=F/\langle\!\langle w\rangle\!\rangle$ and assume
that $G$ is torsion-free and CSA. We prove both assertions of
Theorem A simultaneously, using the subgraph formulation of
Section~1.

If the relator is primitive, $G$ is free and the assertion about
subgroups follows from the finite core of a finitely generated
subgroup. This also deals with the empty relator if it is allowed.
A proper power is excluded by the one-relator torsion theorem.
The abelian case is immediate, as is the case $\rk F\le1$.

Let $S_\lambda$ be the subgraph traversed by $\lambda$, let
$V(S_\lambda)$ be its vertex set and let $|\lambda|$ count the
edges traversed with multiplicities. We induct lexicographically on
\[
              (|\lambda|-|V(S_\lambda)|,\ \rk F).
\]
The first coordinate is nonnegative.

We first choose a cyclic cover and a tree domain for this cover.
Choose an epimorphism $\chi\colon F\to\Z$ with $\chi(w)=0$,
satisfying also \eqref{kill} if $\rk F\ge3$. It induces an
epimorphism $\bar\chi\colon G\to\Z$, $u\langle\!\langle w\rangle\!\rangle\mapsto\chi(u)$. Let $p\colon Y\to X_0$ be
the cover corresponding to $\ker\bar\chi$ and
$\widetilde\Sigma=p^{-1}(\Sigma)$. Denote by $\tau\colon Y\to Y$
the deck transformation corresponding to $1\in\Z$. A lift
$\widetilde\lambda\colon S^1\to\widetilde\Sigma$ exists since
$\chi(w)=0$. We may translate this lift when choosing a domain.

We recall the argument of \cite[Lemmas 8.2 and 8.3]{OAI} for the
prescribed $\chi$. First choose a finite tree domain $D$ for
$p|_{\widetilde\Sigma}\colon\widetilde\Sigma\to\Sigma$ such that
$D\cap\tau D$ is a tree. To justify existence, number the lifts
of a spanning tree of $\Sigma$ by $\Z$ so that $\tau$ raises the
number by one. Start with all vertices at levels $0,\ldots,n$
and all edges between these levels. For $n$ sufficiently large
the lifts of each cell type occur on a nonempty interval, and
both this subgraph and its overlap with its translate are connected.
Indeed, translates of a fixed path raising the level by one
connect successive levels away from the ends. Copies of a fixed
oriented edge of positive increment, joined by paths in the lifted
trees, reach the interior from below. The inverse edge does the
same from above. The overlap is described by levels $1,\ldots,n$,
so the same argument applies there.

Minimize the number of edges among all finite connected domains
with the interval property and connected nonempty overlap, allowing
arbitrary intervals for the different cell types. If the
overlap has a simple circuit, translate it upwards until some
edge on it has no next translate in the domain. At the last
position the circuit still lies in the overlap. Deleting that
open edge from the domain deletes just that edge from the overlap,
preserving connectivity and all interval conditions, a contradiction.

Let $\widetilde S$ be the image of $\widetilde\lambda$.
In each case below we construct a subgraph $U$ of $\widetilde\Sigma$
containing a translate of $\widetilde S$. For such a subgraph put
$U_-=U\cap\tau^{-1}U$ and $U_+=U\cap\tau U$.
If $|V(\widetilde S)|>|V(S_\lambda)|$, take
\[
                    U=\bigcup_{i=0}^{k}\tau^iD
\]
where $k\ge0$ is least such that a translate of
$\widetilde\lambda$ lies in $U$. Fix this translate as our lift.
Such a $k$ exists since $D$ and its translates cover the graph.
The length is unchanged, so the first coordinate decreases.
If $k=0$, both overlaps are trees. For $k\ge1$ they
are the unions of $\tau^iD$ for $i$ in $[0,k-1]$ and $[1,k]$,
respectively, by the interval property.
Neither contains the lifted circuit by minimality. Their intersection
is connected, being the corresponding middle union or
$D\cap\tau D$ if $k=1$.

Otherwise the restriction $p|_{\widetilde S}\colon\widetilde S
\to S_\lambda$ is an isomorphism. Indeed it is bijective on
vertices and the lift of an oriented edge at a given vertex is
unique. Hence $\chi$ vanishes on $\pi_1S_\lambda$. Collapse
$S_\lambda$ to a point and collapse each lift to a point upstairs.
The resulting graph cover is still infinite cyclic. Carry out
the construction of $D$ in this cover. Fix one spanning tree
of $S_\lambda$ and replace every occurrence of the collapsed
vertex by the corresponding lift of this same tree. At one
occurrence add all the remaining edges of that copy of
$S_\lambda$ and choose the lift of $\lambda$ in this copy.
Every cell of the spanning tree occurs on the interval of the
collapsed vertex. Each additional edge occurs just once.
Thus the interval condition holds and the overlaps are obtained
from trees by replacing vertices by trees. In particular both
overlaps are trees. Here the first coordinate is unchanged. In general,
counting each cell interval of $U$ against its overlap gives
\[
 \chi_{\rm top}(U)-\chi_{\rm top}(U\cap\tau U)=\chi_{\rm top}(\Sigma).
\]
Thus in this case $\rk\pi_1U=\rk F-1$ and the second coordinate
decreases.

In both cases let $Z=U\cup_{\widetilde\lambda}D^2\subset Y$
and $H=\pi_1Z$. The overlaps $U_-,U_+$ are Magnus subgraphs
of $U$ for the lifted relator. Choose a vertex $v$ of $U_-$.
When the overlap groups are nontrivial, take the base point
in $U_-\cap U_+$, which is connected, and choose paths from
it to $v$ in $U_-$ and to $\tau(v)$ in $U_+$. In the trivial
case take any base point and paths in $U$. These choices ensure
that in the nontrivial case both subgroups are based at the
same point of the intersection.
The inclusions and these paths give monomorphisms
\[
 j_-\colon\pi_1(U_-,v)\to H,\qquad j_+\colon\pi_1(U_+,\tau(v))\to H
\]
by the Freiheitssatz. Put $A=\operatorname{im}j_-$ and
$B=\operatorname{im}j_+$. The isomorphism $\tau|_{U_-}\colon U_-\to U_+$
induces the isomorphism
\[
 \varphi\colon A\longrightarrow B,\qquad
 j_-([\gamma])\longmapsto j_+([\tau\circ\gamma]).
\]
Gluing the overlaps gives the
HNN splitting of $G$ with base $H$ and associated isomorphism
$\varphi$ by \cite[Section 4]{OL}. Indeed the translates of $Z$
cover $Y$, and the translates containing any given cell form
an interval. The homomorphism $G\to\Z$ killing $H$ and sending
the stable letter to $1$ is $\bar\chi$ up to sign.

The lifted relator is still a non-power, by projection. When
the overlap groups are nontrivial, choose a spanning tree of
$U_-\cap U_+$, extend it to spanning trees of both overlaps and
then extend their union to a spanning tree of $U$. The union is
a tree since the two trees intersect in the original tree.
With common base point in the intersection, $A,B$ are simultaneous
Magnus subgroups for this basis. Thus (i), (ii) follow from
\cite[Theorems 1 and 2]{Collins} and \cite[Lemma 2.10]{OL}
applied in both orders. Indeed, the inequality for $I=A\cap B$
in $B$ gives the inequality for $J=\varphi^{-1}(I)$ in $A$ under
$\varphi^{-1}\colon B\to A$. For trivial edge groups the conditions
hold immediately.

Since $H$ is a subgroup of $G$, it is torsion-free and CSA.
By induction, $H$ is toral relatively hyperbolic, and every
Magnus subgroup of $H$ is undistorted and relatively quasiconvex
in $H$. In particular, this holds for $A$ and $B$.

Suppose first that $\rk F\ge3$. By Corollary~\ref{forced} the
splitting is stable. Hence, by Theorem~\ref{vertex}, $G$ is
toral relatively hyperbolic and $H$ is undistorted in $G$.
It follows from Proposition~\ref{pass} that the fundamental
group of every Magnus subgraph of $\Sigma$ is undistorted and
relatively quasiconvex in $G$.

It remains to consider the case $\rk F=2$.
When the overlap groups are trivial the splitting is stable, so
Theorem~\ref{vertex} applies. Otherwise $U$ is the union of the
translates on $[0,k]$ with $k\ge1$.
Counting intervals gives $\chi_{\rm top}(D)=\chi_{\rm top}(\Sigma)+1=0$,
so $D$ has rank one. Each new translate attaches along its
tree of intersection with the preceding translate by the interval
condition. Choose a vertex $v\in D\cap\tau D$ and a path
$\delta$ in $\tau D$ from $v$ to $\tau v$. Let $\delta_0$ be
the constant path at $v$ and put
$\delta_i=\delta\,\tau\delta\cdots\tau^{i-1}\delta$ for
$1\le i\le k$. If $\alpha$ is a loop generating $\pi_1(D,v)$,
the classes
\[
             a_i=[\delta_i\,(\tau^i\alpha)\,\delta_i^{-1}],
             \qquad 0\le i\le k,
\]
form a free basis of $\pi_1(U,v)$ by van Kampen's theorem.
Indeed, at stage $i\ge1$ the new translate $\tau^iD$ meets
the preceding union in the tree $\tau^{i-1}(D\cap\tau D)$,
which contains $\tau^{i-1}v$. The path $\delta_{i-1}$ leads
to this vertex in the preceding union and $\tau^{i-1}\delta$
lies in the new translate. Thus the new free factor has the
indicated generator $a_i$.
The groups of $U_-$ and $U_+$ have bases $a_0,\ldots,a_{k-1}$
and $a_1,\ldots,a_k$, respectively. Write $A,B$ for their images
in $H$, and $M=\langle a_1,\ldots,a_{k-1}\rangle$.
The isomorphism $\sigma\colon A\to B$ induced by $\tau$ with
base path $\delta$ takes $a_i$ to $a_{i+1}$ for $0\le i<k$.
The cyclically reduced relator uses both extreme letters. Otherwise
it could be homotoped into an overlap, which then contains its
immersed representative, contrary to minimality of $k$.

If $A\cap B=M$, stability follows from \cite[Lemma 6.6]{OL}.
One can also see this directly. A noncyclic segment stabilizer
forces a positive segment. At each turn the two edge coordinates
of any nonidentity element in the stabilizer are, up to conjugacy
in the edges, related by the inverse shift on $M$. Indeed (i)
places the turn in the double coset $AB$, and in those coordinates
the common element is in $A\cap B=M$. Thus at each step the
indices of the cyclic support all decrease by one. More explicitly,
write the positive successor of $e$ as $pt^{-1}e$ with $p\in A$,
using the stable letter $t^{-1}$ of Section~\ref{exc}. For a common
element $c$ in the coordinates of $e$ we have $p^{-1}cp\in M$,
and its next coordinate is $t(p^{-1}cp)t^{-1}=\sigma^{-1}(p^{-1}cp)$.
Conjugation in $A$ leaves the cyclic support unchanged. A nonempty
subset of $\{0,\ldots,k-1\}$ cannot be shifted down $k$ times
within this set. Apply Theorem~\ref{vertex}. If the
intersection is exceptional, use Proposition~\ref{torus}.

Finally any connected subgraph of a rank-two graph omitting a
traversed edge has rank at most one. Otherwise it carries the
entire graph group, by extending a spanning tree, and hence
contains every immersed circuit. Cyclic subgroups of a toral
relatively hyperbolic group are undistorted, by the loxodromic
case or by undistortion of free abelian peripherals. They are
relatively quasiconvex by \cite[Theorem 1.5]{Hruska}. Applying
the result to the graph with one vertex and loops labelled by
the generators proves the assertion for every Magnus subgroup
in the algebraic formulation of Theorem A.
\hfill$\square$

\begin{cor}
On torsion-free one-relator presentations there is a uniform
algorithm deciding CSA and, in the affirmative case, deciding
whether the group contains $\Z^2$.
\end{cor}

\begin{proof}
Apply \cite[Proposition 12.1]{KM} to the whole class, using
Theorem A.
\end{proof}

\subsection{The conjugacy problem}\label{sec:conjalg}
The first two consequences of Theorem A are uniform in the
one-relator presentation. The third concerns a fixed group.

\begin{cor}\label{cor:simultaneous}
The conjugacy problem and the simultaneous conjugacy problem
are uniformly decidable for finitely generated torsion-free CSA
one-relator groups. Given two tuples $(u_1,\ldots,u_k)$ and
$(v_1,\ldots,v_k)$, one can also describe the set of all
$g\in G$ such that
\[
                 gu_i g^{-1}=v_i\qquad(1\le i\le k).
\]
If nonempty, this set is given by a representative and a finite
generating set of the corresponding common centralizer.
\end{cor}

\begin{proof}
By Theorem A the group is toral relatively hyperbolic.
For one pair the decision assertion follows from Bumagin's theorem
\cite{Bumagin}, since conjugacy in a free abelian group is equality.
For uniformity, the recognition procedure in the proof of
\cite[Proposition 12.1]{KM} supplies the relative presentation and
the free abelian peripheral groups. No peripheral subgroups need
be given as part of the input. The abelian case can be treated
directly by Smith normal form.

For arbitrary $k$ the displayed equations form a finite system
over $G$ in the single unknown $g$. Dahmani's algorithm for
equations with coefficients in torsion-free groups hyperbolic
relative to free abelian groups decides its solvability
\cite{DahEq}. In the affirmative case enumerate words and use
the uniform word problem to find one solution $g_0$. The solution
set is
\[
                   g_0\bigcap_{i=1}^k C_G(u_i).
\]
If all $u_i$ are trivial, the intersection is $G$. Otherwise
choose $u_j\ne1$. If some $u_i$ does not commute with $u_j$, the
intersection is trivial, since the centralizer of any nonidentity
element is abelian. In the remaining case the intersection is
$C_G(u_j)$, by commutation transitivity. Generators of this
centralizer can be computed as in \cite[Lemma 1.3]{KMac}.
For a parabolic element, \cite[Theorem 5.6]{Osin} locates it in a
conjugate of a peripheral subgroup. This conjugate is maximal abelian,
so its basis is a basis of the centralizer. For a loxodromic
element the centralizer is infinite cyclic. Repeatedly apply the
root algorithm of \cite[Theorem 5.17]{Osin}, finding a proper root
by enumeration whenever one exists. The absolute exponent in this
cyclic group strictly decreases until one obtains a generator.
\end{proof}

If $B=\langle a,s\mid sa^ms^{-1}=a^n\rangle\le G$ is an embedded
Baumslag--Solitar group with $mn\ne0$, then
$1\ne a^n\in C_G(a)\cap sC_G(a)s^{-1}$. Thus $s\in C_G(a)$ and
$B\cong\Z^2$. Every malnormal subgroup containing $a$ contains
$C_G(a)$. Hence the malnormal closure of $B$ is $C_G(a)$, in which
conjugacy is equality.

\begin{cor}\label{cor:allpowers}
For the same class of groups, equality of the power classes
$[u]_G$ and $[v]_G$ of Section~\ref{sec:C} is uniformly decidable.
More precisely, given $u,v\ne1$, one can determine all pairs
$(m,n)$ of nonzero integers for which $u^m$ is conjugate to $v^n$.
If such pairs exist, they have the form
\[
              (m,n)=k(p,q),\qquad k\in\Z\setminus\{0\},
\]
where $p>0$ and $\gcd(p,|q|)=1$. One can compute $p,q$ and
a single conjugator which works for every such pair.
\end{cor}

\begin{proof}
First decide whether there is an $x\in G$ satisfying
\[
                       [xux^{-1},v]=1
\]
by the same algorithm for equations. This is necessary, since
$C_G(c^j)=C_G(c)$ for $c\ne1$ and $j\ne0$. If a solution exists,
find one and put $w=xux^{-1}$ and $D=C_G(v)$. The element $w$
is the only conjugate of $u$ in $D$. Indeed, if $yuy^{-1}\in D$,
then $D\cap(yx^{-1})D(yx^{-1})^{-1}$ contains $yuy^{-1}\ne1$.
Malnormality gives $yx^{-1}\in D$, which centralizes $w$.
Consequently
\[
              u^m\sim_G v^n\quad\Longleftrightarrow\quad w^m=v^n.
\]

Compute a basis of the free abelian group $D$ as in the proof
of Corollary~\ref{cor:simultaneous}. Express $w$ and $v$ in that
basis by enumeration and the word problem. For
their nonzero coordinate vectors $W,V$, solve $mW=nV$ over
$\Z$. The kernel is zero or generated by a primitive pair $(p,q)$
with $p>0$. The chosen $x$ conjugates $u^{kp}$ to $v^{kq}$
for every $k$.
\end{proof}

\begin{cor}\label{cor:conjcomplex}
Fix a finitely generated torsion-free CSA one-relator group $G$
and a finite generating set $X$. For two input words of total
length $N$, conjugacy can be decided in time $O(N^3)$ and a
conjugator, when one exists, can be found in polynomial time.
There is a constant $C_X$ such that conjugate elements $u,v$
admit a conjugator $g$ with
\[
                |g|_X\le C_X(|u|_X+|v|_X+1).
\]
For a suitable finite generating set $S$ one can replace this
bound by
$\tfrac12(|u|_S+|v|_S)+K$ with $K$ independent of $u,v$.
\end{cor}

\begin{proof}
Theorem A allows us to apply \cite[Remark 9.18]{AC} for the
cubic decision bound and \cite[Theorem 1.6(3)]{BumTime} for
the search problem. Changing between fixed finite generating
sets increases input lengths by at most a constant factor.

By \cite[Theorem 1]{AS}, for a suitable $S$ and geodesic words
$U,V$ representing conjugate elements, some cyclic permutations
of $U,V$ are conjugate by a word of length at most $K$. Indeed,
the permutation conjugacy length in each abelian peripheral
subgroup is zero. A cyclic permutation of $U=AB$ to $BA$ is
obtained by conjugating by $A^{-1}$ or by $B$. Taking the shorter
of the two and doing the same for $V$ proves the asserted bound
for $S$. Comparison of word metrics gives the bound for $X$.
\end{proof}

The same hypothesis also gives a polynomial-time algorithm for
the compressed conjugacy problem by \cite[Theorem A]{HR}.
Here the two words are specified by straight-line programs,
and the input size is the total size of these programs.

\appendix
\renewcommand{\thesection}{B}
\setcounter{thm}{0}
\renewcommand{\thethm}{B.\arabic{thm}}
\renewcommand{\theHthm}{B.\arabic{thm}}
\section{Cyclic stabilizers on axes}\label{app:B}
The purpose of this appendix is to obtain a uniform bound on
the length of a shortest segment with cyclic stabilizer on a
given axis, provided such a segment exists. We state the
hypotheses explicitly since the argument is independent of the
relative hyperbolicity of the base group.

Let $H$ be a finitely generated torsion-free group, let $A,B\le H$
be finitely generated free groups, and let $\varphi\colon A\to B$
be an isomorphism. Put
\[
 G=\langle H,t\mid tat^{-1}=\varphi(a)\ (a\in A)\rangle,
 \qquad I=A\cap B,\quad J=t^{-1}It.
\]
Suppose that $G$ is CSA and satisfies the following conditions
from \cite[Theorem 3.1]{OAI}. We write
$\rr(S)=\max\{\rk(S)-1,0\}$ for the reduced rank of a finitely
generated free group $S$.
\begin{enumerate}
\item[(i)] For every ordered pair $(U,V)\in\{A,B\}^2$ and every
$h\in H\setminus UV$, the intersection $U\cap hVh^{-1}$ is
cyclic or trivial.
\item[(ii)] The subgroups $I$ and $J$ are finitely generated.
For every finitely generated subgroup $S\le A$ we have
\[
 \sum_{SxI\in S\backslash A/I}\rr(S\cap xIx^{-1})\le\rr(S),
 \qquad
 \sum_{SxJ\in S\backslash A/J}\rr(S\cap xJx^{-1})\le\rr(S).
\]
\end{enumerate}

Let $T$ be the Bass--Serre tree of this HNN extension. For a path
$U$ in $T$, finite or infinite, write $K_U$ for its pointwise stabilizer
and $|U|$ for its number of edges. Throughout this appendix $D$
denotes a maximal abelian subgroup of $G$ isomorphic to $\Z^2$ and
acting without a fixed vertex on $T$. Such a group contains a
translation. Since $D$ centralizes this translation, it acts by
translations on its axis $L_D$. The translation homomorphism
$D\to\Z$ has nonzero image and infinite cyclic kernel. In particular
$K_U\ne1$ for every segment $U\subset L_D$. Set
\[
 \ell(D)=\min\{|U|:U\subset L_D,\ |U|\ge1,\ K_U\text{ is cyclic}\},
 \qquad \min\varnothing=\infty .
\]

\begin{main}
There is an integer $N$, depending only on the splitting, such that
$\ell(D)\le N$ whenever $\ell(D)<\infty$.
\end{main}

We first bound the sum of the reduced ranks of segment stabilizers.
We then use the corresponding Stallings graphs to study limits of
axes for which $\ell(D)$ tends to infinity. Hyperbolicity of $H$
and quasiconvexity of $A,B$ will enter only in
Corollary~\ref{cor:count}, where we count conjugacy classes.

\subsection{Segments and their stabilizers}\label{sec:segments}
Orient the edge $e$ with stabilizer $A$ from $t^{-1}H$ to $H$ and
give its translates the induced orientation. A path is \emph{positive}
if it traverses every edge in this orientation. A path is
\emph{centered} if its edge of index zero is $e$. The shape of a
centered segment is the pair of numbers of edges before and after
$e$. We use $W[i,j]$ for the subpath of an indexed path $W$ consisting
of the edges of indices $i,\ldots,j$, including both ends.

We recall two consequences of malnormality. If $c\ne1$ belongs
to a maximal abelian subgroup $D_0$, then $C_G(c)=D_0$. Indeed,
every $g\in C_G(c)$ satisfies $c\in D_0\cap gD_0g^{-1}$ and hence
$g\in D_0$. The same argument shows that every element commensurating
$\langle c\rangle$ centralizes $c$. Thus nontrivial cyclic subgroups
commensurable up to conjugacy determine conjugate maximal abelian
subgroups.

We give the arguments of \cite[Lemmas 3.2--3.4 and 4.2]{OAI}
in the form needed here. In particular, we allow subgroups
isomorphic to $\Z^2$.

\begin{lemma}\label{lem:rank}
Every segment with noncyclic stabilizer can be oriented positively.
For a fixed shape, the positive centered segments $U$ with noncyclic
stabilizer have finitely generated stabilizers and satisfy
\begin{equation}\label{eq:ranks}
  \sum_{[U]}\rr(K_U)\le\rr(A),
\end{equation}
where $[U]$ runs over their $A$-orbits. The common stabilizer of two
distinct such segments of the same shape is at most cyclic. There is
a finite family of cyclic subgroups of $G$ such that every nontrivial
common stabilizer so obtained, for any shape, is conjugate into a
member of the family.
\end{lemma}

\begin{proof}
If the traversal sign changes at a vertex, the two consecutive
edges are distinct and both point into that vertex or both point
away from it. In suitable vertex coordinates their stabilizers are
$U_0$ and $hU_0h^{-1}$ with $U_0\in\{A,B\}$ and $h\in H\setminus U_0$.
Their intersection is at most cyclic by (i). This proves the first
assertion.

Translate the current edge to $e$. A positive successor has the form
$hte$ with $h\in H$. If the two-edge stabilizer $A\cap hBh^{-1}$
is noncyclic, then $h\in AB$ by (i). As $B$ stabilizes $te$, the
successor is $pte$ with $p\in A$. Two such choices give the same
edge precisely when they give the same coset $pI\in A/I$.
The stabilizer of the two edges is $pIp^{-1}$. At the opposite end
the corresponding predecessor, coset and stabilizer are $pt^{-1}e$,
$pJ\in A/J$ and $pJp^{-1}$.

Suppose the current segment has stabilizer $S\le A$ in the
coordinates of the edge at which we extend it. Put $E=I$ for a
successor and $E=J$ for a predecessor. The extensions with noncyclic
stabilizer correspond, up to the action of $S$, to the double cosets
$SpE\in S\backslash A/E$ for which $S\cap pEp^{-1}$ is noncyclic.
This intersection is the new stabilizer. It is finitely generated
when $S$ is, by the finite pullback of the two Stallings cores.
Starting with the single edge $e$, we apply (ii) at each extension
and sum over the orbits at the previous step. This proves
\eqref{eq:ranks}, since every subsegment of a segment with noncyclic
stabilizer also has noncyclic stabilizer.

For two distinct segments of the same shape, start at $e$ and
proceed in a direction in which the segments diverge. At the first
divergence the two choices correspond to distinct cosets $pE,p'E$.
After conjugation the common stabilizer lies in $E\cap xEx^{-1}$,
where $x=p^{-1}p'\notin E$. In (ii) with $S=E$ the diagonal term
alone equals $\rr(E)$. Hence every off-diagonal intersection is at
most cyclic. Only finitely many double cosets $ExE$ give nontrivial
intersections, since they correspond to components containing a
circuit in the finite pullback of the core of $E$ with itself.
Changing the representative of a double coset only conjugates
the intersection in $E$. Taking the union of the two finite
families obtained for $I$ and for $J$ gives the required family.
\end{proof}

\subsection{Stallings graphs of segment stabilizers}\label{sec:inverse}
Fix a basis of $A$ and let $\T$ be its Cayley tree. We label the
directed edge from $x$ to $xa$ by $a$, where $a$ is a basis letter
or its inverse. For a subgroup $K\le A$ let $\Lambda K$ be its
limit set in $\partial\T$, with $\Lambda\{1\}=\varnothing$. For
nontrivial finitely generated $K$ put
\[
 Y(K)=\Hull_{\T}(\Lambda K),\qquad C(K)=K\backslash Y(K).
\]
The graph $C(K)$ is the finite unbased Stallings core of $K$.
Every vertex has degree at least two.

For finitely generated subgroups $K,L\le A$ we have
\[
 \Lambda K\cap\Lambda L=\Lambda(K\cap L).
\]
Indeed, a ray to a common limit point stays a bounded distance
from both groups. Choose $k_j\in K$ and $l_j\in L$ uniformly close
to its $j$th vertex. Since $k_j^{-1}l_j$ ranges over a finite set,
we may pass to a subsequence on which it is constant. Then
$k_jk_1^{-1}=l_jl_1^{-1}$ lies in $K\cap L$ and tends to the given
point. The reverse inclusion is immediate. A point of $\partial\T$
is \emph{rational} if some $1\ne a\in A$ fixes it, and
\emph{irrational} otherwise. If a fixed point of $a$ belongs to
$\Lambda K$, applying the identity with $L=\langle a\rangle$ shows
that some nonzero power of $a$ belongs to $K$.

For $n\ge1$ let $\Gamma_n$ be the disjoint union of $C(K_U)$ over
one representative $U$ of each $A$-orbit of positive centered
segments with edge indices $-n,\ldots,n$ and noncyclic stabilizer.
Put $r=\rr(A)$. Each summand contributes at least one to
\eqref{eq:ranks}, so $\Gamma_n$ is finite. By the Euler characteristic
formula,
\[
 \sum_{x\in V(\Gamma_n)}(\deg x-2)
      =2\sum_{[U]}\rr(K_U)\le2r.
\]
In particular $\Gamma_n$ has at most $2r$ vertices of degree at
least three. We call these \emph{branch vertices}.

\subsection{The inverse limit}
For each representative $U$ the rule
\[
 V(C(K_U))\longrightarrow A\cdot U,\qquad K_Ux\longmapsto x^{-1}U
\]
is injective, since two translates agree precisely when the cosets
agree. Also $Y(K_{x^{-1}U})=x^{-1}Y(K_U)$. Thus we can identify the
vertices of $\Gamma_n$ with the actual segments $U$ of the given
kind for which $1\in Y(K_U)$. There is an edge labelled $a$ from
$U$ to $a^{-1}U$ precisely when $[1,a]\subseteq Y(K_U)$. Its reverse
has label $a^{-1}$. This rule includes loops and multiple edges.

Deleting the two extreme edges of a segment enlarges its stabilizer
and hence its hull. We therefore have a graph map
\[
 q_n\colon\Gamma_{n+1}\longrightarrow\Gamma_n,\qquad
 U\longmapsto U[-n,n]
\]
preserving the edge labels. It is an immersion, since at each vertex
there is at most one outgoing edge with a given label. Form the
inverse limit graph $\G$ by taking compatible sequences of vertices
and of directed edges, with incidence and reversal defined
coordinatewise. Write $\pi_n\colon\G\to\Gamma_n$ for the projection
to the $n$th coordinate. In $\G$ two vertices belong to the same
component if they are joined by a finite edge path. We do not
require the maps $q_n$ to be onto.

A compatible sequence of vertices determines by union a positive
bilateral path $W=(e_j)_{j\in\Z}$ with $e_0=e$. For any such path
with noncyclic stabilizer on each finite segment put
\[
 U_n=W[-n,n],\qquad K_W=\bigcap_{n\ge1}K_{U_n},
 \qquad Y_W=\bigcap_{n\ge1}Y(K_{U_n}).
\]
When $Y_W\ne\varnothing$ put $\Delta_W=K_W\backslash Y_W$ and
denote the quotient map by $\rho_W\colon Y_W\to\Delta_W$.
The path $W$ represents a vertex of $\G$ precisely when $1\in Y_W$.

\begin{lemma}\label{lem:component}
The graph $\G$ is locally finite, each vertex has degree at least
two, and there are at most $2r$ branch vertices. For every finite
subgraph of $\G$ the restrictions of $\pi_n$ to that subgraph are
embeddings for all sufficiently large $n$. If $W$ represents a
vertex of $\G$, its component is isomorphic to $\Delta_W$.
\end{lemma}

\begin{proof}
At a vertex of $\G$ the sets of outgoing labels at its successive
projections are nested finite sets of cardinality at least two.
Their intersection is exactly the set of outgoing labels at the
vertex. Any finite collection of distinct vertices and edges becomes
distinct at some common level and stays distinct thereafter. This
proves the assertion about finite subgraphs. More than $2r$ branch
vertices would therefore give more than $2r$ at some finite level.

Let $\mathcal K$ be the component containing $W$. Define
\[
 \Delta_W\longrightarrow\mathcal K,\qquad K_W x\longmapsto x^{-1}W,
\]
preserving edge labels. A path from $1$ to $x$ in $Y_W$ gives a
path from $W$ to $x^{-1}W$ by the edge rule at every level.
Conversely the label of any finite path starting at $W$ can be
read from $1$ in every $Y(K_{U_n})$, hence in $Y_W$. Thus the
map is onto. It is injective on vertices because an element of $A$
preserving the indexed path $W$ fixes it pointwise, and injective
on edges by uniqueness of outgoing labels.
\end{proof}

Consequently the components of $\G$ correspond to $A$-orbits of
the above paths with $Y_W\ne\varnothing$. Indeed, one can translate
any vertex of $Y_W$ to $1$. The tree $Y_W$ has no leaves by the
nested-label argument, and
\begin{equation}\label{eq:limit}
 \partial Y_W=\bigcap_{n\ge1}\Lambda K_{U_n}.
\end{equation}
For a point on the right the ray from any vertex of $Y_W$ to this
point lies in every hull. Conversely a ray in $Y_W$ lies in each
hull and hence has endpoint in every limit set. Two distinct common
endpoints already ensure that $Y_W\ne\varnothing$, since the line
joining them lies in every hull.

Call a component \emph{branching} if it has a branch vertex. Such
a component consists of a finite connected subgraph $C$ containing
all branch vertices and circuits, together with finitely many
infinite rays attached to $C$. Indeed, starting along each edge
incident to a branch vertex, follow the vertices of degree two to
the next branch vertex or indefinitely. There are finitely many
initial choices. The finite paths so obtained, together with the
branch vertices, form $C$.

\subsection{Returns on the infinite rays}
For $v\in G$ put $S_v=A\cap vAv^{-1}$. Then $S_{v^{-1}}=v^{-1}Av\cap A$.
Conjugation gives the isomorphism
\[
 \theta_v\colon S_v\longrightarrow S_{v^{-1}},\qquad x\longmapsto v^{-1}xv.
\]
When $S_v$ is finitely generated, both subgroups are quasi-isometrically
embedded in $A$. Thus $\theta_v$ induces a homeomorphism
$\partial\theta_v\colon\Lambda S_v\to\Lambda S_{v^{-1}}$.

\begin{lemma}\label{lem:return}
Suppose that $\Delta_W$ is branching and a ray in $Y_W$ with endpoint
$\xi$ projects under $\rho_W$ eventually onto an attached infinite ray.
There exist $p>0$ and $v\in G$ such that $ve_j=e_{j+p}$ for all $j$,
the groups $S_v,S_{v^{-1}}$ are finitely generated, and
$\xi\in\Lambda S_v$ with $\partial\theta_v(\xi)=\xi$.
\end{lemma}

\begin{proof}
As $K_W$ acts freely on $Y_W$, the projection $\rho_W$ is a covering.
In a locally finite tree without leaves, an end is isolated precisely
when the vertices of a ray to it eventually all have degree two.
Moreover the tree has a branch vertex precisely when it has at least
three ends. Hence $\Delta_W$ is branching if and only if
$|\partial Y_W|\ge3$. In a branching component the projection of a
tail of degree two cannot repeat a vertex, since it would then give
a whole circle component. Thus such a tail eventually follows an
attached ray. Conversely every lift of an attached ray gives an
isolated end, and all lifts of the same ray differ by elements of
$K_W$. The attached rays therefore correspond to the $K_W$-orbits
of isolated points of $\partial Y_W$.

We now shift the distinguished edge of $W$ one step forward.
Choose $h\in G$ with $he=e_1$ and set $W'=(h^{-1}e_{j+1})_{j\in\Z}$.
The group $S_h=K_{W[0,1]}$ is finitely generated by
Lemma~\ref{lem:rank}. For $n\ge1$ the isomorphism $\theta_h$
takes $K_{U_n}$ onto the stabilizer of $W'[-n-1,n-1]$. These intervals
are cofinal with the centered intervals, so $\partial\theta_h$
takes the intersection in \eqref{eq:limit} onto the corresponding
intersection for $W'$. In particular $Y_{W'}$ is nonempty, since the
latter intersection contains at least three points. We obtain a
homeomorphism
\[
 \partial\theta_h|_{\partial Y_W}\colon
       \partial Y_W\longrightarrow\partial Y_{W'}
\]
equivariant under the isomorphism
$\theta_h|_{K_W}\colon K_W\to K_{W'}$. It preserves the orbits of
isolated ends in the sense that it induces a bijection of the two
sets of orbits.

Let $\mathcal E$ be the set of $A$-orbits of pairs $(W,\xi)$ with
$\Delta_W$ branching and $\xi$ an isolated end of $Y_W$, where $A$
acts on both entries by left translation. The stabilizer in $A$
of the indexed path $W$ is $K_W$. By Lemma~\ref{lem:component}
and the preceding description of isolated ends, $\mathcal E$ is
finite. The shift gives a map
\[
 \mathcal E\longrightarrow\mathcal E,\qquad
 [(W,\xi)]\longmapsto[(W',\partial\theta_h(\xi))].
\]
Indeed, replacing $h$ by $hb$ with $b\in A$ translates both new
entries by $b^{-1}$, since conjugation by $b^{-1}$ induces left
translation by $b^{-1}$ on $\partial\T$. For $(aW,a\xi)$ with
$a\in A$ we may choose $ah$ and obtain the same pair in the target.
The backward shift gives the inverse map. The same construction,
forgetting the isolated end, gives a permutation of the branching
components themselves, including those having no attached rays.
Indeed the homeomorphism on ends above preserves the property
of having at least three ends, and the two changes of distinguished
edge are inverse modulo the action of $A$.

Choose a positive period $p$ of $[(W,\xi)]$ under this permutation.
Composing the $p$ shifts and adjusting the last representative by
an element of $A$ gives $v\in G$ with $ve_j=e_{j+p}$ for every $j$
and with the composite boundary map fixing $\xi$. To identify this
map, observe that
\[
 S_v=K_{W[0,p]},
\]
since fixing the first and last edges of a segment fixes the whole
segment. At every intermediate step the conjugation is defined on
the image of $S_v$ under all preceding steps. Their composite on
$S_v$ is therefore $\theta_v$. By Lemma~\ref{lem:rank} the group
$S_v$ is finitely generated, and it contains $K_{U_n}$ whenever
$n\ge p$. Hence $\xi\in\Lambda S_v$ by \eqref{eq:limit}, and the
composite boundary map agrees there with $\partial\theta_v$.
\end{proof}

\subsection{Displacement along a lifted ray}\label{sec:displacement}
Choose consecutive vertices $r_0,r_1,\ldots$ on the ray in
Lemma~\ref{lem:return}, starting far enough out that the projected
vertices all have degree two on the attached ray. Then
\begin{equation}\label{eq:distance}
 d_{\Delta_W}(K_Wr_j,K_Wr_k)=|j-k|.
\end{equation}
Let $v$ be as in that lemma.

\begin{lemma}\label{lem:expand}
The endpoint $\xi$ is irrational. After replacing $v$ by $v^{-1}$
and $\theta_v$ by its inverse $\theta_{v^{-1}}$ if
necessary, there exist a constant $C_0$, an integer $j_0\ge1$,
elements $s_j\in S_v$ for $j\ge j_0$ and a function
$f\colon\{j\in\Z:j\ge j_0\}\to\N$ such that
\begin{equation}\label{eq:drift}
 d_{\T}(s_j,r_j)\le C_0,\qquad
 d_{\T}(\theta_v(s_j),r_{f(j)})\le C_0,\qquad
 f(j)-j\longrightarrow+\infty.
\end{equation}
\end{lemma}

\begin{proof}
Suppose $1\ne a\in A$ fixes $\xi$. Since $\xi\in\Lambda S_v$,
some power $a^k$ with $k\ne0$ belongs to $S_v$. The elements
$\theta_v(a^k)$ and $a$ fix the same point of $\partial\T$, so their
cyclic subgroups are commensurable in the free group $A$. It follows
that $v$ commensurates $\langle a\rangle$, hence centralizes $a$ by
CSA. Since $a$ fixes $e$, it fixes all $v^j e$ and therefore fixes
$W$ pointwise. Thus $a\in K_W$. A ray to $\xi$ eventually coincides
with a ray on the axis of $a$ in $\T$, so its projection to
$\Delta_W$ is eventually periodic, contrary to \eqref{eq:distance}.

Choose $s_j\in S_v$ uniformly close to $r_j$ by quasiconvexity of $S_v$.
The sequence $\theta_v(s_j)$ is a quasi-geodesic ray with endpoint
$\partial\theta_v(\xi)=\xi$, so it stays uniformly close to the given
ray. Choose $f(j)$ to satisfy the second distance bound in
\eqref{eq:drift}, increasing $C_0$ if necessary. Then $f(j)$ tends
to infinity and its successive differences are bounded.

Suppose $|f(j)-j|$ is bounded on an infinite subsequence. The
elements $s_j^{-1}\theta_v(s_j)$ then lie in a finite ball of $A$.
Choose arbitrarily far apart $j,k$ with the same value. Then
\[
 \theta_v(s_js_k^{-1})=s_js_k^{-1}.
\]
The element $s_js_k^{-1}$ fixes $e$ and commutes with $v$, so it
belongs to $K_W$. As it takes $s_k$ to $s_j$, it takes $r_k$
within $2C_0$ of $r_j$, contradicting \eqref{eq:distance}.

Thus $|f(j)-j|\to\infty$. The bounded successive differences imply
that $f(j)-j$ eventually has constant sign. If it is negative, for
each sufficiently large $m$ let $j(m)$ be the first index with
$f(j(m))\ge m$. Then $f(j(m))=m+O(1)$ and $j(m)-m\to\infty$.
For the inverse isomorphism use the element $\theta_v(s_{j(m)})$
near $r_m$ and the index $j(m)$ in place of $f(m)$. After increasing
$C_0$ this gives \eqref{eq:drift} in the inverse direction.
\end{proof}

\subsection{A finite invariant set}\label{sec:cylinder}
Suppose Theorem B is false. Choose maximal abelian subgroups $D_i$
as in the statement with strictly increasing finite values
$\ell(D_i)\to\infty$. These subgroups are pairwise nonconjugate
since $\ell$ is invariant under conjugation. Discard finitely many
terms to ensure $\ell(D_i)>2$. Every pair of consecutive edges of
$L_{D_i}$ has noncyclic stabilizer, so Lemma~\ref{lem:rank} gives
a positive orientation of the whole line. Put
\[
 \D_i=\{gD_i g^{-1}:g\in G,\ e\subset L_{gD_i g^{-1}}\}.
\]
For $D\in\D_i$ denote by $W_D$ the positively oriented line $L_D$
with edge $e$ at index zero. An element of $D$ fixes $e$ exactly
when it acts trivially on $W_D$. Thus $D\cap A$ is infinite cyclic.
Choose a generator $c_D$ and let $\lambda_D=\ax_{\T}(c_D)$ be its
unoriented axis in $\T$. We shall consider the pair of lines
$(W_D,\lambda_D)$ in $T$ and $\T$, respectively. Write
$\partial\lambda_D$ for the pair of endpoints of $\lambda_D$.

\begin{lemma}\label{lem:finite}
For each $i$ and each vertex $z$ of $\T$ only finitely many
$D\in\D_i$ satisfy $z\in\lambda_D$. If $ve\subset W_D$ for an
element $v$ as in Lemma~\ref{lem:expand}, then $D'=v^{-1}Dv$
belongs to $\D_i$ and
\[
 D'\cap A=v^{-1}(D\cap A)v,\qquad
 \partial\lambda_{D'}=\bd\theta_v(\partial\lambda_D).
\]
\end{lemma}

\begin{proof}
The action of $A$ by conjugation on $\D_i$ has finitely many orbits.
Indeed $g^{-1}e\subset L_{D_i}$ has only finitely many possibilities
modulo the translations by $D_i$, and $G_e=A$. Fix $D$ in
one of the orbits. For $x\in A$ with $z\in x\lambda_D$ the vertex
$x^{-1}z$ lies in one of finitely many $\langle c_D\rangle$-orbits
on $\lambda_D$. Two choices giving the same orbit differ by right
multiplication by an element of $\langle c_D\rangle$, since $A$ acts
freely on vertices. They give the same conjugate of $D$.

If $ve\subset W_D$, then $e\subset v^{-1}W_D=W_{D'}$. The kernel
of the action of $D$ on $W_D$ is both $D\cap A$ and
$D\cap vAv^{-1}$, so it is contained in $S_v$. The isomorphism
$\theta_v\colon S_v\to S_{v^{-1}}$ takes this kernel onto $D'\cap A$. Applying
its boundary map to the two limit points of the kernel proves the
last equality.
\end{proof}

Call $(W,\lambda)$ a \emph{limit pair} if there are indices
$i\to\infty$ and groups $D\in\D_i$ along this sequence such that
$W_D[-n,n]=W[-n,n]$ eventually for each fixed $n$, and all lines
$\lambda_D$ pass through a common vertex $z$ of $\T$ and eventually
agree with $\lambda$ on each fixed ball about $z$. We may pass to
subsequences and translate both lines of each pair by the same
element $x\in A$, since this amounts to replacing $D$ by $xDx^{-1}$.

\begin{lemma}\label{lem:compact}
Every sequence of pairs $(W_D,\lambda_D)$ with $D\in\D_i$,
$i\to\infty$, and all $\lambda_D$ through a fixed vertex of $\T$
has a convergent subsequence. In a limit pair $(W,\lambda)$ every
finite segment of $W$ has noncyclic stabilizer and
$\lambda\subseteq Y_W$. If $(W,\lambda)$ and $(W',\lambda')$ are
limit pairs and $\partial Y_W\cap\partial Y_{W'}$ contains an
irrational point, then $W=W'$.
\end{lemma}

\begin{proof}
Let $z$ be the fixed vertex. For each $n$ and all sufficiently
large $i$ we have $2n+1<\ell(D_i)$. The segment $U=W_D[-n,n]$
then has noncyclic stabilizer, and $\lambda_D\subseteq Y(K_U)$
since $c_D\in K_U$. There are only finitely many choices for $U$,
because $z^{-1}U$ is a vertex of $\Gamma_n$. Local finiteness of
$\T$ and a diagonal subsequence give both limits. At each level
the limiting line lies in the corresponding hull, proving the
containment. If $W\ne W'$, their centered segments differ at some
level. By Lemma~\ref{lem:rank} their stabilizers have at most cyclic
intersection. The limit set intersection identity then excludes
a common irrational point.
\end{proof}

\begin{lemma}\label{lem:exclude}
Let $(W,\lambda)$ be a limit pair with $\Delta_W$ branching.
Then $\rho_W(\lambda)$ contains no edge of an attached infinite ray.
\end{lemma}

\begin{proof}
Suppose that the projection contains such an edge. Since $\rho_W$
is locally injective on $\lambda$, in one direction $\lambda$ must
follow a lift $r_0,r_1,\ldots$ of the ray. Let $\xi$ be its endpoint.
Take $v$ and the data in \eqref{eq:drift} from
Lemma~\ref{lem:expand}. Increase $j_0$ if necessary so that every
$r_j$ with $j\ge j_0$ projects to a vertex of degree two.

For each $s>j_0$ there are integers $i_0(s)$ and $N_0(s)>s$ such
that for all $i\ge i_0(s)$, $N\ge N_0(s)$ and $D\in\D_i$ we have
\begin{equation}\label{eq:uniform}
 [r_s,r_N]\subseteq\lambda_D
 \quad\Longrightarrow\quad
 ve\subset W_D\quad\text{and}\quad
 [r_{j_0},r_N]\subseteq\lambda_D .
\end{equation}
Otherwise, for some fixed $s$ we could choose counterexamples with
both $i,N\to\infty$. By Lemma~\ref{lem:compact} with $z=r_s$,
a subsequence converges to $(W',\lambda')$ with
$[r_s,\xi)\subseteq\lambda'$. Since $\xi$ is irrational and belongs
to both $\partial Y_W$ and $\partial Y_{W'}$, the same lemma gives
$W'=W$. Now $\lambda'\subseteq Y_W$, so the degree-two condition
forces its continuation backwards as far as $r_{j_0}$. Consequently
$ve\subset W_D$ and $[r_{j_0},r_s]\subseteq\lambda_D$ eventually.
This proves \eqref{eq:uniform}.

There is a constant $B_0$, depending only on the fixed isomorphism
$\theta_v$ with its two embeddings in $A$ and on $C_0$, such that
whenever the conclusions of \eqref{eq:uniform} hold, $D'=v^{-1}Dv$
satisfies
\begin{equation}\label{eq:images}
 d_{\T}(r_{f(j)},\lambda_{D'})\le B_0\qquad (j\in\{j_0,N\}).
\end{equation}
Indeed $c_D\in S_v$ by Lemma~\ref{lem:finite}. Fix a basis of $S_v$
and take the axis of $c_D$ in its Cayley tree. Both embeddings
\[
 \iota_1,\iota_2\colon S_v\longrightarrow A,\qquad
 \iota_1(x)=x,\qquad \iota_2(x)=\theta_v(x)
\]
are quasi-isometric. The images of the axis lie at uniformly bounded
Hausdorff distance from $\lambda_D$ and $\lambda_{D'}$, respectively,
by stability of quasi-geodesics and Lemma~\ref{lem:finite}. For
each $j\in\{j_0,N\}$ the point $\iota_1(s_j)$ is within $C_0$ of $\lambda_D$.
The lower bound for $\iota_1$ puts $s_j$ uniformly close to the
axis in the Cayley tree of $S_v$. The upper bound for $\iota_2$ puts
$\theta_v(s_j)$ uniformly close to $\lambda_{D'}$. This proves
\eqref{eq:images} by \eqref{eq:drift}, independently of $s,i,N,D$.

Choose an integer $b>B_0$ and then choose $s,N$ with
\[
 s>\max\{j_0,f(j_0)+b\},\qquad
 N>\max\{s,N_0(s)\},\qquad f(N)-N>b .
\]
The last choice is possible by \eqref{eq:drift}. A line in a tree
coming within $B_0$ of both endpoints of
$[r_{f(j_0)},r_{f(N)}]$ contains that segment with $b$ edges removed
at each end. In particular it contains $[r_s,r_N]$.

For these fixed $s,N$ choose $i\ge i_0(s)$ such that
\[
 \mathcal F_i=\{D\in\D_i:[r_s,r_N]\subseteq\lambda_D\}
\]
is nonempty. Such $i$ exist arbitrarily far out since $(W,\lambda)$
is a limit pair. The set $\mathcal F_i$ is finite by
Lemma~\ref{lem:finite} with $z=r_s$. By \eqref{eq:uniform} and
\eqref{eq:images}, conjugation defines an injection
\[
 \mathcal F_i\longrightarrow\mathcal F_i,\qquad D\longmapsto v^{-1}Dv.
\]
It is therefore a permutation. Some positive power $v^k$ normalizes
a member $D$ of $\mathcal F_i$ and hence preserves $W_D$. But $v^k$
acts by a nontrivial translation on $W$, so its unique invariant
line is $W$. Thus $W_D=W$, contradicting $\ell(D)<\infty$ since
every finite segment of $W$ has noncyclic stabilizer.
\end{proof}

\subsection{The first exit and completion of the proof}\label{sec:exit}
Choose $n_i\to\infty$ with $2n_i+1<\ell(D_i)$. For each $i$ choose
$D\in\D_i$ and put $U=W_D[-n_i,n_i]$. A period of $\lambda_D$ for
$c_D$ projects to an immersed closed path in $C(K_U)$ because
$c_D\in K_U$. This path meets a branch vertex. Otherwise all vertices
traversed would have degree two and the image would be a whole circle
component. This is impossible since $C(K_U)$ is connected and $K_U$
is noncyclic.

Choose $x\in\lambda_D$ above such a branch vertex and put
$E_i=x^{-1}Dx\in\D_i$. Then $1\in\lambda_{E_i}$ and the segment
$W_{E_i}[-n_i,n_i]=x^{-1}U$ is a branch vertex of $\Gamma_{n_i}$.
Its projection to every lower level is a branch vertex since the
bonding maps are immersions. Take a limit pair $(W,\lambda)$ by
Lemma~\ref{lem:compact}. The vertex $u$ of $\G$ represented by $W$
has degree at least three, since the nested finite sets of outgoing
labels at its projections all have at least three members.

Let $C\subseteq\Delta_W$ be the finite connected subgraph containing
all branch vertices and circuits, with only the attached infinite
rays remaining. In particular $u\in C$. By Lemma~\ref{lem:component}
the projections $\pi_m$ embed $C$ for all sufficiently large $m$.
Convergence at each fixed level allows a diagonal choice of
$m_i\le n_i$ with $m_i\to\infty$ such that, after passage to a
subsequence,
\[
 W_{E_i}[-m_i,m_i]=W[-m_i,m_i]=\pi_{m_i}(u).
\]
Indeed, for each successive $m$ we choose a later index $i$ with
$n_i\ge m$ at which equality already holds at level $m$.

Read the reduced word for $c_{E_i}$ from $1$ to $c_{E_i}$ in $\T$.
Since $1$ lies on its axis, this is a complete period. At level
$m_i$ it gives a closed path based at $\pi_{m_i}(u)$ because
$c_{E_i}$ fixes the centered segment. Passing to a subsequence,
we distinguish two cases.

\medskip
\noindent\emph{The path leaves $\pi_{m_i}(C)$.}
Let $x_i\in A$ be the prefix read before the first edge outside
$\pi_{m_i}(C)$. Its initial vertex is $\pi_{m_i}(y_i)$ with
$y_i\in C$. Since $C$ and the alphabet are finite, pass to a
subsequence on which $y_i=y$ and the label $a$ of this edge are
fixed. There is no outgoing $a$-edge in $C$ at $y$, by preservation
of labels and uniqueness of outgoing edges with a given label.

Set $E'_i=x_i^{-1}E_i x_i$. The axis $\lambda_{E'_i}$ contains
$[1,a]$. By the vertex rule,
\[
 W_{E'_i}[-m_i,m_i]=x_i^{-1}W_{E_i}[-m_i,m_i]=\pi_{m_i}(y).
\]
Thus at every fixed lower level $m$ the centered segment is eventually
$\pi_m(y)$. Lemma~\ref{lem:compact} now gives a limit pair whose path
represents $y$ in the same component and whose line projects across
the outgoing $a$-edge there. This edge lies on an attached infinite
ray, contrary to Lemma~\ref{lem:exclude}.

\medskip
\noindent\emph{The path stays in $\pi_{m_i}(C)$.}
The embedding of $C$ lifts the whole period to a closed path at $u$.
By the description of the component its label $c_{E_i}$ belongs to
$K_W$, so it fixes both $W$ and $W_{E_i}$ pointwise. The lines differ
since $\ell(E_i)<\infty$. At a first divergence, translate the last
common edge to $e$. The resulting two distinct turns have noncyclic
stabilizers, since all finite segments of $W$ do and $\ell(E_i)>2$.
By Lemma~\ref{lem:rank}, $c_{E_i}$ is conjugate into one of finitely
many cyclic subgroups of $G$. All nonidentity elements of any one of
these cyclic groups have the same centralizer by CSA. Consequently
$E_i=C_G(c_{E_i})$ belongs to one of finitely many conjugacy classes,
contrary to the strict increase of $\ell(E_i)$.

This proves Theorem B.
\hfill$\square$

\subsection{Finiteness of the conjugacy classes}\label{sec:count}
For $\ell(D)<\infty$ we use Theorem B and the geometry of the vertex
group. For $\ell(D)=\infty$ we use the action of the stabilizer of
$L_D$ on its pointwise stabilizer.

\begin{cor}\label{cor:count}
Under the hypotheses of Theorem B, suppose in addition that $H$ is
hyperbolic and $A,B$ are quasiconvex in $H$. Then $G$ has only
finitely many conjugacy classes of maximal abelian subgroups
isomorphic to $\Z^2$.
\end{cor}

\begin{proof}
No copy of $\Z^2$ fixes a vertex of $T$, since $H$ is hyperbolic.
Consider first the groups $D$ with $\ell(D)<\infty$. We claim that
for each fixed positive length there are only finitely many $G$-orbits
of segments with nontrivial stabilizer.

Start with a single edge. In coordinates at the last vertex of a
segment with stabilizer $S\le H$, consider incoming and outgoing
edges separately. Put $U=A$ for incoming edges and $U=B$ for
outgoing edges. For each type the choices for the next edge up
to the action of $S$ are parametrized by double cosets
$ShU\in S\backslash H/U$, omitting backtracking.
The new stabilizer is $S\cap hUh^{-1}$. Initially $S$ is quasiconvex
by hypothesis. For quasiconvex $S,U$ the intersection is quasiconvex
by \cite[Corollary 9.5]{Hruska} with empty peripheral family,
and only finitely many double cosets give infinite intersections
as in \cite[Lemmas 2.1 and 2.2]{OAI}. For the finiteness assertion, take
$k\in S\cap hUh^{-1}$ of length sufficiently large compared with
$|h|$ in a fixed word metric on $H$. A midpoint of $[1,k]$ lies
uniformly close to $[h,kh]$ by thinness of geodesic quadrilaterals.
Quasiconvexity puts the midpoint uniformly close to both $S$ and
$hU$, so $ShU$ has a representative of uniformly bounded length.
Torsion-freeness makes every nontrivial intersection infinite.
On passing to the next vertex the new stabilizer remains quasiconvex,
since it is finitely generated in a free edge group and both edge
inclusions are quasi-isometric. This proves the claim by induction.

By Theorem B the shortest segments on the axes with cyclic stabilizer
therefore range over finitely many orbits. Each such stabilizer
contains the nontrivial kernel of the translation action of $D$.
Thus the centralizer of any of its nonidentity elements is $D$.

Now suppose $\ell(D)=\infty$. Orient $L_D$ positively by
Lemma~\ref{lem:rank} and conjugate $D$ so that $e\subset L_D$.
Index $W=L_D$ with $e$ at zero. Choose
$1\ne c$ in the kernel of the translation action of $D$. Then
$c\in K_W$ and its axis in $\T$ lies in $Y_W$. For each $n$ a fixed
period of this axis projects to a closed path meeting a branch
vertex of $C(K_{W[-n,n]})$, by the argument in
Section~\ref{sec:exit}. One of the finitely many vertices of that
period projects to a branch vertex for arbitrarily large $n$.
Its nested sets of outgoing labels give a branch vertex in
$\Delta_W$. Lemma~\ref{lem:component} therefore leaves only
finitely many possibilities for $W$ up to $A$-translation. Also
$K_W$ is a finitely generated free group, since it is the fundamental
group of $\Delta_W$, a finite graph with finitely many rays attached.

Fix one such $W$ and let $R$ be its orientation-preserving
stabilizer in $G$. The signed translation homomorphism
$R\to\Z$ has kernel $K_W$ and nonzero image. Choose $s\in R$ whose
image generates this subgroup of $\Z$. Then
\[
 R=K_W\rtimes_\alpha\langle s\rangle,\qquad
 \alpha\colon K_W\longrightarrow K_W,\quad x\longmapsto sxs^{-1}.
\]
Every $D$ with axis $W$ lies in $R$ and meets $K_W$ nontrivially.
If $K_W$ is cyclic, its nonidentity elements have the same centralizer,
which determines $D$.

Assume $\rk K_W\ge2$ and let $\Phi$ be the outer class of $\alpha$.
A subgroup of $K_W$ is \emph{polynomial} for $\Phi$ if a representative
of some positive power of $\Phi$ preserves it and restricts to a
polynomially growing automorphism of it. By
\cite[Proposition 1.4]{Levitt}, every periodic conjugacy class has
a representative in a maximal polynomial subgroup, and there are
only finitely many $K_W$-conjugacy classes of these subgroups. If one
had rank at least two, \cite[Lemma 1.5]{Levitt} would give $q>0$
and $m\in K_W$ for which the automorphism
\[
 K_W\longrightarrow K_W,\qquad x\longmapsto m\alpha^q(x)m^{-1}
\]
has nonabelian fixed subgroup. The element $ms^q\ne1$ would
centralize that subgroup, contrary to CSA. Hence every nontrivial
maximal polynomial subgroup is cyclic.

For $1\ne c\in D\cap K_W$ choose $ms^q\in D$ with $q>0$. Then
$m\alpha^q(c)m^{-1}=c$, so the $K_W$-conjugacy class of $c$ is
periodic. Since $D=C_G(c)$, each conjugacy class of cyclic maximal
polynomial subgroups gives at most one conjugacy class of $D$.
This completes the proof.
\end{proof}

\paragraph{Acknowledgment.} We used Chat GPT 6 Pro to explore examples and proof strategies, check arguments and references, and revise
the exposition. The content of the paper was carefully checked by the authors
and the authors carry the full responsibility for the content of the paper.

\end{document}